\documentclass[pdflatex,sn-mathphys-ay]{sn-jnl}
\usepackage[T1]{fontenc}
\usepackage[utf8]{inputenc}
\usepackage{lmodern}
\usepackage{amsmath,amssymb,mathtools,bm,mathrsfs,aliascnt}
\usepackage{microtype}
\usepackage{enumitem}
\usepackage{xcolor}
\usepackage[nameinlink,noabbrev]{cleveref}
\hypersetup{hidelinks,unicode=true,
 pdftitle={Weak martingale solutions and large deviations for a variable-density anisotropic Cahn-Hilliard-Navier-Stokes system},
 pdfauthor={Yong Chen and Jiali Du}}
\allowdisplaybreaks[2]
\numberwithin{equation}{section}
\theoremstyle{thmstyleone}
\newtheorem{theorem}{Theorem}[section]
\newaliascnt{proposition}{theorem}
\newtheorem{proposition}[proposition]{Proposition}
\aliascntresetthe{proposition}
\newaliascnt{lemma}{theorem}
\newtheorem{lemma}[lemma]{Lemma}
\aliascntresetthe{lemma}
\newaliascnt{corollary}{theorem}
\newtheorem{corollary}[corollary]{Corollary}
\aliascntresetthe{corollary}
\theoremstyle{thmstylethree}
\newaliascnt{definition}{theorem}
\newtheorem{definition}[definition]{Definition}
\aliascntresetthe{definition}
\theoremstyle{thmstyletwo}
\newaliascnt{remark}{theorem}
\newtheorem{remark}[remark]{Remark}
\aliascntresetthe{remark}
\crefname{theorem}{Theorem}{Theorems}
\crefname{lemma}{Lemma}{Lemmas}
\crefname{proposition}{Proposition}{Propositions}
\crefname{corollary}{Corollary}{Corollaries}
\crefname{definition}{Definition}{Definitions}
\crefname{remark}{Remark}{Remarks}
\Crefname{theorem}{Theorem}{Theorems}
\Crefname{lemma}{Lemma}{Lemmas}
\Crefname{proposition}{Proposition}{Propositions}
\Crefname{corollary}{Corollary}{Corollaries}
\Crefname{definition}{Definition}{Definitions}
\Crefname{remark}{Remark}{Remarks}
\newcommand{\cO}{\mathcal O}
\newcommand{\R}{\mathbb R}
\newcommand{\E}{\mathbb E}
\newcommand{\Prob}{\mathbb P}
\newcommand{\Fcal}{\mathcal F}
\newcommand{\dd}{\,\mathrm d}
\newcommand{\dt}{\,\mathrm dt}
\newcommand{\dx}{\,\mathrm dx}
\newcommand{\ds}{\,\mathrm ds}
\newcommand{\grad}{\nabla}
\newcommand{\diver}{\operatorname{div}}

\newcommand{\esssup}{\operatorname*{ess\,sup}}
\newcommand{\supp}{\operatorname{supp}}
\newcommand{\sym}{\operatorname{sym}}
\newcommand{\Id}{\mathrm I}
\newcommand{\cE}{\mathcal E}
\newcommand{\cD}{\mathcal D}
\newcommand{\cN}{\mathcal N}
\newcommand{\cR}{\mathcal R}
\newcommand{\cC}{\mathcal C}
\newcommand{\cT}{\mathcal T}
\newcommand{\cA}{\mathscr A}
\newcommand{\stress}{\mathsf S_A}
\newcommand{\ip}[2]{\left(#1,#2\right)}
\newcommand{\dual}[2]{\left\langle #1,#2\right\rangle}
\newcommand{\norm}[1]{\left\|#1\right\|}

\newcommand{\weak}{\rightharpoonup}
\newcommand{\weakstar}{\overset{*}{\rightharpoonup}}
\newcommand{\eps}{\varepsilon}
\newcommand{\rhomin}{\underline\rho}
\newcommand{\rhomax}{\overline\rho}
\newcommand{\HH}{\mathbf H}
\newcommand{\VV}{\mathbf V}
\newcommand{\QT}{Q_T}
\setlist[enumerate]{itemsep=3pt,topsep=4pt,leftmargin=2.5em}

\begin{document}
\title[Martingale solutions and large deviations for CHNS]{Weak martingale solutions and large deviations for a variable-density anisotropic Cahn--Hilliard--Navier--Stokes system}
\author*[1]{\fnm{Yong} \sur{Chen}}
\author[1]{\fnm{Jiali} \sur{Du}}
\email{youngchen329@126.com}
\affil[1]{\orgdiv{Department of Mathematics},
 \orgname{Zhejiang Sci-Tech University},
 \orgaddress{\city{Hangzhou},\postcode{310018},\country{China}}}
\abstract{We study a variable-density anisotropic
Cahn--Hilliard--Navier--Stokes system with a logarithmic potential and
common transport noise. For bounded positive density and finite-energy
initial data with an interior weighted phase mean, we construct global
energy-admissible weak martingale solutions in two and three dimensions.
The proof combines stochastic reference coordinates, weighted compactness
and monotone estimates for the singular chemical relation. For the
small-noise system, controlled compactness and an entropy change of
measure yield a good rate function, a closed-set upper bound and an
open-set lower bound expressed through the sets of controlled solutions.
These bounds apply to every choice of the scaled martingale solutions
and their stochastic bases. In two dimensions with constant viscosity
and mobility, controlled uniqueness gives a full large-deviation
principle. This holds for variable density when the initial velocity
belongs to a density-adapted critical space, and for constant density
with arbitrary finite-energy velocity data. The phase data require only
finite energy in both cases. Time-weighted phase regularity and
material-coordinate estimates provide the controlled uniqueness.}
\maketitle

\section{Introduction}\label{sec:intro}

The Cahn--Hilliard--Navier--Stokes (CHNS) system describes the motion of
an incompressible binary mixture with a diffuse interface
\citep{CahnHilliard1958,Anderson1998}. Its analysis combines the transport
of fluid momentum with the dissipation of interfacial energy. We study a
system with an independently transported density, quadratic anisotropic
surface energy and a logarithmic bulk potential. Common transport noise
acts on the density, phase mass and momentum. Our main results concern
global finite-energy weak martingale solutions and the large deviations
of their small-noise laws.

The treatment of density distinguishes several diffuse-interface models.
\citet{Boyer2001} studied nonhomogeneous Cahn--Hilliard fluids, while
\citet{Abels2009} treated a matched-density model with singular potential.
In the different-density models of \citet{AbelsGarckeGrun2012} and
\citet{AbelsDepnerGarcke2013}, density depends on the phase and the mass
balance contains a diffusive flux. For an independently transported
density, \citet{GiorginiTemam2020} established weak and strong solution
results in the isotropic case. \citet{Zaidni2026} proved global weak
existence for an anisotropic model with logarithmic potential. Their
linear anisotropic flux gives the quadratic surface energy used here.
The density in the present problem is bounded and strictly positive,
with no spatial differentiability imposed on the initial density.

Stochastic CHNS equations have been considered under several forms of
forcing. Strong solutions were constructed by \citet{Deugoue2021}.
\citet{Munteanu2024} treated gradient-type noise under a small-data
condition, and \citet{BrzezniakNgana2026} established weak martingale
solutions with transport noise. For a nonlocal model with singular
potential, \citet{DeugoueNonlocalSingular2026} proved weak martingale
existence in two and three dimensions and pathwise uniqueness in two
dimensions under suitable noise assumptions. Conservative scalar phase
equations with logarithmic or singular potentials were studied by
\citet{DiPrimioGrasselliScarpa2024} and
\citet{DiPrimioPapiniScarpa2026}. These works identify the role of noise
structure in preserving phase constraints and controlling the free energy.

Large deviations for two-dimensional stochastic CHNS systems with
Brownian forcing were established by \citet{DeugoueMedjo2020LDP} and
\citet{QiuWang2020LDP} through variational and weak-convergence methods.
\citet{DeugoueMedjo2022JumpLDP} proved a large-deviation principle for a
model driven by multiplicative jump noise. The corresponding controlled
equations depend on the driving noise and on the available uniqueness
theory. Here the common Brownian transport couples the singular phase
dynamics to a rough density, and the controlled problem is naturally
formulated as a set of possible solution trajectories.

The Brownian variational representation of \citet{BoueDupuis1998} and
the infinite-dimensional framework of
\citet{BudhirajaDupuisMaroulas2008} relate large deviations to compactness
and convergence of controlled equations. Recent abstract results cover
increasingly general stochastic evolution equations.
\citet{TheewisVeraar2026} established the large-deviation principle in
the critical variational setting, including gradient noise and without
requiring a compact embedding in the underlying Gelfand triple.
\citet{Theewis2026} treated well-posed equations beyond the coercive case
using suitable a priori estimates and allowed vanishing drift
perturbations, including It\^o--Stratonovich corrections.
\citet{AgrestiTheewis2026} proved the large-deviation principle for the
three-dimensional stochastic primitive equations with transport noise.
These results provide an abstract route when the corresponding
well-posedness and controlled-convergence hypotheses are available.

Our first main result constructs global energy-admissible weak
martingale solutions in dimensions two and three. The transport fields
are smooth, divergence-free and supported away from the boundary. They
act on density and phase mass by scalar transport and on momentum by
the vector-field Lie derivative. An independent linear It\^o perturbation
of momentum is also allowed. Common scalar transport makes the stochastic
bulk-energy work a spatial divergence. The remaining noise terms are
estimated by the total energy without differentiating the density.

The construction uses an energy-compatible Galerkin approximation in
stochastic reference coordinates. A common boundary collar gives uniform
elliptic estimates for the transformed scalar operators. Weighted mass
matrices and tested momenta yield strong compactness of velocity and
phase before density renormalization, following ideas from
rough-density fluid compactness
\citep{Simon1990,LiuWalkington2007,ChenWangWang2019}. A variational
It\^o product formula recovers the physical weak equations and the mixed
variations generated by the common noise. Monotone tests in the full
chemical relation identify the logarithmic graph and control the
capillary stress.

Our second main result gives large-deviation bounds on a strong
trajectory space. The argument starts from the law of each chosen
energy-admissible martingale solution. An entropy change of measure on
its stochastic basis produces a controlled equation, and compactness
identifies the possible limiting trajectories. The resulting action has
compact sublevel sets. We obtain a closed-set upper bound and an open-set
lower bound expressed through controls whose entire solution set lies
in the open set. Whenever every controlled state is unique, the bounds
give the full large-deviation principle. This formulation applies to
every choice of the scaled martingale solutions and their stochastic
bases; stochastic pathwise uniqueness is not needed for this conclusion.

We prove controlled uniqueness in two dimensions with constant viscosity
and mobility. For constant density, arbitrary finite-energy velocity and
phase data are allowed. For variable density, the initial velocity
belongs to a density-adapted critical interpolation space, while the
phase requires only finite energy. The proof combines logarithmic-phase
regularity \citep{GiorginiMiranvilleTemam2019}, dynamic interpolation
\citep{Danchin2024rough} and material-coordinate estimates related to
those used for the Landau-potential model in \citet{JiangWuXu2025}.
Time-weighted estimates control the initial phase singularity and the
capillary force. These estimates supply the controlled uniqueness needed
for the full lower bound in the two stated classes.

The paper is organized as follows. Section~\ref{sec:model} presents the model and both main theorems.
Section~\ref{sec:estimates} develops the energy and compactness estimates,
and Section~\ref{sec:construction} proves martingale existence.
Section~\ref{sec:ldp} proves the large-deviation results. The appendices
contain the approximation tools and the controlled regularity and
uniqueness arguments.

\section{Model and main results}\label{sec:model}

\subsection{Setting, coefficients, and transport noise}\label{subsec:setting}
Let $\cO\subset\R^d$, $d\in\{2,3\}$, be a bounded connected domain with
$C^\infty$ boundary. The probability sample space will be denoted by $\Omega$. Put $\QT=(0,T)\times\cO$ and
\[
\HH=\overline{\{v\in C_c^\infty(\cO;\R^d):\diver v=0\}}^{L^2},
\qquad
\VV=H_0^1(\cO;\R^d)\cap\{\diver v=0\}.
\]
The symbol $\ip{\cdot}{\cdot}$ denotes the spatial $L^2$ pairing, extended to
integrable products when appropriate. Matrix divergence is taken by rows,
$(\diver M)_i=\sum_j\partial_jM_{ij}$, and
$(\grad u)_{ij}=\partial_j u_i$.

Fix a constant symmetric positive definite matrix $A$ and positive constants
$a_*,a^*$ such that
\begin{equation}\label{eq:elliptic}
 a_*|z|^2\le z^\top Az\le a^*|z|^2,\qquad z\in\R^d.
\end{equation}
We write
\begin{equation}\label{eq:stress}
 e_A(\phi)=\frac12\grad\phi^\top A\grad\phi,
 \qquad \stress(\phi)=\grad\phi\otimes A\grad\phi.
\end{equation}
This ordering of the tensor factors is fixed by our divergence convention.
Direct differentiation gives
\begin{equation}\label{eq:stressid}
 \diver\stress(\phi)
 =\diver(A\grad\phi)\grad\phi+\grad e_A(\phi).
\end{equation}
The identity agrees with the capillary-force identity in
\citep[Section 3]{Zaidni2026} after accounting for tensor conventions.

We assume
\begin{equation}\label{eq:coefficients}
\begin{gathered}
 \nu,m\in W^{1,\infty}(\R),\qquad
 0<\nu_*\le\nu(s)\le\nu^*,\\
 0<m_*\le m(s)\le m^*,\qquad s\in\R,
 \qquad \mathbb D u=\sym\grad u.
\end{gathered}
\end{equation}
Here $m(\phi)$ is the scalar mobility and $\mathbb D u$ is the symmetric
velocity gradient.

Let $0<\lambda_2<\lambda_1$ and set, for $|s|\le1$,
\begin{equation}\label{eq:potential}
 F(s)=\frac{\lambda_1}{2}(1-s^2)
 +\frac{\lambda_2}{2}\left[(1+s)\log\frac{1+s}{2}
 +(1-s)\log\frac{1-s}{2}\right]+c_F.
\end{equation}
We use the continuous endpoint values and choose $c_F$ so that $F\ge0$.
For $-1<s<1$,
\begin{equation}\label{eq:beta}
 F'(s)=\beta(s)-\lambda_1s,\qquad
 \beta(s)=\frac{\lambda_2}{2}\log\frac{1+s}{1-s},\qquad
 \beta'(s)=\frac{\lambda_2}{1-s^2}>0.
\end{equation}
The additive constant changes neither the chemical potential nor the
energy balance, because total density mass is conserved.

We use the natural anisotropic boundary realization
\begin{equation}\label{eq:boundary}
 u=0,\qquad m(\phi)\grad\mu\cdot n=0,\qquad
 A\grad\phi\cdot n=0\quad\text{on }\partial\cO.
\end{equation}
The zero mobility flux and the conormal phase condition are understood
through their variational identities, using tests with unrestricted
boundary trace. The conormal condition is the natural boundary
condition of the anisotropic surface energy.

The deterministic initial data obey
\begin{equation}\label{eq:initial}
 \rhomin\le\rho_0\le\rhomax\quad\text{a.e.},\qquad
 0<\rhomin<\rhomax<\infty,\qquad
 u_0\in\HH,\quad\phi_0\in H^1(\cO),\quad |\phi_0|\le1.
\end{equation}
Define
\begin{equation}\label{eq:mean}
 M_0=\int_{\cO}\rho_0\dx,\qquad
 \vartheta_0=\frac1{M_0}\int_{\cO}\rho_0\phi_0\dx,
 \qquad |\vartheta_0|<1.
\end{equation}
The denominator is the conserved total mass. Since $\rho_0>0$ and
$|\phi_0|\le1$, the condition $|\vartheta_0|<1$ excludes an identically
pure initial phase while allowing $\phi_0=\pm1$ on subsets of the domain.

The total energy and dissipation are
\begin{align}
 \cE(\rho,u,\phi)
 &=1+\int_{\cO}\left[\frac12\rho|u|^2+e_A(\phi)+\rho F(\phi)\right]\dx,
 \label{eq:energy}\\
 \cD(u,\phi,\mu)
 &=\int_{\cO}\left[\nu(\phi)|\mathbb D u|^2+m(\phi)|\grad\mu|^2\right]\dx.
 \label{eq:dissipation}
\end{align}
We assume $\cE_0=\cE(\rho_0,u_0,\phi_0)<\infty$.

Fix $\sigma\in\R$ and a finite number $N$ of transport fields. Let
$B=(B^1,\ldots,B^N)$ be a standard Brownian motion on a stochastic
basis $(\Omega,\Fcal,(\Fcal_t)_{t\ge0},\Prob)$ satisfying the
usual conditions. When $\sigma\ne0$, require
$(B,W)$ to be a standard $(N+1)$-dimensional Brownian motion relative
to the same filtration. Write $\mathcal B=(\mathcal B^k)_{k\in I_\sigma}$
for the driving coordinates, with $\mathcal B^k=B^k$ for $1\le k\le N$.
For $\sigma\ne0$ set $I_\sigma=\{0,1,\ldots,N\}$ and $\mathcal B^0=W$.
For $\sigma=0$ set $I_\sigma=\{1,\ldots,N\}$ and omit $W$ and its
stochastic integrals throughout. Assume
\begin{equation}\label{eq:noisecompact}
 b_k\in C_c^\infty(\cO;\R^d),\qquad \diver b_k=0,
 \qquad k=1,\ldots,N.
\end{equation}
These fields generate the common Stratonovich transport of density
and phase mass. Momentum carries the vector-field Lie transport defined
below.

Define
\begin{equation}\label{eq:operators}
 L_k f=b_k\cdot\grad f,\qquad
 \cC_k v=(b_k\cdot\grad)v-(v\cdot\grad)b_k.
\end{equation}
With $Q_k=\grad b_k$, we have $\cC_kv=L_kv-Q_kv$.
For a scalar $\varrho$ and vector $v$,
\begin{equation}\label{eq:productC}
 \cC_k(\varrho v)=(L_k\varrho)v+\varrho\cC_kv.
\end{equation}
Moreover,
\begin{equation}\label{eq:divC}
 \diver\cC_kv=b_k\cdot\grad(\diver v)
 -v\cdot\grad(\diver b_k).
\end{equation}
Thus $\cC_k$ preserves the solenoidal constraint, unlike general
componentwise transport $L_kv$.

\medskip\noindent\textbf{The stochastic system.} 
Set $q=\rho\phi$ and $j=\rho u$. For smooth fields the model
has the following pressure formulation:
\begin{subequations}\label{eq:system}
\begin{align}
 \mathrm d\rho+\diver(\rho u)\dt
   +\sum_{k=1}^N L_k\rho\circ\mathrm dB^k_t&=0,\label{eq:rhoS}\\
 \mathrm dq+\diver(qu)\dt
   +\sum_{k=1}^N L_kq\circ\mathrm dB^k_t
   &=\diver(m(\phi)\grad\mu)\dt,\label{eq:qS}\\
 \mathrm dj+\big[\diver(j\otimes u)
   -\diver(\nu(\phi)\mathbb D u)+\grad\pi
   +\diver\stress(\phi)\big]\dt
   &\nonumber\\[-2mm]
   \hspace{9mm}+\sum_{k=1}^N\cC_kj\circ\mathrm dB^k_t
   &=\sigma j\,\mathrm dW_t,\label{eq:jS}\\
 \diver u&=0.\label{eq:divS}
\end{align}
\begin{equation}
 \rho\mu=\rho F'(\phi)-\diver(A\grad\phi).\label{eq:muS}
\end{equation}
\end{subequations}
The $B$-integrals are Stratonovich integrals and the $W$-integral,
when present, is an It\^o integral. In this smooth formulation the
transport correction to the momentum drift is $\frac12\sum_k\cC_k^2j$,
with both applications of $\cC_k$ acting on the full momentum.

For smooth solutions, \labelcref{eq:productC} and the Stratonovich product rule
give
\begin{equation}\label{eq:phiS}
 \rho\left[\mathrm d\phi+u\cdot\grad\phi\dt
       +\sum_kL_k\phi\circ\mathrm dB^k_t\right]
 =\diver(m(\phi)\grad\mu)\dt.
\end{equation}
The noise part of the velocity equation is correspondingly
$-\sum_k\cC_ku\circ\mathrm dB^k+\sigma u\,\mathrm dW$.
The weak formulation uses the conservative phase mass $q$.

\medskip\noindent\textbf{Common transport.} 
The same fields and Brownian motion act on $\rho$ and $q=\rho\phi$.
The phase $\phi=q/\rho$ therefore shares their stochastic flow.
This scalar transport preserves both masses and cancels the
bulk-energy noise.

\subsection{Finite-energy martingale solutions}\label{sec:weak}
Introduce the test-field operator
\begin{equation}\label{eq:Tdef}
 \cT_kv=L_kv+Q_k^\top v.
\end{equation}
Integration by parts yields $L_k^*=-L_k$ and $\cC_k^*=-\cT_k$.
For fixed $f\in C^\infty(\overline{\cO})$ with arbitrary boundary
trace and $v\in C^\infty(\overline{\cO};\R^d)\cap\VV$, the
physical-coordinate weak It\^o equations are
\begin{align}
 \mathrm d\ip{\rho}{f}
 &=\ip{\rho u}{\grad f}\dt
   +\frac12\sum_k\ip{\rho}{L_k^2f}\dt
   +\sum_k\ip{\rho}{L_kf}\,\mathrm dB_t^k,
 \label{eq:weakrho}\\
 \mathrm d\ip{q}{f}
 &=\big[\ip{qu}{\grad f}-\ip{m(\phi)\grad\mu}{\grad f}\big]\dt
   +\frac12\sum_k\ip{q}{L_k^2f}\dt\nonumber\\*
 &\hspace{5mm}+\sum_k\ip{q}{L_kf}\,\mathrm dB_t^k,
 \label{eq:weakq}\\
 \mathrm d\ip{j}{v}
 &=\big[\ip{j\otimes u}{\grad v}
        -\ip{\nu(\phi)\mathbb D u}{\grad v}
        +\ip{\stress(\phi)}{\grad v}\big]\dt\nonumber\\*
 &\hspace{5mm}+\frac12\sum_k\ip{j}{\cT_k^2v}\dt
   +\sum_k\ip{j}{\cT_kv}\,\mathrm dB_t^k
   +\sigma\ip{j}{v}\,\mathrm dW_t.
 \label{eq:weakj}
\end{align}
The chemical-potential relation holds for every $f\in H^1(\cO)$
at almost every time and reads
\begin{equation}\label{eq:weakmu}
 \ip{\rho\mu}{f}=\ip{A\grad\phi}{\grad f}
                    +\ip{\rho F'(\phi)}{f}.
\end{equation}
The evolution identities are integrated from $0$ to $t$. The scalar
tests have unrestricted boundary traces, so the diffusion and chemical
identities encode zero mobility flux and the conormal phase condition.
All noise pairings are well defined for bounded density. Solenoidal
momentum tests eliminate the pressure. Since $j=\rho u$ and $\cT_kv$
need not be solenoidal, both applications in $\cT_k^2v$ act on the
full intermediate field.

Density renormalization means that, for $h\in C^2(\R)$ and every
smooth scalar test $f$, the following identity holds with initial value
$(h(\rho_0),f)$:
\begin{align}
 \mathrm d(h(\rho),f)
 ={}&\left[(h(\rho)u,\grad f)
       +\tfrac12\sum_k(h(\rho),L_k^2f)\right]\dt
       +\sum_k(h(\rho),L_kf)\,\mathrm dB_t^k.
 \label{eq:renormalizedphysical}
\end{align}

Write $M_\rho^f$, $M_q^f$, and $M_j^v$ for the left sides of the integrated
weak equations after subtracting their initial values and drift integrals.
For a triple of tests $\zeta=(f,g,v)$, set
\begin{equation}\label{eq:Gzeta}
 \mathcal G_k^\zeta=(\rho,L_kf)+(q,L_kg)+(j,\cT_kv),\quad
 1\le k\le N,
 \qquad \mathcal G_0^\zeta=\sigma(j,v)\quad(0\in I_\sigma).
\end{equation}
Then $M^\zeta=M_\rho^f+M_q^g+M_j^v$ satisfies
\begin{align}
 [M^\zeta,M^{\widetilde\zeta}]_t
 &=\int_0^t\sum_{k\in I_\sigma}
   \mathcal G_k^\zeta\mathcal G_k^{\widetilde\zeta}\ds,
 \label{eq:jointbracket}\\
 [M^\zeta,\mathcal B^k]_t&=\int_0^t\mathcal G_k^\zeta\ds,\qquad k\in I_\sigma.
 \label{eq:crossBrownian}
\end{align}
In particular,
\begin{equation}\label{eq:rhophasecross}
 [M_\rho^f,M_q^g]_t
 =\sum_k\int_0^t(\rho,L_kf)(q,L_kg)\ds.
\end{equation}
These joint brackets specify the common driving noise in the three
equations.

Testing \labelcref{eq:weakrho,eq:weakq} by $1$ gives
\begin{equation}\label{eq:conservation}
 \int_{\cO}\rho(t)\dx=M_0,\qquad
 \int_{\cO} q(t)\dx=M_0\vartheta_0.
\end{equation}
For smooth density solutions, the Stratonovich chain rule gives
\[
 \mathrm dh(\rho)+u\cdot\grad h(\rho)\dt
   +\sum_kL_kh(\rho)\circ\mathrm dB^k=0.
\]
Thus $\int_{\cO} h(\rho(t))\dx$ is constant. The same conclusion holds
for renormalized solutions by bounded smooth approximation of the relevant
functions $h$. In particular, positive upper and lower bounds and all finite
$L^p$ norms of the density are preserved.

\medskip\noindent\textbf{Energy admissibility.} 
Set $z=\grad\phi$ and recall $Q_k=\grad b_k$. Define
\begin{equation}\label{eq:SH}
 S_k=\frac{Q_k+Q_k^\top}{2},\qquad
 H_k=\frac{AQ_k^\top+Q_kA}{2}.
\end{equation}

The stochastic work coefficients are
\begin{align}
 \cN_k(\rho,u,\phi)
 &=\int_{\cO}\rho u^\top S_ku\dx
   -\int_{\cO} z^\top H_kz\dx,\qquad 1\le k\le N,
 \label{eq:noiseenergy}\\
 \cN_0(\rho,u)&=\sigma\int_{\cO}\rho|u|^2\dx.
 \label{eq:noiseenergy0}
\end{align}
No spatial derivative of $\rho$ occurs in these expressions.

Define the symmetric coefficient matrices
\begin{align}
 K_k^u&=L_kS_k+Q_k^\top S_k+S_kQ_k,
 \label{eq:Kkin}\\
 K_k^\phi&=-L_kH_k+Q_kH_k+H_kQ_k^\top,
 \label{eq:Kphase}
\end{align}
where $L_k$ acts componentwise on matrices. The total It\^o correction is
\begin{equation}\label{eq:Rdef}
 \cR(\rho,u,\phi)
 =\frac12\sum_{k=1}^N\int_{\cO}
   [\rho u^\top K_k^uu+z^\top K_k^\phi z]\dx
   +\frac{\sigma^2}{2}\int_{\cO}\rho|u|^2\dx.
\end{equation}

The energy-admissibility condition is
\begin{equation}\label{eq:energyineq}
\begin{aligned}
 \cE(t)+\int_0^t\cD(s)\ds
 &\le\cE_0+M_E(t)+\int_0^t\cR(s)\ds,\\
 M_E(t)&=\sum_k\int_0^t\cN_k\,\mathrm dB_s^k
            +\int_0^t\cN_0\,\mathrm dW_s.
\end{aligned}
\end{equation}

\begin{definition}[Finite-energy weak martingale solution]\label{def:solution}
A finite-energy weak martingale solution consists of a stochastic basis, the standard
Brownian motion $\mathcal B$ indexed by $I_\sigma$ relative to its filtration, and
progressively measurable processes $(\rho,u,\phi,\mu)$ satisfying
\labelcref{eq:weakrho,eq:weakq,eq:weakj} for the smooth tests specified
above, \labelcref{eq:weakmu} for all $H^1(\cO)$ tests, the initial data,
and \labelcref{eq:boundary} in their weak meanings. Almost surely,
\begin{equation}\label{eq:regularity}
\begin{aligned}
 &\rhomin\le\rho\le\rhomax,\qquad
 \rho\in C([0,T];L^p(\cO)),\quad 1\le p<\infty,\\
 &u\in L^\infty(0,T;\HH)\cap L^2(0,T;\VV),\\
 &\phi\in L^\infty(0,T;H^1)\cap L^2(0,T;H^2),\qquad |\phi|<1
    \quad\text{a.e. in }\QT,\\
 &\mu\in L^2(0,T;H^1),\qquad F'(\phi)\in L^2(0,T;L^6).
\end{aligned}
\end{equation}
For each $h\in C^2(\R)$, the density obeys the renormalized weak It\^o
identity \labelcref{eq:renormalizedphysical} with initial value $h(\rho_0)$.
The solution is energy-admissible if it satisfies
\labelcref{eq:energyineq} almost surely for almost every terminal time.
Initial phase data are encoded by $q(0)=\rho_0\phi_0$.
\end{definition}

\subsection{Small noise, controlled solutions, and the action}
\label{subsec:ldpsetting}

For $0<\delta\le1$, scale both noise amplitudes in
\labelcref{eq:system} as $b_k\mapsto\delta b_k$ and
$\sigma\mapsto\delta\sigma$, with all other coefficients and the
deterministic initial data fixed. The weak noise terms then carry
$\delta$ and the It\^o corrections carry $\delta^2$.
Write $X_\delta=(\rho_\delta,u_\delta,\phi_\delta)$ and use the
Polish trajectory space
\begin{equation}\label{eq:ldpspace}
 \mathscr X=C([0,T];L^2(\cO))\times L^2(0,T;\HH)
 \times\big[C([0,T];L^2(\cO))\cap L^2(0,T;H^1(\cO))\big],
\end{equation}
equipped with the sum of the strong norms. On the bounded-density
solution class, convergence of the density coordinate is equivalent
to convergence in $C_tL^p_x$ for every finite $p\ge1$.

The control space and its cost are
\begin{equation}\label{eq:ldpcost}
 \mathscr U=L^2(0,T;\R^{I_\sigma}),\qquad
 J(a)=\frac12\int_0^T|a(t)|^2\dt.
\end{equation}
For $a\in\mathscr U$, let $\mathscr S(a)\subset\mathscr X$ be the
set of finite-energy states $X=(\rho,u,\phi)$ solving
\begin{subequations}\label{eq:skeleton}
\begin{align}
  &\partial_t\rho+\diver(\rho u)+\sum_{k=1}^N a_kL_k\rho
  =0,\label{eq:skelrho}\\
 & \partial_tq+\diver(qu)+\sum_{k=1}^N a_kL_kq
  =\diver(m(\phi)\grad\mu),\label{eq:skelq}\\
 &\partial_tj+\diver(j\otimes u)-\diver(\nu(\phi)\mathbb D u)
   +\grad\pi+\diver\stress(\phi)+\sum_{k=1}^N a_k\cC_kj=\sigma a_0j,\label{eq:skelj}\\
 &\diver u=0,\qquad
 \rho\mu=\rho F'(\phi)-\diver(A\grad\phi),\label{eq:skelmu}
\end{align}
\end{subequations}
where $q=\rho\phi$, $j=\rho u$, and the $a_0$ term is omitted when
$\sigma=0$. The initial and boundary data are unchanged. The equations
are understood through the weak identities of \cref{def:solution},
replacing each noise differential by $a_k\dt$ and omitting the
It\^o corrections.

The controlled class has the regularity in \labelcref{eq:regularity},
conserves both masses, and has a renormalized density for the transport
velocity $u+\sum_k a_kb_k$. We use the representatives
\[
 u\in C_{\mathrm w}([0,T];\HH),\qquad
 \phi\in C_{\mathrm w}([0,T];H^1)\cap C([0,T];L^2),
\]
where $C_{\mathrm w}$ denotes weak continuity. The initial traces
are strong in $L^2$ and $H^1$, respectively, and
$|\phi(t)|\le1$ a.e. in space for every $t$.
We also require $\phi\in L^2_tW^{2,6}_x$,
$\stress(\phi)\in L^2_tL^2_x$, and, when $d=2$,
$\phi\in L^2_tW^{2,p}_x$ for every finite $p\ge2$.
The controlled energy inequality is
\begin{equation}\label{eq:skelenergy}
 \cE(t)+\int_0^t\cD\ds
 \le\cE_0+\int_0^t\sum_{k\in I_\sigma}
           a_k(s)\cN_k(X(s))\ds,\qquad 0\le t\le T.
\end{equation}
The chemical relation determines $\mu$ from $X$, since
$\rho\ge\rhomin$. Define the action on $\mathscr X$ by
\begin{equation}\label{eq:ldprate}
 I(X)=\inf\{J(a):a\in\mathscr U,\ X\in\mathscr S(a)\},
 \qquad\inf\varnothing=+\infty.
\end{equation}

For the two-dimensional variable-density result, we use a velocity
space adapted to $\rho_0$. Let $\HH_{\rho_0}$ denote $\HH$ with
inner product $(v,w)_{\rho_0}=(\rho_0v,w)$, and let
$\mathcal A_{\rho_0}$ be the positive self-adjoint operator associated
with the form $(\grad v,\grad w)$ on $\VV$. Let
$P_0^{\rho_0}=\mathbf1_{(0,4)}(\mathcal A_{\rho_0})$ and
$P_j^{\rho_0}=\mathbf1_{[2^{2j},2^{2(j+1)})}(\mathcal A_{\rho_0})$
for $j\ge1$. Set
\begin{equation}\label{eq:criticalinitialspace}
 \mathscr B^0_{\rho_0}
 =\left\{w\in\HH:
       \|w\|_{\mathscr B^0_{\rho_0}}
       :=\sum_{j\ge0}\|P_j^{\rho_0}w\|_{\HH_{\rho_0}}<\infty\right\}.
\end{equation}
This definition uses only the positive bounds on $\rho_0$.
The additional velocity condition in the variable-density full
principle below is
\begin{equation}\label{eq:criticalvelocitydata}
 u_0\in\mathscr B^0_{\rho_0}.
\end{equation}

\subsection{Main results}\label{subsec:mainresults}

\begin{theorem}[Global weak martingale existence]\label{thm:main}
Assume \labelcref{eq:elliptic,eq:coefficients,eq:initial,eq:mean,eq:noisecompact},
the potential \labelcref{eq:potential}, and $\cE_0<\infty$.
For every $T>0$ and $\sigma\in\R$, there exists an energy-admissible
finite-energy weak martingale solution of
\labelcref{eq:system,eq:boundary}. It preserves both masses and the
positive density bounds, and satisfies
\[
 \E\esssup_{t\le T}\cE(t)^p+
 \E\left(\int_0^T\cD\dt\right)^p
 \le C_{p,T}(1+\cE_0^p),\qquad p\ge2.
\]
Almost surely,
\[
 \phi\in L^2(0,T;W^{2,6}(\cO)),\qquad
 \stress(\phi)\in L^2(0,T;L^2(\cO;\R^{d\times d})).
\]
In two dimensions, $\phi\in L^2(0,T;W^{2,p})$ for every finite
$p\ge2$. These spatial norms have moments of every finite order.
The solution has representatives with
\[
 u\in C_{\mathrm w}([0,T];\HH),\qquad
 \phi\in C_{\mathrm w}([0,T];H^1)\cap C([0,T];L^2).
\]
On one event of probability one, \labelcref{eq:energyineq} holds for every $t\in[0,T]$
and
\[
 \lim_{t\downarrow0}
 \bigl(\|u(t)-u_0\|_2+\|\phi(t)-\phi_0\|_{H^1}\bigr)=0.
\]
The constants may depend on the prescribed transport fields and $\sigma$.
\end{theorem}

\begin{theorem}[General large-deviation bounds and two-dimensional full principles]
\label{thm:ldpupper}
Assume the hypotheses of \cref{thm:main}. For every $0<\delta\le1$,
choose an energy-admissible solution of the scaled system with the
regularity stated there, and let $P_\delta$ be the law of $X_\delta$
on $\mathscr X$.
\begin{enumerate}[label=\textup{(\roman*)}]
\item \textup{General bounds.} For every $a\in\mathscr U$, the controlled solution set
$\mathscr S(a)$ is nonempty. The action $I$ is a good rate function.
For every closed $F\subset\mathscr X$ and open $U\subset\mathscr X$,
\begin{align}
 \limsup_{\delta\downarrow0}\delta^2\log P_\delta(F)
     &\le-\inf_{X\in F}I(X),\label{eq:ldpupper}\\
 \liminf_{\delta\downarrow0}\delta^2\log P_\delta(U)
     &\ge-\inf\{J(a):a\in\mathscr U,\ \mathscr S(a)\subset U\}.
     \label{eq:ldplowerpartial}
\end{align}
\item \textup{Full principle in two dimensions.} Suppose, in addition, that $d=2$, $\nu=\nu_c>0$ and
$m=m_c>0$ are constant. The full large-deviation principle holds
in either of the following cases:
\[
 \begin{aligned}
 &\text{(a)}\quad \rho_0=\rho_c\ \text{is constant},\qquad u_0\in\HH;\\
 &\text{(b)}\quad \rhomin\le\rho_0\le\rhomax,\qquad
                         u_0\in\mathscr B^0_{\rho_0}.
 \end{aligned}
\]
In both cases $\mathscr S(a)=\{X^a\}$ for every $a\in\mathscr U$,
and the lower bound becomes
\begin{equation}\label{eq:ldplowerfull}
 \liminf_{\delta\downarrow0}\delta^2\log P_\delta(U)
       \ge-\inf_{X\in U}I(X),\qquad U\subset\mathscr X\text{ open}.
\end{equation}
Together with the closed-set upper bound, this is the LDP with speed
$\delta^{-2}$ and good rate
\[
 I(X)=\inf\{J(a):a\in\mathscr U,\ X=X^a\}.
\]
On bounded subsets of $\mathscr U$, the map $a\mapsto X^a$ is
continuous from the weak $L^2$ topology to $\mathscr X$.
Moreover, $P_\delta$ converges weakly to the point mass at $X^0$.
\end{enumerate}
The phase data in both cases are exactly those in
\labelcref{eq:initial,eq:mean}; they may attain the pure values on
subsets of the domain. All assertions hold for every choice of the
scaled martingale solutions and their stochastic bases.
\end{theorem}

\begin{remark}[Choice of stochastic solution]\label{rem:selection}
The bounds in \cref{thm:ldpupper}\textup{(i)} hold for every family of
energy-admissible martingale solutions, even when their probability
spaces differ. The lower bound uses the condition
$\mathscr S(a)\subset U$; it need not equal the usual lower bound
in the absence of controlled uniqueness. In the two cases of
\cref{thm:ldpupper}\textup{(ii)}, the controlled state is unique, so
the good rate function and the full large-deviation principle do not
depend on the selected stochastic solutions. Stochastic pathwise
uniqueness is not required.
\end{remark}

The existence theorem is proved in \cref{sec:construction}.
\Cref{sec:ldp} proves the deviation bounds; the controlled uniqueness
results underlying the full principle are proved in
Appendices~\ref{sec:controlleduniqueness} and~\ref{sec:controlledregularity}.

\section{Energy estimates and compactness}\label{sec:estimates}

\subsection{Regularization of the logarithmic potential}

Let $s_\eps=1-\eps$. Define the odd monotone function
\begin{equation}\label{eq:betareg}
 \beta_\eps(s)=
 \begin{cases}
 \beta(s),&|s|\le s_\eps,\\
 \beta(s_\eps)+\beta'(s_\eps)(s-s_\eps),&s>s_\eps,\\
 -\beta_\eps(-s),&s<-s_\eps.
 \end{cases}
\end{equation}
Let $F_\eps'=\beta_\eps-\lambda_1\operatorname{id}$ and $F_\eps(0)=F(0)$.
Restrict to sufficiently small $\eps$ so that the exterior quadratic parts
are convex and increasing away from their respective endpoints. Enlarging
the fixed constant $c_F$ if necessary gives $F_\eps\ge0$ uniformly. Also
$F_\eps(s)\le F(s)$ for $|s|\le1$. This extension follows \citep[Section 4]{Zaidni2026}.

\begin{definition}[Full regularized solution]\label{def:regularized}
For fixed sufficiently small $\eps>0$, a full regularized weak
martingale solution satisfies \cref{def:solution} with $F$ and $F'$
replaced by $F_\eps$ and $F_\eps'$, and with the condition $|\phi|<1$
omitted. The weak chemical relation holds for every $H^1$ test,
and $F_\eps'(\phi)\in L^2_tL^6_x$.
The corresponding energy is denoted by $\cE_\eps$.
\end{definition}

\subsection{Stochastic energy balance}\label{sec:energy}

We derive the energy identity for smooth regularized solutions. The spatial
scheme in \cref{sec:construction} satisfies the same identity, and the
energy-closure argument transfers its inequality to weak limits.

For a smooth potential $F_\eps$ and the corresponding chemical potential,
\labelcref{eq:stressid} gives
\begin{equation}\label{eq:force}
 -\diver\stress(\phi)
 =\rho\mu\grad\phi-\rho\grad F_\eps(\phi)-\grad e_A(\phi).
\end{equation}
Let $\mathscr V_{\mathrm d}$ denote the first variation of an energy
functional along the deterministic terms of the field equations, with
the noise terms omitted. The corresponding kinetic and phase variations are
\begin{align}
 \mathscr V_{\mathrm d}\int_{\cO}\frac12\rho|u|^2\dx
   +\int_{\cO}\nu(\phi)|\mathbb D u|^2\dx
 &=\int_{\cO}\bigl[\rho\mu u\cdot\grad\phi
                -\rho u\cdot\grad F_\eps(\phi)\bigr]\dx,
 \label{eq:detkinetic}\\
 \mathscr V_{\mathrm d}\int_{\cO}[e_A(\phi)+\rho F_\eps(\phi)]\dx
   +\int_{\cO} m(\phi)|\grad\mu|^2\dx
 &=\int_{\cO}\bigl[-\rho\mu u\cdot\grad\phi
                +\rho u\cdot\grad F_\eps(\phi)\bigr]\dx.
 \label{eq:detphase}
\end{align}
The two coupling terms cancel in the sum, giving the deterministic
energy balance; compare \citep[Eq. (22)]{Zaidni2026}.

We now compute the stochastic contributions to the full energy.
Set $z=\grad\phi$. The $k$th Stratonovich noise vector field acts on $(\rho,u,z)$ as
\begin{equation}\label{eq:Vaction}
 \mathscr V_k\rho=-L_k\rho,\qquad
 \mathscr V_ku=-L_ku+Q_ku,\qquad
 \mathscr V_kz=-L_kz-Q_k^\top z.
\end{equation}
The last identity follows from $\grad L_k\phi=L_k\grad\phi+Q_k^\top\grad\phi$.

The density-weighted bulk term obeys
\begin{equation}\label{eq:bulkcancel}
 \mathscr V_k\int_{\cO}\rho F_\eps(\phi)\dx
 =-\int_{\cO} L_k[\rho F_\eps(\phi)]\dx=0.
\end{equation}
Consequently its second variation along the same noise field is also zero.
This cancellation includes the mixed density--phase It\^o terms.

\begin{proposition}[Energy identity for smooth regularized solutions]
\label{prop:energy}
Suppose a smooth solution of the system with potential $F_\eps$ exists on
an interval, all integrations by parts are justified, and
\labelcref{eq:boundary} holds. Then
\begin{equation}\label{eq:energyidentity}
 \mathrm d\cE_\eps+\cD\dt
 =\sum_{k=1}^N\cN_k\,\mathrm dB_t^k
   +\cN_0\,\mathrm dW_t+\cR\dt.
\end{equation}
The coefficients in \labelcref{eq:noiseenergy,eq:noiseenergy0,eq:Rdef} do not
involve derivatives of the potential.
\end{proposition}
\begin{proof}
The deterministic variations in
\labelcref{eq:detkinetic,eq:detphase} sum to $-\cD$.
For each transport direction, \labelcref{eq:Vaction} and
$\int_{\cO} L_kh\dx=0$ give
\begin{align*}
 \mathscr V_k\int_{\cO}\tfrac12\rho|u|^2\dx
 &=-\tfrac12\int_{\cO} L_k(\rho|u|^2)\dx
   +\int_{\cO}\rho u^\top Q_ku\dx
   =\int_{\cO}\rho u^\top S_ku\dx,\\
 \mathscr V_k\int_{\cO}\tfrac12z^\top Az\dx
 &=-\tfrac12\int_{\cO} L_k(z^\top Az)\dx
   -\int_{\cO} z^\top H_kz\dx
   =-\int_{\cO} z^\top H_kz\dx,\\
 \mathscr V_k\int_{\cO}\rho F_\eps(\phi)\dx&=0.
\end{align*}
Differentiating these quadratic expressions once more yields
\begin{align*}
 \mathscr V_k\int_{\cO}\rho u^\top S_ku\dx
 &=\int_{\cO}\rho u^\top
    (L_kS_k+Q_k^\top S_k+S_kQ_k)u\dx,\\
 \mathscr V_k\left[-\int_{\cO} z^\top H_kz\dx\right]
 &=\int_{\cO} z^\top
    (-L_kH_k+Q_kH_k+H_kQ_k^\top)z\dx.
\end{align*}
Thus $\mathscr V_k\cE_\eps=\cN_k$ and the transport correction is
$\tfrac12\sum_k\mathscr V_k\cN_k$.
The independent It\^o term contributes
\[
 \sigma\int_{\cO}\rho|u|^2\dx\,\mathrm dW_t
 +\frac{\sigma^2}{2}\int_{\cO}\rho|u|^2\dx\,\mathrm dt,
 \qquad [B^k,W]=0.
\]
Combining the drift and martingale terms gives
\labelcref{eq:energyidentity}.
\end{proof}

\begin{lemma}[Energy control of the noise]\label{lem:energybounds}
Assume $\rhomin\le\rho\le\rhomax$ and $F_\eps\ge0$. There is a constant
$C$, independent of $\eps$, such that
\begin{equation}\label{eq:coeffbound}
 \sum_{k=1}^N|\cN_k|^2+|\cN_0|^2\le C\cE_\eps^2,
 \qquad |\cR|\le C\cE_\eps.
\end{equation}
It depends on $A$, the density bounds, $\sigma$, and the prescribed fields
through their $W^{2,\infty}$ norms.
\end{lemma}
\begin{proof}
All matrices in \labelcref{eq:SH,eq:Kkin,eq:Kphase} are bounded. Both
$\int\rho|u|^2$ and $\int|z|^2$ are bounded by a constant times $\cE_\eps$,
by \labelcref{eq:elliptic}. The claim follows by summing a finite number of
quadratic expressions.
\end{proof}

\begin{proposition}[Energy moments]\label{prop:moments}
Let a smooth regularized solution or a progressively measurable
approximation satisfy \labelcref{eq:energyineq} with $\cE=\cE_\eps$ and
$\cE_0=\cE_\eps(0)$. It suffices that the inequality hold almost surely
for almost every terminal time and that its drift integral and continuous
local martingale be well defined. Under \labelcref{eq:coeffbound},
\begin{equation}\label{eq:moments}
 \E\esssup_{0<t<T}\cE_\eps(t)^p
 +\E\left(\int_0^T\cD(s)\ds\right)^p
 \le C_{p,T}(1+\cE_\eps(0)^p),\qquad p\ge2.
\end{equation}
The bound is uniform in $\eps$ whenever the initial energies are uniformly
bounded. No smallness of the noise coefficients is needed for this estimate.
\end{proposition}
\begin{proof}
The supremum of the right-hand side of \labelcref{eq:energyineq} is
finite on each compact interval where its integrals are defined, so
$\cE_\eps$ is locally integrable in time almost surely. Choose $C$ as in
$|\cR|\le C\cE_\eps$ and define the continuous nondecreasing adapted process
\[
 X(t)=\cE_0+\sup_{s\le t}|M_E(s)|+
                  C\int_0^t\cE_\eps(s)\ds .
\]
For almost every $s$, \labelcref{eq:energyineq} bounds $\cE_\eps(s)$
and $\int_0^s\cD$ separately by $X(s)$. By monotonicity of $X$ and
continuity of the dissipation integral, for every $t>0$ both
$\esssup_{0<s<t}\cE_\eps(s)$ and $\int_0^t\cD$ are bounded by $X(t)$.
Set $\tau_R=\inf\{s:X(s)\ge R\}\wedge T$. For $p\ge2$,
the Burkholder--Davis--Gundy inequality, \labelcref{eq:coeffbound}, and
H\"older's inequality in time give
\[
 \E\sup_{s\le t\wedge\tau_R}|M_E(s)|^p
 \le C_p\,\E\left(\int_0^{t\wedge\tau_R}\cE_\eps(s)^2\ds\right)^{p/2}
 \le C_{p,T}\int_0^t \E X(s\wedge\tau_R)^p\ds.
\]
The $p$th moment of $\int_0^{t\wedge\tau_R}\cE_\eps(s)\ds$ satisfies
the same final bound by H\"older's inequality. Substitution into the definition
of $X$ and Gronwall's inequality give
$\E X(t\wedge\tau_R)^p\le C_{p,T}\cE_0^p$, independently of $R$.
Fatou's lemma at $t=T$ yields both estimates in \labelcref{eq:moments}.
On a local existence interval the same argument applies up to any
additional localizing stopping time.
\end{proof}

\subsection{Logarithmic-potential estimates}\label{sec:singular}

\begin{lemma}[A weighted Poincar\'e bound]\label{lem:poincare}
If $\rhomin\le \varrho\le\rhomax$, $f\in H^1(\cO)$, and
$\int_{\cO} \varrho(f-\vartheta)\dx=0$, then
\begin{equation}\label{eq:weightedPoincare}
 \norm{f}_{H^1}\le C\bigl(\norm{\grad f}_{L^2}+|\vartheta|\bigr).
\end{equation}
The constant depends only on the domain and the density bounds.
\end{lemma}
\begin{proof}
Set $\overline f=|\cO|^{-1}\int_{\cO}f\dx$. Then
\[
 (\overline f-\vartheta)\int_{\cO}\varrho\dx
 =-\int_{\cO}\varrho(f-\overline f)\dx,
 \qquad
 |\overline f-\vartheta|
 \le C\|f-\overline f\|_2\le C\|\grad f\|_2.
\]
Hence $\|f\|_{H^1}\le C(\|\grad f\|_2+|\vartheta|)$.
\end{proof}
After the spatial Galerkin limit, the full chemical relation is
\begin{equation}\label{eq:regmu}
 -\diver(A\grad\phi_\eps)
   +\rho_\eps\beta_\eps(\phi_\eps)
 =\rho_\eps(\mu_\eps+\lambda_1\phi_\eps).
\end{equation}
The nonlinear tests below are applied to this full equation. The
approximation order is $n\to\infty$ at fixed $\eps$, followed by
$\eps\to0$.

\begin{lemma}[A uniform monotonicity inequality]\label{lem:betaMean}
For fixed $\vartheta\in(-1,1)$ there exist $c_\vartheta>0$ and
$C_\vartheta<\infty$, independent of sufficiently small $\eps$, such that
\begin{equation}\label{eq:betamean}
 \beta_\eps(s)(s-\vartheta)
 \ge c_\vartheta|\beta_\eps(s)|-C_\vartheta,
 \qquad s\in\R.
\end{equation}
\end{lemma}
\begin{proof}
Choose $a\in(|\vartheta|,1)$. For $s\ge a$ the factors have the same
sign and $s-\vartheta\ge a-|\vartheta|$; for $s\le-a$ the corresponding
negative factors give the same bound. On $[-a,a]$, $\beta_\eps=\beta$ for
small enough $\eps$ and is uniformly bounded. Combining the three regions
proves the inequality.
\end{proof}

\begin{proposition}[Chemical-potential bound]\label{prop:mu}
Suppose regularized solutions preserve the density bounds and
\labelcref{eq:conservation}, satisfy \labelcref{eq:regmu}, and have the uniform
energy moments \labelcref{eq:moments}. Then
\begin{equation}\label{eq:muuniform}
 \sup_\eps\E\left(\int_0^T\norm{\mu_\eps}_{H^1}^2\dt\right)^p<\infty,
 \qquad p\ge1.
\end{equation}
\end{proposition}
\begin{proof}
Test \labelcref{eq:regmu} by $\phi_\eps-\vartheta_0$ to obtain
\begin{align}
 &\int_{\cO}\rho_\eps\beta_\eps(\phi_\eps)(\phi_\eps-\vartheta_0)\dx
 \nonumber\\
 &\quad=\int_{\cO}\rho_\eps\mu_\eps(\phi_\eps-\vartheta_0)\dx
       +\lambda_1\int_{\cO}\rho_\eps\phi_\eps(\phi_\eps-\vartheta_0)\dx
       -\int_{\cO} A\grad\phi_\eps\cdot\grad\phi_\eps\dx.
 \label{eq:mutest}
\end{align}
Since $\int\rho_\eps(\phi_\eps-\vartheta_0)=0$, the first right-hand term is
unchanged if the ordinary spatial mean of $\mu_\eps$ is subtracted.
By \cref{lem:betaMean} and Poincar\'e's inequality,
\begin{equation}\label{eq:betaL1}
 \norm{\beta_\eps(\phi_\eps)}_{L^1}
 \le C\left[1+\norm{\phi_\eps}_{H^1}^2
       +\norm{\grad\mu_\eps}_2\norm{\phi_\eps}_{H^1}\right].
\end{equation}
Testing \labelcref{eq:regmu} by $1$ shows that the weighted mean
$\langle\mu_\eps\rangle_{\rho_\eps}=M_0^{-1}\int\rho_\eps\mu_\eps$
satisfies
\[
 |\langle\mu_\eps\rangle_{\rho_\eps}|
 \le C\bigl(1+\norm{\beta_\eps(\phi_\eps)}_{L^1}\bigr).
\]
A weighted Poincar\'e estimate then gives
\begin{equation}\label{eq:mupoint}
 \norm{\mu_\eps}_{H^1}
 \le C\left[1+\norm{\phi_\eps}_{H^1}^2
       +(1+\norm{\phi_\eps}_{H^1})\norm{\grad\mu_\eps}_2\right].
\end{equation}
By \cref{lem:poincare}, $\norm{\phi_\eps}_{H^1}^2\le C\cE_\eps$.
Squaring \labelcref{eq:mupoint}, integrating, and using the energy and
dissipation moments proves the assertion. For higher $p$, use the higher
energy moments before applying H\"older's inequality. All constants remain
independent of $\eps$.
\end{proof}

\begin{proposition}[Higher spatial integrability and capillary stress]
\label{prop:phaseWp}
Set
\[
 \mathcal P_3=[2,6],\qquad \mathcal P_2=[2,\infty).
\]
Here every $p\in\mathcal P_2$ is finite. Under the hypotheses of
\cref{prop:mu}, for each fixed $p\in\mathcal P_d$ and every moment
order $\ell\ge1$,
\begin{align}
 \sup_{\eps}\E\left(\int_0^T
     \|F_\eps'(\phi_\eps)\|_{L^p}^2\dt\right)^\ell
 &<\infty,\label{eq:betaLpstrengthened}\\
 \sup_{\eps}\E\left(\int_0^T
     \|\phi_\eps\|_{W^{2,p}}^2\dt\right)^\ell
 &<\infty.\label{eq:phaseWpstrengthened}
\end{align}
In particular, in both dimensions,
\begin{equation}\label{eq:stressL2strengthened}
 \sup_{\eps}\E\left(\int_0^T
        \|\stress(\phi_\eps)\|_{L^2}^2\dt\right)^\ell<\infty.
\end{equation}
The singular solution constructed in \cref{thm:main} satisfies the
corresponding bounds with $F'(\phi)$ and $\phi$ in place of their
regularized counterparts. In particular,
$\phi\in L^2(0,T;W^{2,6}(\cO))$ and
$\stress(\phi)\in L^2(0,T;L^2(\cO;\R^{d\times d}))$ almost surely.
All regularized estimates concern the full spatial solutions, obtained
after the limit $n\to\infty$ at fixed $\eps$; their constants are
uniform in sufficiently small $\eps$.
\end{proposition}
\begin{proof}
Fix $p\in\mathcal P_d$ and set $T_M(z)=\max(-M,\min(M,z))$. Test the full chemical relation with
\[
 \eta_M=|T_M(\beta_\eps(\phi_\eps))|^{p-2}
                   T_M(\beta_\eps(\phi_\eps)).
\]
For fixed $\eps,M$ this is an admissible $H^1$ test in the full
chemical relation. Its outer map is Lipschitz because $p\ge2$ and
$T_M$ has bounded range. The gradient contribution is nonnegative.
Writing $b=\beta_\eps(\phi_\eps)$,
$g=\mu_\eps+\lambda_1\phi_\eps$, and
$\dd\gamma_\eps=\rho_\eps\dx$, H\"older's inequality gives
\[
 \|T_Mb\|_{L^p(\gamma_\eps)}^p
 \le\int_{\cO} g\,|T_Mb|^{p-2}T_Mb\dd\gamma_\eps
 \le\|g\|_{L^p(\gamma_\eps)}\|T_Mb\|_{L^p(\gamma_\eps)}^{p-1}.
\]
Division when the truncated norm is nonzero, followed by monotone
convergence, yields
\begin{equation}\label{eq:betaLppointstrengthened}
 \|\beta_\eps(\phi_\eps)\|_{L^p}
 \le\left(\frac{\rhomax}{\rhomin}\right)^{1/p}
       \|\mu_\eps+\lambda_1\phi_\eps\|_{L^p}.
\end{equation}
For the stated range of exponents, $H^1(\cO)\hookrightarrow L^p(\cO)$.
Thus \cref{prop:mu}, the energy moments, and the weighted Poincar\'e
bound prove \labelcref{eq:betaLpstrengthened}. The constant depends on the fixed exponent $p$.

The standard $L^p$ regularity estimate for the homogeneous conormal
problem is
\begin{equation}\label{eq:conormalWpstrengthened}
 \|z\|_{W^{2,p}}
 \le C_p\bigl(\|\diver(A\grad z)\|_{L^p}
                         +\|z\|_{L^p}\bigr).
\end{equation}
For this constant positive matrix, the change of variables
$y=A^{-1/2}x$ reduces the operator to the Laplacian and the homogeneous
conormal condition to the homogeneous Neumann condition on the
transformed smooth domain. The usual Neumann $W^{2,p}$ estimate,
with the $L^p$ term retaining the constant mode, gives
\labelcref{eq:conormalWpstrengthened}; see
\citep[Chapter~2]{Grisvard2011}.
Apply it to \labelcref{eq:regmu}. Since the density is a bounded
multiplier,
\[
 \|\phi_\eps\|_{W^{2,p}}
 \le C_p\bigl(\|\mu_\eps\|_{L^p}
             +\|F_\eps'(\phi_\eps)\|_{L^p}
             +\|\phi_\eps\|_{L^p}\bigr).
\]
The preceding bounds prove \labelcref{eq:phaseWpstrengthened}.

Choose $p=6$ in dimension three and any fixed $p>2$ in dimension two.
Then $W^{2,p}(\cO)\hookrightarrow W^{1,\infty}(\cO)$, so
\[
 \int_0^T\|\stress(\phi_\eps)\|_2^2\dt
 \le\|A\|^2\esssup_{t\le T}\|\grad\phi_\eps(t)\|_2^2
                  \int_0^T\|\grad\phi_\eps\|_\infty^2\dt.
\]
H\"older's inequality in probability and the preceding estimates with
moment order $2\ell$ prove \labelcref{eq:stressL2strengthened}.

For the singular solution the chemical-potential moment estimate is
retained in the singular-potential passage. The same truncated argument
is valid directly in its full chemical relation. Indeed,
$s\mapsto T_M(\beta(s))$ on $(-1,1)$ extends by the constants $-M$
and $M$ to a globally Lipschitz nondecreasing function on $\R$.
Its composition with $\phi\in H^1$ is therefore an admissible test;
the a.e. constraint $|\phi|<1$ identifies that composition with
$T_M(\beta(\phi))$. Repeating
\labelcref{eq:betaLppointstrengthened},
\labelcref{eq:conormalWpstrengthened}, and the stress estimate proves
all the asserted singular bounds.
\end{proof}

\begin{lemma}[Identification of the singular graph]\label{lem:graph}
Suppose $\eps_n\downarrow0$, $\phi_n\to\phi$ in measure on a finite
measure space, and $\{\beta_{\eps_n}(\phi_n)\}$ is bounded in $L^2$.
Then $|\phi|<1$ almost everywhere and
$\beta_{\eps_n}(\phi_n)\rightharpoonup\beta(\phi)$ in $L^2$.
\end{lemma}
\begin{proof}
From any subsequence extract a further one with almost-everywhere
convergence of $\phi_n$. At a point of convergence where $\phi\ge1$,
for each fixed $0<a<1$, eventually
$\phi_n\ge a$ and $\eps_n<1-a$. Monotonicity gives
$\beta_{\eps_n}(\phi_n)\ge\beta(a)$. Sending $a\uparrow1$ shows
divergence to $+\infty$. Fatou's lemma and the uniform $L^2$ bound
exclude such a set of positive measure. The argument for $\phi\le-1$
is identical. At points with $|\phi|<1$, the regularization is eventually
inactive, so the singular derivatives converge to $\beta(\phi)$.
The $L^2$ bound gives uniform integrability in $L^1$; hence the
derivatives converge in $L^1$ along this further subsequence. Testing
against bounded functions identifies any weak $L^2$ limit, and
weak compactness gives the asserted convergence of the original sequence.
\end{proof}

The singular-derivative bound excludes the pure phases almost everywhere,
although the logarithmic energy remains finite at $\pm1$.

\subsection{Weighted finite-mode compactness}\label{sec:weighted}\label{sec:compactness}

Inverting a positive mass matrix gives the best approximation to a field
in a finite-dimensional space for the weighted $L^2$ norm. Uniform
equivalence with the ordinary $L^2$ norm bounds the approximation error
by the ordinary high-mode tail. In the stochastic application the time
estimates come from semimartingale equations for fixed spatial tests.

Let $\mathscr H$ be a closed subspace of $L^2(\cO;\R^m)$, and let
$\mathscr V\hookrightarrow\mathscr H$ be a dense compact Hilbert embedding.
Choose an orthonormal basis $(e_i)_{i\ge1}$ of $\mathscr H$ with
$e_i\in\mathscr V$, and let $P_K$ denote its first-$K$ orthogonal projection.
Compactness of the embedding implies
\begin{equation}\label{eq:tailcompact}
 \eta_K:=\sup_{\norm{z}_{\mathscr V}\le1}
       \norm{(I-P_K)z}_{\mathscr H}\longrightarrow0.
\end{equation}
Indeed, $P_K\to I$ strongly on $\mathscr H$ and the contractions $I-P_K$
converge uniformly on the compact closure of the unit ball of $\mathscr V$.
For a spectral basis, $\eta_K$ can also be estimated using the corresponding
eigenvalues, but no spectral rate is needed below.

\begin{lemma}[Finite-mode recovery through a positive weight]
\label{lem:masscompact}
Let $z_n$ be bounded in $L^2(0,T;\mathscr V)$. Let $\mathsf W_n(t,x)$ be
measurable symmetric $m\times m$ matrices such that, uniformly in $n,t,x$,
\begin{equation}\label{eq:weightcoercive}
 c_* I\le\mathsf W_n(t,x)\le c^* I,
 \qquad 0<c_*\le c^*<\infty.
\end{equation}
For each fixed $K$, suppose the matrix and vector paths
\begin{equation}\label{eq:masscoords}
 M_{n,K}^{ij}(t)=(\mathsf W_n(t)e_j,e_i),\qquad
 h_{n,K}^{i}(t)=(\mathsf W_n(t)z_n(t),e_i),\quad 1\le i,j\le K,
\end{equation}
are relatively compact in $C([0,T];\R^{K\times K})$ and
$L^2(0,T;\R^K)$, respectively. Then $(z_n)$ is relatively compact in
$L^2(0,T;\mathscr H)$.
No strong spatial convergence of $\mathsf W_n$ is required.
\end{lemma}
\begin{proof}
The eigenvalues of $M_{n,K}$ lie in $[c_*,c^*]$, since for $a\in\R^K$,
\[
 a^\top M_{n,K}a
 =\int_{\cO}\Big(\sum_ia_ie_i\Big)^\top
       \mathsf W_n\Big(\sum_ja_je_j\Big)\dx.
\]
In particular, $\norm{M_{n,K}^{-1}}\le c_*^{-1}$ independently of $K$.
Define a reconstructed low-mode field by
\begin{equation}\label{eq:reconstruct}
 \widehat z_{n,K}(t)
 =\sum_{i=1}^K\big[M_{n,K}(t)^{-1}h_{n,K}(t)\big]_i e_i.
\end{equation}
For almost every $t$, equip $\mathscr H$ with the inner product
$(a,b)_{n,t}=(\mathsf W_n(t)a,b)$ and denote its norm by
$\|\cdot\|_{n,t}$. The mass-matrix equation gives
\[
 (z_n-\widehat z_{n,K},h)_{n,t}=0,\qquad
 h\in\operatorname{span}\{e_1,\ldots,e_K\}.
\]
Thus $\widehat z_{n,K}$ is the weighted orthogonal projection.
The ordinary projection $P_Kz_n$ is an admissible competitor, giving
\begin{equation}\label{eq:reconstructerror}
 \norm{z_n-\widehat z_{n,K}}_{\mathscr H}
 \le c_*^{-1/2}\norm{z_n-P_Kz_n}_{n,t}
 \le\sqrt{\frac{c^*}{c_*}}\,
                 \norm{(I-P_K)z_n}_{\mathscr H}.
\end{equation}
After time integration,
\begin{equation}\label{eq:reconstructuniform}
 \sup_n\norm{z_n-\widehat z_{n,K}}_{L^2_t\mathscr H}
 \le\sqrt{\frac{c^*}{c_*}}\,\eta_K
                  \sup_n\norm{z_n}_{L^2_t\mathscr V}
 \longrightarrow0.
\end{equation}

For fixed $K$, inversion is continuous and uniformly bounded on the
positive matrices in \labelcref{eq:weightcoercive}. The hypotheses therefore
make $\widehat z_{n,K}$ relatively compact in $L^2_t\mathscr H$.
For example, if $M_{n,K}\to M_K$ uniformly and $h_{n,K}\to h_K$ in
$L^2_t$, then
\[
 \norm{M_{n,K}^{-1}h_{n,K}-M_K^{-1}h_K}_{L^2_t}
 \le c_*^{-1}\norm{h_{n,K}-h_K}_{L^2_t}
 +\norm{M_{n,K}^{-1}-M_K^{-1}}_{C_t}\norm{h_K}_{L^2_t}.
\]
A diagonal subsequence for $K=1,2,\ldots$, together with
\labelcref{eq:reconstructuniform}, proves compactness of $z_n$.
The projection estimate is uniform in the number $K$ of retained modes.
\end{proof}

\begin{remark}[Solenoidal fields and random metrics]
The multiplication $\mathsf W_n z_n$ need not belong to $\mathscr H$.
Only its pairings with the basis of $\mathscr H$ are used. Consequently
\cref{lem:masscompact} applies to solenoidal velocities even though
$\rho_nu_n$ need not be solenoidal. It also applies, after localization,
to pulled-back weights $\mathsf W_n=\varrho_ng_n$, where $g_n$ is a bounded
positive random metric, provided the matrix-coordinate hypothesis is
verified. The physical-coordinate application below uses simply
$\mathsf W_n=\rho_n I$ and avoids a metric transformation.
\end{remark}

\begin{corollary}[A probabilistic version]\label{cor:masstight}
Suppose the weights satisfy \labelcref{eq:weightcoercive} almost surely,
$\norm{z_n}_{L^2_t\mathscr V}$ is bounded in probability, and, for each
fixed $K$, the laws of $M_{n,K}$ and $h_{n,K}$ are tight in the two
spaces of \cref{lem:masscompact}. Then the laws of $z_n$ are tight in
the strong topology of $L^2(0,T;\mathscr H)$.
\end{corollary}
\begin{proof}
Fix $\delta>0$. Choose a deterministic bound on
$\norm{z_n}_{L^2_t\mathscr V}$ outside an event of probability at most
$\delta/2$. Enumerate the matrix and vector coordinates for all $K$.
By marginal tightness, put the $\ell$th coordinate in a compact set
outside an event of probability at most $\delta 2^{-\ell-1}$.
On the intersection of these events every sequence admits a diagonal
subsequence for all finite coordinate blocks. The proof of
\cref{lem:masscompact} shows that the set of possible $z_n$ on this
intersection is relatively compact in $L^2_t\mathscr H$. Its closure is
compact and has probability at least $1-\delta$ for each $n$.
This proves tightness on the original stochastic bases.
\end{proof}

We next obtain the fixed-test time estimates needed for the stochastic application.

Consider a sequence of full spatial stochastic solutions satisfying
\labelcref{eq:weakrho,eq:weakq,eq:weakj}, with potentials $F_{\eps_n}$
or $F$, uniform density bounds, the mass identities, and uniform energy
moments. Allow the noise fields $b_{k,n}$ and amplitudes $\sigma_n$ to vary,
with fixed $N$ and uniform $W^{2,\infty}$ and absolute-value bounds,
respectively. Write $q_n=\rho_n\phi_n$, $j_n=\rho_nu_n$,
and let $\cE_n$ denote the energy for the corresponding potential.
For a zero independent-noise coefficient the corresponding integrand
is omitted or set equal to zero.

\begin{lemma}[Tightness of tested masses and momenta]\label{lem:coordtime}
For every fixed smooth scalar $f$ and every fixed smooth solenoidal
compactly supported $v$, the scalar paths
\[
 (\rho_n,f),\qquad(q_n,f),\qquad(j_n,v)
\]
are tight in $C([0,T];\R)$. More precisely, for every $p>2$ there is
$C_{p,f,v,T}$ independent of $n$ such that each of these paths $X_n$
satisfies
\begin{equation}\label{eq:coordinc}
 \E|X_n(t)-X_n(s)|^p\le C_{p,f,v,T}|t-s|^{p/2},
 \qquad 0\le s\le t\le T.
\end{equation}
The initial tested values are assumed uniformly bounded, as is the case
for the fixed initial data used here.
\end{lemma}
\begin{proof}
Each weak identity has the form
\[
 X_n(t)=X_n(0)+\int_0^ta_n(s)\dd s
             +\sum_{k\in I_\sigma}\int_0^tg_{n,k}(s)\dd\mathcal B_n^k(s),
\]
with $\mathcal B_n$ the driving Brownian motion on the $n$th basis.
For density one has
\[
 |a_n|\le C_f(1+\norm{u_n}_2),\qquad
 \sum_k|g_{n,k}|^2\le C_f.
\]
For the weighted phase, boundedness of $m$, the weighted Poincar\'e
bound, and Cauchy--Schwarz give
\[
 |a_n|\le C_f(1+\cE_n+\norm{\grad\mu_n}_2),\qquad
 \sum_k|g_{n,k}|^2\le C_f\cE_n.
\]
For the tested momentum, the capillary stress is estimated in $L^1$;
no $H^2$ estimate of the phase is needed for this step. Specifically,
\[
 |a_n|\le C_v(1+\cE_n+\norm{\mathbb D u_n}_2),\qquad
 \sum_k|g_{n,k}|^2\le C_v\cE_n.
\]
Here derivatives up to the second order of the fixed test appear only
in deterministic constants. Hence
\begin{equation}\label{eq:coordintegrability}
 \sup_n\E\left(\int_0^T|a_n|^2\dt\right)^{p/2}
 +\sup_n\E\esssup_{t\le T}
       \left(\sum_k|g_{n,k}(t)|^2\right)^{p/2}<\infty.
\end{equation}
The drift increment is bounded by
$|t-s|^{1/2}(\int_s^t|a_n|^2)^{1/2}$. BDG gives the same
$|t-s|^{p/2}$ factor for the martingale increment. This proves
\labelcref{eq:coordinc}. Kolmogorov's criterion gives tightness in the
continuous-path space, and in each lower H\"older topology permitted
by $\alpha<1/2-1/p$. All stochastic integrands are adapted fixed-test
coefficients from the weak equations.
\end{proof}

\begin{proposition}[Velocity and phase compactness from the weak equations]
\label{prop:strongtight}
Under the hypotheses preceding \cref{lem:coordtime}, the laws of
$(u_n,\phi_n)$ are tight in
\begin{equation}\label{eq:strongspace}
 L^2(0,T;L^2(\cO;\R^d))\times L^2(0,T;L^2(\cO)),
\end{equation}
with both factors carrying their strong topologies.

\end{proposition}
\begin{proof}
Choose a smooth compactly supported solenoidal orthonormal basis $(e_i)$
of $\HH$ by Gram--Schmidt from a countable dense collection. Each
$e_i\cdot e_j$ is a legitimate scalar density test. For the velocity
application of \cref{cor:masstight}, set
\[
 \mathscr H=\HH,\qquad\mathscr V=\VV,\qquad
 \mathsf W_n=\rho_n I,
\]
so that
\begin{equation}\label{eq:velocitymassmatrix}
 M_{n,K}^{ij}=(\rho_n,e_j\cdot e_i),\qquad
 h_{n,K}^{i}=(j_n,e_i).
\end{equation}
The matrix and vector coordinates are tight in $C_t$ by
\cref{lem:coordtime}; the vector coordinates are therefore also tight in
$L^2_t$. The norm $\norm{u_n}_{L^2_t\VV}$ is bounded in probability by
Korn's inequality and the dissipation moments. The density lower bound
makes the mass matrices uniformly coercive. The corollary yields strong
velocity tightness.

For the phase, take $\mathscr H=L^2(\cO)$,
$\mathscr V=H^1(\cO)$, and a smooth scalar orthonormal basis $(w_i)$.
The corresponding coordinates are
\begin{equation}\label{eq:phasemassmatrix}
 M_{n,K}^{ij}=(\rho_n,w_jw_i),\qquad
 h_{n,K}^{i}=(q_n,w_i).
\end{equation}
They are tight by the same lemma. The energy and the weighted mean
control $\norm{\phi_n}_{L^2_tH^1}$ in probability. Apply
\cref{cor:masstight} again. Joint tightness follows from the two marginal
compact sets and the union bound.
\end{proof}

\begin{remark}[Order of the compactness arguments]\label{rem:noncircular}
The scalar density tests $(\rho_n,e_i\cdot e_j)$ and $(\rho_n,w_iw_j)$
give tight mass-matrix entries. These entries and the tested momenta
$(j_n,e_i)$ and phase masses $(q_n,w_i)$ give strong velocity and
phase tightness. Strong density convergence
is obtained later by transport renormalization. 
\end{remark}

\begin{remark}[Role of the positive density bound]
The reconstruction constant is $\sqrt{c^*/c_*}$. The argument combines
this positive lower bound with compact time laws for the mass matrices
and tested momenta. It provides a finite-mode alternative to the
time-translation approach in \citep{Simon1986}.
\end{remark}

\subsection{Stochastic product identities}

\begin{lemma}[A variational It\^o product rule]\label{lem:variationalproduct}
Let $\mathscr V\hookrightarrow\mathscr H\hookrightarrow\mathscr V'$
be a Hilbert triple with finite-rank orthogonal projections bounded on
$\mathscr V$ and converging strongly there. Suppose
\[
 \mathrm dY=F\dt+\sum_{\ell\in I_\sigma}H_\ell\,\mathrm d\mathcal B_t^\ell
 \quad\text{in }\mathscr V',
\]
where $Y\in C_t\mathscr V'\cap L^\infty_t\mathscr H$,
$F\in L^1_t\mathscr V'$, $H_\ell\in L^2_t\mathscr H$, locally in
probability. Let $w\in C_t\mathscr V$ be an adapted semimartingale with
$\mathrm dw=a\dt+\sum_\ell c_\ell\,\mathrm d\mathcal B^\ell$ in
$\mathscr V$, with $a\in L^1_t\mathscr V$ and
$c_\ell\in L^2_t\mathscr V$. All coefficients are progressively measurable. Then
\begin{align}
 \mathrm d(Y,w)={}&\left[\dual{F}{w}+(Y,a)
                       +\sum_\ell(H_\ell,c_\ell)\right]\dt
 \nonumber\\
 &+\sum_\ell\bigl[(H_\ell,w)+(Y,c_\ell)\bigr]
                                    \,\mathrm d\mathcal B_t^\ell.
 \label{eq:variationalproduct}
\end{align}
The equality holds after the usual norm localizations and therefore on
the whole finite interval when the stated norms are almost surely finite.
\end{lemma}
\begin{proof}
Apply the ordinary finite-dimensional product formula to the finite sum
\[
 (Y,P_mw)=\sum_{i\le m}(Y,e_i)(w,e_i).
\]
The projected tests converge
uniformly in time in $\mathscr V$: their convergence is uniform on the
compact image of the continuous path $w$. The deterministic pairing with
$F$ therefore passes by its $L^1_t\mathscr V'$ bound. The coefficients
$P_ma,P_mc_\ell$ converge in $L^1_t\mathscr V$ and
$L^2_t\mathscr V$, respectively. After localization, BDG passes the
martingale terms using $Y\in L^\infty_t\mathscr H$ and
$H_\ell\in L^2_t\mathscr H$. Cauchy--Schwarz passes each mixed
variation $(H_\ell,P_mc_\ell)$. This proves
\labelcref{eq:variationalproduct}. Weak $\mathscr H$ continuity of $Y$,
following from $C_t\mathscr V'$ and the bounded $\mathscr H$ norm,
gives the continuous version of the scalar pairing.
\end{proof}

For later energy limits, let $z_n\to z$ in $L^2(\QT)$ and let $K(x)$
be a bounded matrix. Then
\begin{equation}\label{eq:quadraticL1}
 \int_0^T\left|\int_{\cO}
    (z_n^\top K z_n-z^\top K z)\dx\right|\dt
 \le \|K\|_\infty\|z_n-z\|_{L^2(\QT)}
     \bigl(\|z_n\|_{L^2(\QT)}+\|z\|_{L^2(\QT)}\bigr).
\end{equation}
For $z_n=\sqrt{\rho_n}u_n$ and $z_n=\grad\phi_n$, this estimate
controls the quadratic coefficients of the energy. Their higher moments
upgrade convergence in measure to $L^2(\Prob\otimes\mathrm dt)$
convergence by Vitali's theorem.

\section{Construction of martingale solutions}
\label{sec:construction}

We construct regularized solutions by a Galerkin scheme in stochastic
reference coordinates. The test spaces are fixed in these coordinates.
After the spatial limit, the variational product rule recovers the
physical weak equations. We then let the regularization parameter tend
to zero and prove \cref{thm:main}.

\subsection{Reference-coordinate Galerkin approximation}\label{subsec:galerkin}
Let $\Phi_t$ be the prescribed-noise flow
\begin{equation}\label{eq:flow}
 \mathrm d\Phi_t(x)=\sum_kb_k(\Phi_t(x))\circ\mathrm dB_t^k,
 \qquad\Phi_0(x)=x.
\end{equation}
For the finite family of fields in \labelcref{eq:noisecompact}, smooth
stochastic-flow theory~\citep{Kunita1990} gives a volume-preserving
$C^\infty$ diffeomorphism and its inverse on every finite time interval.
There is a fixed boundary collar on which both maps are the identity.
All finite moments of their supremum norms of any prescribed finite spatial
order are finite. Only finitely many such orders are used below. Define
\begin{equation}\label{eq:actions}
 T_tf=f\circ\Phi_t^{-1},\qquad
 U_tw=(J_tw)\circ\Phi_t^{-1},\qquad J_t=D\Phi_t.
\end{equation}
The vector action preserves solenoidality and zero trace. Put
\begin{equation}\label{eq:randommatrices}
 A_t=J_t^{-1}AJ_t^{-\top},\qquad
 M_t=J_t^{-1}J_t^{-\top},\qquad g_t=J_t^\top J_t.
\end{equation}
All are reference-coordinate fields. For example,
\begin{equation}\label{eq:metric}
 \int_{\cO}\rho|u|^2\dx=\int_{\cO} \varrho\,v^\top g_tv\dx,
 \quad \varrho=\rho\circ\Phi_t,\quad v=U_t^{-1}u.
\end{equation}
The pullback of the density equation is
\begin{equation}\label{eq:pullbackrho}
 \partial_t \varrho+\diver(\varrho v)=0,\qquad
 v=(D\Phi_t)^{-1}(u\circ\Phi_t),\qquad \varrho(0)=\rho_0.
\end{equation}
It will be preserved in the spatial limit in the renormalized sense.

The norm of $U_t^{\pm1}$ on $H^1$ is bounded by a polynomial in a
finite number of flow and inverse-flow norms. Analogous bounds hold for
$T_t^{\pm1}$ on $H^1$ and $H^2$.

The metric has a particularly useful zero-order stochastic differential.
Define
\begin{equation}\label{eq:metriccoef}
 \mathfrak G_{k,t}=2J_t^\top(S_k\circ\Phi_t)J_t,
 \qquad
 \mathfrak K_{k,t}=J_t^\top(K_k^u\circ\Phi_t)J_t.
\end{equation}
Then
\begin{equation}\label{eq:metricIto}
 \mathrm dg_t=\sum_k\mathfrak G_{k,t}\,\mathrm dB_t^k
                  +\sum_k\mathfrak K_{k,t}\dt.
\end{equation}
Indeed, $\mathrm dJ_t=\sum_k(Q_k\circ\Phi_t)J_t\circ\mathrm dB_t^k$;
applying the product rule to $J_t^\top J_t$ and differentiating its noise
coefficient gives \labelcref{eq:metricIto}. Similarly,
\begin{equation}\label{eq:anisometricIto}
 \mathrm dA_t=-2\sum_kJ_t^{-1}(H_k\circ\Phi_t)J_t^{-\top}\,\mathrm dB_t^k
       +\sum_kJ_t^{-1}(K_k^\phi\circ\Phi_t)J_t^{-\top}\dt.
\end{equation}
Both the martingale and drift parts of $g_t$ enter the coordinate
equations.

For estimates involving ellipticity, we use the events
$\{\Lambda_T\le R\}$, where
\[
 \Lambda_t=1+\sup_{s\le t}
 \bigl(\norm{\Phi_s}_{C^3}+\norm{\Phi_s^{-1}}_{C^3}\bigr).
\]
The random variable $\Lambda_T$ is finite almost surely and its law does
not depend on the Galerkin dimension. On these events all three matrices
in \labelcref{eq:randommatrices} are bounded and uniformly positive with
constants depending only on $R$. Stopping at the first exit from the same
bounds is used when an adapted localization is needed.

\begin{remark}[Localization]\label{rem:localization}
The events $\{\Lambda_T\le R\}$ give compact containment. For stochastic
estimates use the stopping times
\[
 \tau_R=\inf\{t:\Lambda_t\ge R\}\wedge T
\]
and predictable stopped integrands. Bounds on $Z_t^{\pm1}$ are imposed
in the same way. The limits
$\Prob(\Lambda_T>R)\to0$ and Fatou's lemma remove these localizations.
\end{remark}

With this stochastic geometry fixed, we now specify the finite-dimensional approximation.
Fix $\eps>0$ as in \labelcref{eq:betareg}. Let $V_n$ be the first-$n$
Stokes spectral space and $H_n$ the first-$n$ spectral space of
\[
 \cA=-\diver(A\grad\cdot),\qquad
 D(\cA)=\{f\in H^2(\cO):A\grad f\cdot n=0\}.
\]
Write their orthonormal bases as $(e_i)$ and $(w_i)$, with $w_1$ a
constant, and their projections as $P_n$ and $P_n^A$. Ordinary spectral
projection does not preserve a density-weighted phase mean. We therefore
use the following initial approximation, to preserve both masses exactly.

\begin{lemma}[Mass-compatible initial data]\label{lem:initialmass}
Let $\eta_n\downarrow0$ and let $e^{-t\cA}$ be the conormal heat
semigroup. Set
\begin{equation}\label{eq:correctedinitial}
\begin{aligned}
 \varrho_{0n}&=e^{-\eta_n\cA}\rho_0,\\
 v_{0n}&=P_nu_0,\\
 \psi_{0n}&=P_n^A\phi_0+c_n,\\
 c_n&=\frac{M_0\vartheta_0-
           \int_{\cO} \varrho_{0n}P_n^A\phi_0\dx}{M_0}.
\end{aligned}
\end{equation}
Then $\varrho_{0n}$ is smooth, $\rhomin\le \varrho_{0n}\le\rhomax$,
$\varrho_{0n}\to\rho_0$ in every finite $L^p$, $v_{0n}\to u_0$ in $\HH$,
and $\psi_{0n}\to\phi_0$ in $H^1$. The exact identities
\begin{equation}\label{eq:initialexactmass}
 \int_{\cO} \varrho_{0n}\dx=M_0,\qquad
 \int_{\cO} \varrho_{0n}\psi_{0n}\dx=M_0\vartheta_0
\end{equation}
hold for every $n$. For each fixed $\eps>0$,
\begin{equation}\label{eq:initialapproxv3}
 \cE_\eps(\varrho_{0n},v_{0n},\psi_{0n})
 \longrightarrow\cE_\eps(\rho_0,u_0,\phi_0).
\end{equation}
The regularized initial phases may lie outside $[-1,1]$.
\end{lemma}
\begin{proof}
The conormal heat semigroup preserves constants and the spatial integral.
The parabolic comparison principle with constant barriers preserves the
density interval. Strong continuity in $L^2$, the uniform $L^\infty$
bound, and positive-time parabolic smoothing give the stated density
properties on a smooth domain. The conormal spectral span is dense in
its form domain $H^1$ and contains the constants. Consequently $c_n\to0$,
and the definition of $c_n$ proves the second identity in
\labelcref{eq:initialexactmass} without taking a limit. At fixed $\eps$,
$|F_\eps'(s)|\le C_\eps(1+|s|)$, so
\[
 \|F_\eps(\psi_{0n})-F_\eps(\phi_0)\|_1
 \le C_\eps\|\psi_{0n}-\phi_0\|_2
             (1+\|\psi_{0n}\|_2+\|\phi_0\|_2)\to0.
\]
Bounded density multipliers and their convergence in measure pass the
fixed integrable terms $|u_0|^2$ and $F_\eps(\phi_0)$; the strong
velocity and phase convergences pass the remaining energy terms.
This proves \labelcref{eq:initialapproxv3}. The order of limits remains
$n\to\infty$ first, with $\eps$ fixed.
\end{proof}

Set
\[
 \rho_n=T_t\varrho_n,\quad u_n=U_tv_n,\quad
 \phi_n=T_t\psi_n,\quad\mu_n=T_t\eta_n,
 \qquad v_n\in V_n,\quad\psi_n,\eta_n\in H_n.
\]
The density is defined by the classical transport equation
\begin{equation}\label{eq:finiteDensity}
 \partial_t\varrho_n+v_n\cdot\grad \varrho_n=0,\qquad \varrho_n(0)=\varrho_{0n}.
\end{equation}
For every $\zeta\in H_n$, require
\begin{align}
 (\varrho_n\dot\psi_n,\zeta)+(\varrho_nv_n\cdot\grad\psi_n,\zeta)
   +(m(\psi_n)M_t\grad\eta_n,\grad\zeta)&=0,
 \label{eq:finitePhase}\\
 (\varrho_n\eta_n,\zeta)
   &=(A_t\grad\psi_n,\grad\zeta)
                +(\varrho_nF_\eps'(\psi_n),\zeta).
 \label{eq:finiteChemical}
\end{align}
Write $\mathrm dv_n=a_n\dt+\sigma v_n\,\mathrm dW_t$, $a_n\in V_n$,
and, for every $w\in V_n$, determine $a_n$ by
\begin{align}
 (\rho_nU_ta_n,U_tw)
 &+(\rho_n(u_n\cdot\grad)u_n,U_tw)
       +(\nu(\phi_n)\mathbb D u_n,\grad U_tw)
 \nonumber\\
 &=(\rho_n[\mu_n-F_\eps'(\phi_n)]\grad\phi_n,U_tw).
 \label{eq:finiteVelocity}
\end{align}
These equations define the finite approximation. Their scalar and vector mass matrices are,
respectively, $(\varrho_nw_j,w_i)$ and $(\varrho_ng_te_j,e_i)$.
The chemical-force expression in \labelcref{eq:finiteVelocity} is necessary
for the finite-dimensional energy cancellation. It is replaced by the
capillary stress only after the full chemical relation is recovered.

\begin{remark}[Boundary meaning at the approximate level]
The choice of $H_n$ enforces the conormal phase condition. The discrete
diffusion is specified by the variational term in \labelcref{eq:finitePhase}.
After the spatial limit the reference-coordinate phase equation holds
for every $H^1(\cO)$ test, with zero mobility flux encoded in the
diffusion term. Its physical-coordinate It\^o form \labelcref{eq:weakq}
uses smooth tests up to the boundary.
\end{remark}

\begin{proposition}[Adapted local solvability]\label{prop:localfinite}
For each fixed $n,\eps$, the system
\labelcref{eq:finiteDensity,eq:finitePhase,eq:finiteChemical,eq:finiteVelocity}
has a unique adapted maximal local realization with continuous
$v_n,\psi_n,\eta_n$ and a classical density $\varrho_n$. Until its lifetime,
$\rhomin\le \varrho_n\le\rhomax$. Its only possible finite-time obstruction,
after localizing the prescribed flow, is unboundedness of the finite
velocity or phase coefficients.
\end{proposition}
\begin{proof}
For a prescribed continuous path $v\in V_n$, let $\varrho[v]$ solve
\labelcref{eq:finiteDensity}. The characteristic formula preserves the
bounds. On bounded coefficient balls the characteristic flow and its
spatial derivatives are bounded. With the smooth initial density,
Gronwall's inequality for two such flows gives
\begin{equation}\label{eq:transportLipschitz}
 \sup_{s\le t}\norm{\varrho[v](s)-\varrho[\widetilde v](s)}_{C^1}
 \le C_{n,R,\varrho_{0n},T}\int_0^t
                     \norm{v(s)-\widetilde v(s)}_{V_n}\ds.
\end{equation}
For example, differentiation of the characteristic equations uses only
bounded $C^2$ norms of the finitely many basis fields and bounded $C^2$
norms of the initial density. These constants may depend on $n$.

The scalar mass matrix is uniformly positive by $\rhomin>0$, so
\labelcref{eq:finiteChemical} determines $\eta_n$ uniquely as a locally
Lipschitz function of the current phase coefficients, the density, and
$A_t$. The same observation applied to \labelcref{eq:finitePhase}
determines $\dot\psi_n$. On a localized flow interval the vector mass
matrix is also positive, and \labelcref{eq:finiteVelocity} determines
$a_n$. Bounded Lipschitz $m,\nu$ and globally Lipschitz $F_\eps'$ make
all resulting finite coefficient maps locally Lipschitz. Their dependence
on the velocity history is causal and satisfies \labelcref{eq:transportLipschitz}.

For an adapted construction, put
\[
 Z_t=\begin{cases}\exp(\sigma W_t-\tfrac12\sigma^2t),&\sigma\ne0,\\
                    1,&\sigma=0,\end{cases}\qquad
 v_n=Z_t\widehat v_n.
\]
It\^o's rule converts the coefficient equation into
$\partial_t\widehat v_n=Z_t^{-1}a_n$, together with the ordinary
integral equation for $\psi_n$. Stop the prescribed flow and $Z^{\pm1}$
at a fixed level and freeze these exogenous coefficients thereafter.
In the drift, project each trial pair $(\widehat v,\psi)$ onto the
closed Euclidean coefficient ball of radius $R$, including in the
velocity path supplied to the characteristic equation. This projection
is Lipschitz. By \labelcref{eq:transportLipschitz} the truncated drift
is Lipschitz in the past supremum norm with a deterministic constant
depending on the levels, $n,\eps,T$. Integration thus gives a
contraction on sufficiently short deterministic intervals. Each Picard
iterate uses only data up to the evaluation time, so the limit is
adapted. Up to the first exit of the resulting solution from the ball
and the exogenous stopping time, the truncated and original equations
agree. Uniqueness on overlaps and increasing the levels give a maximal
adapted solution. If the coefficient norms remain bounded, the transport estimate
bounds $\varrho_n$ in $C^1$ and the mass-matrix inverses stay bounded on every
localized finite interval. The same integral argument then continues the
solution, proving the continuation assertion.
\end{proof}

\begin{proposition}[Discrete energy identity and global continuation]
\label{prop:finiteglobal}
Every local solution of \cref{prop:localfinite} satisfies the exact
energy identity \labelcref{eq:energyidentity} with its own fields and
potential $F_\eps$. Its density mass and weighted phase mass are
constant. It is global almost surely, and
\begin{equation}\label{eq:finiteglobalmom}
 \sup_n\E\sup_{t\le T}\cE_{\eps,n}(t)^p
 +\sup_n\E\left(\int_0^T\cD_n\dt\right)^p
 \le C_{p,T}\sup_n\bigl(1+\cE_{\eps,n}(0)^p\bigr),\quad p\ge2.
\end{equation}
The displayed constant is independent of $n$ and of sufficiently small
$\eps$; the initial energies on its right are taken at fixed $\eps$.
\end{proposition}
\begin{proof}
Testing the scalar equation by $1$ and combining with
\labelcref{eq:finiteDensity} preserves $\int \varrho_n\psi_n$ and $\int \varrho_n$.
By \cref{lem:initialmass}, their values are exactly
$M_0\vartheta_0$ and $M_0$ for every dimension. Thus the same
$\vartheta_0$ may legitimately be used in all weighted Poincar\'e bounds.
Volume preservation transfers these identities to physical coordinates.
Write the energy in reference coordinates:
\begin{equation}\label{eq:referenceenergy}
 \cE_{\eps,n}=1+\int_{\cO}
 \left[\tfrac12\varrho_nv_n^\top g_tv_n+
       \tfrac12\grad\psi_n^\top A_t\grad\psi_n+
       \varrho_nF_\eps(\psi_n)\right]\dx.
\end{equation}
Both $\varrho_n$ and $\psi_n$ have finite variation in time. The velocity
coefficients have only the independent $W$-noise; the $B$-noise acts
through $g_t,A_t$.

For the drift of the kinetic part, test \labelcref{eq:finiteVelocity}
by $v_n$. The term involving $\partial_t\varrho_n$ cancels the convective
power: with $u_n\circ\Phi_t=J_tv_n$,
\[
 \tfrac12\int_{\cO}\partial_t\varrho_n|J_tv_n|^2\dx
 =\int_{\cO} \varrho_nv_n\cdot\grad(\tfrac12|J_tv_n|^2)\dx
 =(\rho_n(u_n\cdot\grad)u_n,u_n).
\]
For the phase, test \labelcref{eq:finiteChemical} by $\dot\psi_n$ and
\labelcref{eq:finitePhase} by $\eta_n$; these are legitimate members of
$H_n$. The term $\int\partial_t\varrho_n F_\eps(\psi_n)$ equals
$\int \varrho_nv_n\cdot\grad F_\eps(\psi_n)$ and cancels the
$-F_\eps'$ part of the kinetic coupling. The remaining chemical
transport powers also cancel. The diffusion term is exactly the physical
mobility dissipation by the change of variables, and viscosity gives
$\int\nu(\phi_n)|\mathbb D u_n|^2$.

The $B$-terms are now computed from \labelcref{eq:metricIto,eq:anisometricIto}
in \labelcref{eq:referenceenergy}; they are precisely
$\cN_k\,\mathrm dB^k$ and the transport part of $\cR\dt$ in
\labelcref{eq:noiseenergy,eq:Rdef}. The $W$-terms give
$\cN_0\,\mathrm dW+\frac12\sigma^2\int\rho_n|u_n|^2\dx\dt$.
There is no $B$--$W$ covariation. This proves the discrete energy identity.

Let $\zeta$ be the maximal lifetime and set
$\eta_L=\inf\{t<\zeta:\cE_{\eps,n}(t)\ge L\}$, with
$\inf\varnothing=\infty$. Apply the stopped estimate of
\cref{prop:moments} up to $T\wedge\eta_L$ and a localizing sequence
increasing to $\zeta$. On $\{\eta_L\le T\}$ the level is reached
strictly before $\zeta$. Passing along this sequence and using Markov's
inequality gives
$\Prob(\eta_L\le T)\le C_{p,T}(1+\cE_{\eps,n}(0)^p)L^{-p}$.
The prescribed flow and its inverse have bounded norms pathwise on
$[0,T]$. On this interval bounded energy bounds the velocity
coefficients through $U_t^{-1}$ and the phase coefficients through
\cref{lem:poincare}. Thus \cref{prop:localfinite} implies that
$\{\zeta\le T\}$ requires hitting every sufficiently high energy level
by $T$. Letting $L\to\infty$ excludes a finite lifetime almost surely.
The stopped moment estimate and Fatou's lemma now give
\labelcref{eq:finiteglobalmom}.
\end{proof}

\subsection{Uniform estimates and compactness}\label{subsec:spatialestimates}
\label{subsec:referencecoords}
First, testing \labelcref{eq:finiteChemical} by $1$ yields the physical
identity $\int\rho_n\mu_n=\int\rho_nF_\eps'(\phi_n)$. Since
$F_\eps'$ has linear growth, the weighted Poincar\'e estimate gives
\begin{equation}\label{eq:finitemumean}
 \norm{\mu_n}_{H^1}\le C\norm{\grad\mu_n}_2
                  +C_\eps(1+\norm{\phi_n}_2).
\end{equation}
It follows from \cref{prop:finiteglobal} that all moments of
$\norm{\mu_n}_{L^2_tH^1}$ are bounded uniformly in $n$ at fixed $\eps$.
This argument takes place in physical coordinates and introduces no
flow-norm constant. The phase $H^2$ bound uses the following discrete
elliptic estimate.

\begin{lemma}[Two elliptic operators with a common boundary collar]
\label{lem:gard}
Let $A$ be the fixed matrix in \labelcref{eq:elliptic}. Let
$\mathsf B\in W^{1,\infty}(\cO;\R^{d\times d})$ be symmetric,
$\kappa I\le\mathsf B\le\kappa^{-1}I$ for some $\kappa>0$, and
assume $\mathsf B=A$ in a fixed collar of $\partial\cO$.
Set $\cA_{\mathsf B}=-\diver(\mathsf B\grad\cdot)$. There are
$c>0$ and $C<\infty$, depending on the collar, the domain, ellipticity,
and the $W^{1,\infty}$ coefficient bound, such that
\begin{equation}\label{eq:gardstrong}
 (\cA_{\mathsf B}w,\cA w)
 \ge c\norm{w}_{H^2}^2-C\norm{w}_{H^1}^2,
 \qquad w\in D(\cA).
\end{equation}
For $w$ with $\cA w\in H^1$, the left side equals
$(\mathsf B\grad w,\grad\cA w)$.
\end{lemma}
\begin{proof}
The last identity follows by integration by parts: the normal flux of
$\mathsf B\grad w$ equals that of $A\grad w$ at the boundary and is zero.
It is enough first to argue with smooth compatible functions and then
use density in $D(\cA)$ with its graph norm.

Choose a smooth quadratic partition of unity
$\chi_0^2+\sum_{\ell=1}^J\chi_\ell^2=1$ on $\overline{\cO}$.
The function $\chi_0$ is supported inside the collar and equals $1$
near the boundary; the remaining functions are supported in small interior
balls. Consequently $\chi_0w$ retains the conormal boundary condition,
and $\chi_\ell w$ for $\ell\ge1$ extends by zero as an $H^2$ function
on $\R^d$. Commutator expansion gives
\begin{align}
 \bigg|\sum_{\ell=0}^J
  (\cA_{\mathsf B}(\chi_\ell w),\cA(\chi_\ell w))
       -(\cA_{\mathsf B}w,\cA w)\bigg|
 \le \delta\norm{w}_{H^2}^2+C_\delta\norm{w}_{H^1}^2.
 \label{eq:gardpartition}
\end{align}
Indeed,
$[\cA_{\mathsf B},\chi]w
=-2\mathsf B\grad\chi\cdot\grad w
-\diver(\mathsf B\grad\chi)w$
is first order. Each cross term is bounded by
$C\norm{w}_{H^2}\norm{w}_{H^1}+C\norm{w}_{H^1}^2$;
Young's inequality proves \labelcref{eq:gardpartition}.

For an interior ball centered at $x_\ell$, put
$\mathsf B_\ell=\mathsf B(x_\ell)$ and $z=\chi_\ell w$.
With $\widehat z$ denoting its Fourier transform, Plancherel gives
\begin{align}
 (\cA_{\mathsf B_\ell}z,\cA z)_{\R^d}
 &=\int_{\R^d}(\xi^\top\mathsf B_\ell\xi)
                  (\xi^\top A\xi)|\widehat z(\xi)|^2\dd\xi
 \nonumber\\
 &\ge\kappa a_*\norm{D^2z}_{L^2(\R^d)}^2.
 \label{eq:gardfourier}
\end{align}
The coefficient-freezing error obeys
\[
 |((\cA_{\mathsf B}-\cA_{\mathsf B_\ell})z,\cA z)|
 \le C\norm{\mathsf B-\mathsf B_\ell}_{L^\infty(\supp\chi_\ell)}
                      \norm{D^2z}_2^2
       +C\norm{z}_{H^1}\norm{z}_{H^2}.
\]
Take the interior balls small enough to absorb the first term in
\labelcref{eq:gardfourier}; the second is absorbed up to an $H^1$ remainder.
On the boundary piece, $\mathsf B=A$ and the contribution is
$\norm{\cA(\chi_0w)}_2^2$. The conormal $H^2$ estimate yields
\[
 \norm{\cA(\chi_0w)}_2^2
 \ge c_0\norm{\chi_0w}_{H^2}^2-C_0\norm{\chi_0w}_{L^2}^2.
\]
Summing the interior and boundary estimates, using the partition to
control the global $H^2$ norm up to an $H^1$ remainder, and choosing
$\delta$ small in \labelcref{eq:gardpartition} proves \labelcref{eq:gardstrong}.
The boundary estimate uses $\mathsf B=A$ in the collar.
\end{proof}

\begin{corollary}[A uniform discrete scalar elliptic bound]
\label{cor:discreteelliptic}
Let $H_n$ be the scalar spectral space defined above and let $w_n\in H_n$ satisfy
\[
 (\mathsf B\grad w_n,\grad\zeta)=(f_n,\zeta),\qquad\zeta\in H_n,
\]
with $f_n\in L^2(\cO)$. Under \cref{lem:gard},
\begin{equation}\label{eq:discreteH2}
 \norm{w_n}_{H^2}
 \le C\bigl(\norm{f_n}_2+\norm{w_n}_{H^1}\bigr),
\end{equation}
where $C$ is independent of $n$.
\end{corollary}
\begin{proof}
The test $\cA w_n$ belongs to $H_n$. Thus \cref{lem:gard} gives
\[
 c\norm{w_n}_{H^2}^2-C\norm{w_n}_{H^1}^2
 \le(f_n,\cA w_n)
 \le C_A\norm{f_n}_2\norm{w_n}_{H^2}.
\]
Young's inequality gives the claim.
\end{proof}

To apply this result to \labelcref{eq:finiteChemical}, set
$\mathsf B=A_t$ and $f_n=\varrho_n[\eta_n-F_\eps'(\psi_n)]$.
On a stopping interval where $\Phi_t$ and its inverse have bounded $C^3$
norms, the coefficient hypotheses of \cref{lem:gard} hold with constants
depending on the stopping level but not on $n$. Therefore
\begin{equation}\label{eq:randomdiscrete}
 \norm{\psi_n}_{H^2}
 \le C_R\left(\norm{\eta_n}_2+
       \norm{F_\eps'(\psi_n)}_2+\norm{\psi_n}_{H^1}\right).
\end{equation}
At fixed $\eps$, $F_\eps'$ has linear growth. Testing
\labelcref{eq:finiteChemical} by $1$, followed by the weighted Poincar\'e
estimate, bounds $\norm{\eta_n}_2$ by a constant times
$\norm{\grad\eta_n}_2+C_\eps(1+\norm{\psi_n}_2)$.
This gives an $L^2_tH^2_x$ bound uniform in $n$ at fixed $\eps$ and
fixed flow localization level. After the full regularized equation is
recovered, \cref{prop:mu,prop:phaseWp} give estimates in physical coordinates
uniform in $\eps$.

To obtain time compactness, we next derive the exact reference-coordinate
semimartingale equations.
The finite system provides closed equations for the coordinates needed by
\cref{lem:masscompact}. 
For a reference solenoidal field $w$, write
\begin{align}
 \mathfrak F_n(w)={}&(\rho_nu_n\otimes u_n,\grad U_tw)
       -(\nu(\phi_n)\mathbb D u_n,\grad U_tw)
 \nonumber\\
 &+(\rho_n[\mu_n-F_\eps'(\phi_n)]\grad\phi_n,U_tw).
 \label{eq:refdrift}
\end{align}
For every fixed $i,j$ and every $n\ge\max(i,j)$, set
\begin{align}
 h_{n,i}&=(\varrho_ng_tv_n,e_i),&
 \mathsf M_{n,ij}&=(\varrho_ng_te_j,e_i),\label{eq:referencecoords}\\
 \ell_{n,i}&=(\varrho_n\psi_n,w_i),&
 \mathsf A_{n,ij}&=(\varrho_n,w_iw_j).\label{eq:referencephasecoords}
\end{align}
Here $\mathsf A_{n,ij}$ is a scalar mass-matrix entry, not the anisotropy
coefficient $A_t$.

\begin{lemma}[Reference-coordinate identities]\label{lem:referenceSDE}
The finite solutions satisfy
\begin{align}
 \mathrm dh_{n,i}
 ={}&\left[\mathfrak F_n(e_i)
       +\sum_k(\varrho_n\mathfrak K_{k,t}v_n,e_i)\right]\dt
 \nonumber\\
 &+\sum_k(\varrho_n\mathfrak G_{k,t}v_n,e_i)\,\mathrm dB_t^k
          +\sigma h_{n,i}\,\mathrm dW_t,\label{eq:refhSDE}\\
 \mathrm d\mathsf M_{n,ij}
 ={}&\left[(\varrho_nv_n,\grad(e_i\cdot g_te_j))
       +\sum_k(\varrho_n\mathfrak K_{k,t}e_j,e_i)\right]\dt
 \nonumber\\
 &+\sum_k(\varrho_n\mathfrak G_{k,t}e_j,e_i)\,\mathrm dB_t^k,
 \label{eq:refMSDE}\\
 \partial_t\ell_{n,i}
 ={}&(\varrho_n\psi_nv_n,\grad w_i)
       -(m(\psi_n)M_t\grad\eta_n,\grad w_i),\label{eq:refellODE}\\
 \partial_t\mathsf A_{n,ij}
 ={}&(\varrho_nv_n,\grad(w_iw_j)).\label{eq:refAODE}
\end{align}
Every fixed coordinate in these identities is tight in $C([0,T])$,
uniformly in $n$ at fixed $\eps$.
\end{lemma}
\begin{proof}
Use \labelcref{eq:metricIto} in the product $\varrho_ng_tv_n$.
Only $g_t$ carries $B$-noise and only $v_n$ carries $W$-noise in
reference coordinates. Since $[B^k,W]=0$, their mixed variation is zero.
The term involving $\partial_t\varrho_n$ in the pairing with $e_i$ is
\[
 \int_{\cO} \varrho_nv_n\cdot\grad[(J_tv_n)\cdot(J_te_i)]\dx.
\]
Its part differentiating $J_tv_n$ cancels the convective acceleration
in \labelcref{eq:finiteVelocity}. Its other part is
$(\rho_nu_n\otimes u_n,\grad U_te_i)$. This proves
\labelcref{eq:refhSDE}. Applying the same product rule to the mass
matrix proves \labelcref{eq:refMSDE}. The last two identities follow
from \labelcref{eq:finiteDensity,eq:finitePhase} by integration by parts.
No coefficient in these four equations contains $\grad \varrho_n$.

For a fixed $e_i$, on $\{\Lambda_T\le R\}$ the drift in
\labelcref{eq:refhSDE} is bounded by
\begin{equation}\label{eq:refcoordbound}
 C_{i,R,\eps}\left[1+\cE_{\eps,n}+\norm{\mathbb D u_n}_2+
                    \norm{\mu_n}_2\norm{\grad\phi_n}_2\right].
\end{equation}
The noise coefficients are bounded by $C_{i,R}\cE_{\eps,n}^{1/2}$.
For the matrix entries their noise coefficients are bounded by $C_{i,j,R}$,
and their drift by $C_{i,j,R}(1+\norm{u_n}_2)$.
The scalar phase drift has the same energy--diffusion bound as in
\cref{lem:coordtime}; its reference diffusion norm is controlled by
$M_t>0$ and \labelcref{eq:finitemumean}. All constants in these
coordinate bounds depend polynomially on finitely many flow norms and
inverse-flow norms. The flow moments and H\"older's inequality therefore
remove the localization in these particular scalar moment estimates.
Combining \labelcref{eq:finiteglobalmom,eq:finitemumean} gives an $L^2$
time bound of every fixed drift with arbitrary finite moments and the
corresponding higher moments of the noise suprema. Thus BDG and the
argument of \cref{lem:coordtime} give
\[
 \E|X_n(t)-X_n(s)|^p\le C_{p,i,j,\eps,T}|t-s|^{p/2},\qquad p>2.
\]
The ordinary-integral coordinates satisfy this estimate as well.
Kolmogorov's criterion proves the stated tightness. The constants may depend on the fixed indices, as required for
finite-mode reconstruction.
\end{proof}

\begin{proposition}[Strong tightness of the finite approximations]
\label{prop:finitetight}
At fixed $\eps$, the laws of $v_n$ and $\psi_n$ are tight in strong
$L^2_tL^2_x$. The joint laws also contain the prescribed flows, the weak
$L^2_t\VV$ velocity coordinates, the weak $L^2_tH^2$ phase coordinates,
the chemical potentials in weak $L^2_tH^1$, and the continuous
negative-space density, weighted phase, and weighted momentum coordinates.
\end{proposition}
\begin{proof}
Set $\mathcal A_R=\{\Lambda_T\le R\}$ and
$\delta_R=\Prob(\mathcal A_R^c)$. The flow law is independent of $n$,
and $\delta_R\to0$. On $\mathcal A_R$,
\[
 c_RI\le \varrho_ng_t\le C_RI,\qquad
 \rhomin\le \varrho_n\le\rhomax,
\]
and the energy estimate bounds
\[
 \|v_n\|_{L^2_t\VV}+\|\psi_n\|_{L^2_tH^1_x}
\]
in probability, uniformly in $n$. For each fixed $K$, use the weights
$\varrho_ng_t$ and $\varrho_n$ in \cref{cor:masstight}. Their matrix and vector
coordinates are
\[
 \begin{aligned}
  M_{n,K}^{ij}&=(\varrho_ng_te_j,e_i),&h_{n,K}^{i}&=(\varrho_ng_tv_n,e_i),\\
  A_{n,K}^{ij}&=(\varrho_nw_j,w_i),&\ell_{n,K}^{i}&=(\varrho_n\psi_n,w_i),
 \end{aligned}
\]
which are tight in $C_t$ by \cref{lem:referenceSDE}. The reconstruction
estimate gives
\[
 \begin{aligned}
  \|v_n-\widehat v_{n,K}\|_{L^2_tL^2_x}
     &\le C_R\eta_K^{v}\|v_n\|_{L^2_t\VV},\\
  \|\psi_n-\widehat\psi_{n,K}\|_{L^2_tL^2_x}
     &\le C\eta_K^{\psi}\|\psi_n\|_{L^2_tH^1_x},
 \end{aligned}
 \qquad \eta_K^v+\eta_K^\psi\longrightarrow0.
\]
For every $\delta>0$, the compact-set construction in
\cref{cor:masstight} therefore yields a compact set
$\mathcal K_{R,\delta}\subset L^2_tL^2_x\times L^2_tL^2_x$ such that
\[
 \inf_n\Prob\bigl((v_n,\psi_n)\in\mathcal K_{R,\delta}\bigr)
       \ge1-\delta_R-\delta.
\]
Choosing $R$ first and then $\delta$ proves strong joint tightness.

At fixed $\eps$, the discrete elliptic estimate gives on
$\mathcal A_R$
\[
 \|\psi_n\|_{L^2_tH^2_x}
 \le C_{R,\eps}\bigl(1+\|\eta_n\|_{L^2_tL^2_x}
                          +\|\psi_n\|_{L^2_tH^1_x}\bigr).
\]
The energy and chemical-potential estimates bound the right side in
probability. Reflexivity gives tightness of the weak spatial coordinates.
The flow and its inverse have a common law, with compact containment in
$C_tC^3_x$ supplied by their higher spatial regularity.

For the continuous negative-space coordinates, let $P$ be the reference
Leray projection and put $Z_n=P(\varrho_ng_tv_n)$. If $\lambda_k>0$ are
the Stokes eigenvalues and $P_K$ the first-$K$ projection, then for
$a>0$,
\[
 \|(I-P_K)Z_n\|_{L^\infty_tD(\mathsf A_S^a)'}
 \le\lambda_{K+1}^{-a}\|Z_n\|_{L^\infty_t\HH},
\]
where $\mathsf A_S$ is the Stokes operator. Each fixed projection is
tight in $C_t$ by \cref{lem:referenceSDE}; the tail tends to zero
uniformly on sets with bounded energy and flow norms. The same argument,
using the conormal eigenvalues with $1+\lambda_k$ in place of
$\lambda_k$, applies to $\varrho_n\psi_n$. Finally,
\[
 \partial_t\varrho_n=-\diver(\varrho_nv_n),\qquad
 \|\partial_t\varrho_n\|_{L^2_t(H^1)'}
       \le\rhomax\|v_n\|_{L^2_tL^2_x},
\]
and the density bound gives tightness of $\varrho_n$ in a continuous negative
Sobolev space. Finite products of the resulting compact sets establish
the asserted joint tightness.
\end{proof}

\subsection{Spatial limit and regularized solvability}\label{subsec:spatiallimit}
\label{subsec:physicalrecovery}
Apply the Jakubowski representation theorem \citep{Jakubowski1998} to
the joint laws in \cref{prop:finitetight}, including
$(\mathcal B,\Phi,\Phi^{-1})$, the metric coefficients and the continuous
fixed-test and energy martingales. The weak coordinates are considered
on bounded balls with countable separating families. The joint history
filtration and progressive versions are specified in
\cref{app:probability}. On the represented space,
\begin{equation}\label{eq:finiteStrongRef}
 v_n\to v,\quad\psi_n\to\psi\quad\hbox{in }L^2_tL^2_x,
 \qquad\Phi_n^{\pm1}\to\Phi^{\pm1}\quad\hbox{in }C_tC^3_x,
\end{equation}
almost surely, together with the listed weak spatial convergences.
Here $\Phi_n$ denotes the flow coordinate on the represented
probability space. The norms of $\psi_n$ in
$L^2_tH^2$ are samplewise bounded, so interpolation gives
$\psi_n\to\psi$ in $L^2_tH^1$.

Let $\varrho$ denote the represented continuous negative-space density path.
Convergence in that path space gives convergence of the space-time
pairings of $\varrho_n$ against smooth compactly supported tests. The bound
$\|\varrho_n\|_\infty\le\rhomax$ extends the limiting functional to
$L^1(\QT)$ and hence identifies $\varrho$ with a bounded density. Density
of the smooth tests then gives $\varrho_n\weakstar \varrho$ in $L^\infty(\QT)$
along the same sequence, with $\rhomin\le \varrho\le\rhomax$. Testing
\labelcref{eq:finiteDensity} and using \labelcref{eq:finiteStrongRef}
now gives $\partial_t\varrho+\diver(\varrho v)=0$. The initial term converges
since $\varrho_{0n}\to\rho_0$ in $L^2(\cO)$.
Since $v\in L^2_tH_0^1$ is solenoidal, transport renormalization
\citep{DiPernaLions1989} preserves the density norm. In particular,
\[
 \int_0^T\norm{\varrho_n(t)}_2^2\dt
 =T\norm{\varrho_{0n}}_2^2\longrightarrow T\norm{\rho_0}_2^2
 =\int_0^T\norm{\varrho(t)}_2^2\dt.
\]
Consequently $\varrho_n\to \varrho$ strongly in $L^2(\QT)$, and in every finite
$L^p(\QT)$ by the uniform density bounds. The boundary extension used
here can be checked by cutoffs: on a layer of width $\delta$,
$|v|/\delta\le |v|/\operatorname{dist}(x,\partial\cO)$; Hardy's
inequality and the vanishing measure of the layer make the flux error
tend to zero. Thus zero extension of the velocity does not require a
trace of the merely bounded density.

For volume-preserving maps $\Psi_n\to\Psi$ uniformly and
$f_n\to f$ in $L^p(\QT)$, $p<\infty$, smooth approximation gives
\[
 \|f_n\circ\Psi_n-f\circ\Psi\|_p
 \le\|f_n-f\|_p+\|f\circ\Psi_n-f\circ\Psi\|_p\longrightarrow0.
\]
The chain rule gives the corresponding $H^1$ convergence when the
Jacobians converge uniformly. Applying this to $\Psi_n=\Phi_n^{-1}$,
and multiplying $v_n$ by $D\Phi_n$ before composition, yields
\begin{equation}\label{eq:finiteStrongPhysical}
 \rho_n\to\rho\text{ in every finite }L^p(\QT),\quad
 u_n\to u\text{ in }L^2_tL^2_x,\quad
 \phi_n\to\phi\text{ in }L^2_tH^1_x,
\end{equation}
where $\rho=T_t\varrho$, $u=U_tv$, $\phi=T_t\psi$.
If $\eta_n\weak\eta$ in $L^2_tH^1_x$, pairing the transported fields
$\mu_n=\eta_n\circ\Phi_n^{-1}$ with $h\in L^2(\QT)$ replaces $h$ by
$h\circ\Phi_n\to h\circ\Phi$ strongly in $L^2(\QT)$. Their samplewise
$L^2_tH^1_x$ bound and distributional uniqueness therefore give
$\mu_n\weak\mu=T_t\eta$ in $L^2_tH^1_x$. The same boundedness and
identification show $u_n\weak u$ in $L^2_tH^1_0$. Moreover, with
$g_n=(D\Phi_n)^\top D\Phi_n\to g$ uniformly,
$\varrho_ng_nv_n\to \varrho gv$ and $\varrho_n\psi_n\to \varrho\psi$ strongly in $L^2(\QT)$
by boundedness of the densities and truncation of the fixed limiting
fields.

For the scalar equations first fix $\zeta$ in a finite conormal span.
For all sufficiently large $n$ it is an exact finite-dimensional test.
Density of the span in $H^1(\cO)$ extends the limits of
\labelcref{eq:finiteChemical,eq:refellODE} to every $\zeta\in H^1(\cO)$
in the reference identities
\begin{align}
 (\varrho\eta,\zeta)&=(A_t\grad\psi,\grad\zeta)
                         +(\varrho F_\eps'(\psi),\zeta),\label{eq:limitrefmu}\\
 \partial_t(\varrho\psi,\zeta)&=(\varrho\psi v,\grad\zeta)
                         -(m(\psi)M_t\grad\eta,\grad\zeta).
 \label{eq:limitrefq}
\end{align}
The nonlinear chemical force in the momentum drift passes as a
strong--weak product. More explicitly, for fixed $e_i$, the represented
tests $U_{n,t}e_i=(D\Phi_n\,e_i)\circ\Phi_n^{-1}$ converge uniformly
to $U_te_i$. Thus $\rho_n\grad\phi_n\cdot U_{n,t}e_i$ converges
strongly in $L^2(\QT)$ to $\rho\grad\phi\cdot U_te_i$,
whereas $\mu_n$ converges weakly in that space. The part with
$F_\eps'(\phi_n)$ converges in $L^1$, because $F_\eps'$ is globally
Lipschitz. Convection passes by strong $L^2$ velocity convergence;
viscosity and mobility use bounded coefficient convergence and weak
gradient convergence. 

The integrated drift convergence is uniform in time. Indeed, let
$a_n\weak a$ and $z_n\to z$ in $L^2(\QT)$. Then
\[
\begin{aligned}
 &\sup_{t\le T}\left|\int_0^t [(a_n,z_n)-(a,z)]\ds\right|\\
 &\quad\le \sup_n\|a_n\|_{L^2(\QT)}\|z_n-z\|_{L^2(\QT)}
   +\sup_{t\le T}|(a_n-a,\mathbf1_{[0,t]}z)_{L^2(\QT)}|.
\end{aligned}
\]
The second term tends to zero because $t\mapsto\mathbf1_{[0,t]}z$
is continuous into $L^2(\QT)$. Its image is compact, and bounded
weakly convergent functionals converge uniformly on a compact set by
a finite-net argument. This proves convergence of the integrated
chemical force, viscosity and mobility against each fixed smooth test.
It identifies the drift subtracted from each continuous martingale
coordinate before applying \cref{lem:martstability}.

Retain the brackets of \labelcref{eq:refhSDE,eq:refMSDE} with each driving
coordinate and all pairwise brackets between the tested martingales.
Each noise coefficient converges in measure on probability--time space
by \labelcref{eq:finiteStrongRef}, strong density convergence and boundedness
of the represented flow norms along each convergent sample. For a fixed test
its absolute value is bounded by
$C(1+\Lambda_{n,T})^m(1+\cE_{\eps,n}^{1/2})$ for a finite $m$,
where $\Lambda_{n,T}$ denotes the represented flow bound in
\cref{rem:localization}. The fixed flow law has all polynomial moments.
H\"older's inequality and \labelcref{eq:finiteglobalmom} therefore
bound the time suprema of these coefficients in every finite moment.
Vitali's theorem gives convergence in $L^2(\Prob\otimes\mathrm dt)$,
and BDG bounds the martingale suprema in every finite moment.
Thus \cref{lem:martstability} applies directly in the joint filtration
and identifies the stochastic integrals with their common Brownian drivers.

Let $P$ denote the Leray projection on the reference domain and set
$Y=P(\varrho g_tv)$. The result is the $\VV'$-valued identity
\begin{equation}\label{eq:limitrefY}
 \mathrm dY=\left[\mathfrak F_\eps+
           \sum_kP(\varrho\mathfrak K_{k,t}v)\right]\dt
       +\sum_kP(\varrho\mathfrak G_{k,t}v)\,\mathrm dB_t^k
       +\sigma Y\,\mathrm dW_t.
\end{equation}
Here $\mathfrak F_\eps$ is \labelcref{eq:refdrift} with the limiting
fields, as a functional on $\VV$. It belongs locally to
$L^{4/3}(0,T;\VV')$. For instance, in three dimensions,
\begin{align}
 \norm{\mathfrak F_\eps}_{\VV'}\le C_R\bigl[
 &\norm{u}_2^{1/2}\norm{u}_{H^1}^{3/2}+\norm{u}_{H^1}
 \nonumber\\
 &+\bigl(\norm{\mu}_{H^1}
       +C_\eps(1+\norm{\phi}_{H^1})\bigr)\norm{\grad\phi}_2\bigr].
 \label{eq:refdriftdual}
\end{align}
The two-dimensional bound is stronger. The diffusion vectors in
\labelcref{eq:limitrefY} lie locally in $L^2_t\HH$ and $Y$ is bounded
in $L^\infty_t\HH$. Density of the finite Stokes spans in $\VV$ therefore extends the
identity to every $\VV$ test.

We now apply \cref{lem:variationalproduct} to the limiting reference
equations and the inverse-flow tests.

For a fixed smooth solenoidal physical test $f$ with zero boundary trace,
put $w_t=U_t^{-1}f$. Its inverse-flow differential is
\begin{equation}\label{eq:inversetestIto}
 \mathrm dw_t=\sum_kU_t^{-1}\cC_kf\,\mathrm dB_t^k
                     +\frac12\sum_kU_t^{-1}\cC_k^2f\dt.
\end{equation}
All these fields lie in $\VV$, with the localized integrability required
by \cref{lem:variationalproduct}. Indeed, $\cC_k$ and $U_t^{-1}$
preserve solenoidality, $U_t^{-1}$ preserves zero trace, and
$\cC_kf$ and $\cC_k^2f$ vanish in the fixed boundary collar.
In the product formula the projected reference coefficients are paired
with $w_t$ or $U_t^{-1}\cC_kf$. Both tests lie in $\HH$, so
$(PZ,h)=(Z,h)$ for either test $h$ and every $Z\in L^2$.
Since $(Y,w_t)=(j,f)$, applying \cref{lem:variationalproduct} to
\labelcref{eq:limitrefY} gives the physical momentum equation.
The cancellation of its metric corrections can be checked explicitly.
Its $B^k$ coefficient is
\[
 (j,2S_kf)+(j,\cC_kf)=(j,\cT_kf),
\]
and its $k$th second-order drift is
\begin{equation}\label{eq:Itorecoveryidentity}
 (j,K_k^uf)+\tfrac12(j,\cC_k^2f)+2(j,S_k\cC_kf)
                  =\tfrac12(j,\cT_k^2f).
\end{equation}
Indeed, as operator identities on smooth fields,
\begin{equation}\label{eq:operatorrecovery}
 \cT_k-\cC_k=2S_k,
 \qquad \cT_kS_k-S_k\cC_k=K_k^u.
\end{equation}
Expanding \labelcref{eq:operatorrecovery} proves
\labelcref{eq:Itorecoveryidentity}. The product rule supplies the mixed variation
$2(j,S_k\cC_kf)$. The independent $W$-term becomes
$\sigma(j,f)\,\mathrm dW$, with no extra $\sigma^2j$ drift.

The limiting chemical relation \labelcref{eq:limitrefmu} changes variables
to the exact physical relation \labelcref{eq:weakmu} with $F_\eps'$.
It implies, against a solenoidal test,
\[
 (\rho[\mu-F_\eps'(\phi)]\grad\phi,f)
                    =(\stress(\phi),\grad f).
\]
Here $\phi\in L^2_tH^2$, $\grad\phi\in L^\infty_tL^2$, and
$\mu-F_\eps'(\phi)\in L^2_tL^2$ make the identity meaningful by
approximation and \labelcref{eq:stressid}. Consequently the drift recovered
from $\mathfrak F_\eps$ is exactly the drift of \labelcref{eq:weakj}.

For a fixed $f\in C^\infty(\overline{\cO})$, use
$w_t=T_t^{-1}f=f\circ\Phi_t$ and
\[
 \mathrm dw_t=\sum_kT_t^{-1}L_kf\,\mathrm dB_t^k
                  +\tfrac12\sum_kT_t^{-1}L_k^2f\dt.
\]
Both $\varrho$ and $\varrho\psi$ have finite-variation reference equations. The
scalar version of \cref{lem:variationalproduct}, or its finite-variation
special case, recovers \labelcref{eq:weakrho,eq:weakq}. The transported
flux transforms by $J_t^{-1}J_t^{-\top}=M_t$, producing exactly
$m(\phi)\grad\mu$ in physical coordinates. The unrestricted boundary
trace of $f$ recovers the natural mobility condition. Applying the same
product rule to $h(\varrho)$, for $h\in C^2(\R)$, gives
\labelcref{eq:renormalizedphysical} for the full regularized solution.

The preceding estimates and identifications give the required full regularized solvability.
\begin{theorem}[Full regularized martingale solvability]
\label{thm:regularized}
Assume the conditions of \cref{thm:main}, and fix a sufficiently small
$\eps>0$. There exists a global full regularized weak martingale solution in the
sense of \cref{def:regularized}, with potential $F_\eps$, the given deterministic
initial data, and the natural boundary realization
\labelcref{eq:boundary}. It preserves the density bounds and the two
masses, satisfies the exact full fixed-test weak equations, and has a
renormalized density whose pullback solves \labelcref{eq:pullbackrho}.
It satisfies the regularized energy inequality and
\begin{equation}\label{eq:regsolvemom}
 \E\esssup_{t\le T}\cE_\eps(t)^p
       +\E\left(\int_0^T\cD\dt\right)^p
 \le C_{p,T}\bigl(1+\cE_\eps(\rho_0,u_0,\phi_0)^p\bigr),\quad p\ge2,
\end{equation}
with $C_{p,T}$ independent of sufficiently small $\eps$.
\end{theorem}
\begin{proof}
\Cref{prop:localfinite,prop:finiteglobal} construct the global finite
family. The discrete elliptic bound and \cref{prop:finitetight} give
its joint compactness at fixed $\eps$. The spatial passage above identifies
the reference equations, their joint martingales, and strong density
convergence. \Cref{lem:variationalproduct} and
\labelcref{eq:Itorecoveryidentity} recover all physical weak equations.
The initial values pass in their continuous negative-space versions;
\labelcref{eq:initialapproxv3} identifies the energy on the right of
\labelcref{eq:regsolvemom}. Density of the scalar spectral span in
$H^1(\cO)$ gives \labelcref{eq:limitrefmu,eq:limitrefq} for all
reference $H^1$ tests. The change of variables preserves $H^1$ in the
chemical relation, and the product rule above gives the physical phase
evolution for every $f\in C^\infty(\overline{\cO})$.

For the energy passage, \labelcref{eq:quadraticL1,eq:finiteStrongPhysical}
give almost sure $L^1(0,T)$ convergence of $\cR_n$ and each $\cN_{k,n}$.
The higher moments in \labelcref{eq:finiteglobalmom} upgrade the latter
convergence to $L^2(\Prob\otimes\mathrm dt)$. Hence
\cref{lem:martstability} identifies the joint energy-martingale coordinate
by its brackets with $\mathcal B$ and its own quadratic variation.
The two dissipations are lower semicontinuous. The potential
is now fixed and continuous with quadratic growth, so its term passes in
$L^1$ in time after the density and phase strong convergences, or by
Fatou when establishing the inequality. \Cref{lem:energyclosure}, applied to a countable dense family of
nonnegative time tests, gives the pathwise energy inequality for almost
every time. The progressive representatives are those of
\cref{lem:progressive}, and the enlarged-filtration martingale passage
uses \cref{lem:martstability}. The supremum
and dissipation moments pass by lower semicontinuity, yielding
\labelcref{eq:regsolvemom}. 

Testing the full chemical relation by $1$ gives the weighted mean of $\mu$.
Together with dissipation and weighted Poincar\'e, this yields
$\mu\in L^2_tH^1$ as in \labelcref{eq:finitemumean}.
Now $\rho(\mu-F_\eps'(\phi))\in L^2_tL^2$ by linear growth, so the
physical conormal elliptic estimate gives $\phi\in L^2_tH^2$. The density is strongly continuous in every
finite $L^p$, by renormalization and continuity of the flow.
The full chemical relation also gives the regularity of
\cref{def:regularized} by \cref{prop:phaseWp}.
\end{proof}

\subsection{Singular-potential limit and proof of the existence theorem}
\label{sec:conditional}

\begin{proof}[Proof of \cref{thm:main}]
Choose $\eps_n\downarrow0$ and let
$(\rho_n,u_n,\phi_n,\mu_n,\mathcal B_n)$ be the solutions supplied by
\cref{thm:regularized}. Write
$\cE_n=\cE_{\eps_n}(\rho_n,u_n,\phi_n)$. Since
\[
 F_{\eps_n}(\phi_0)\le F(\phi_0),\qquad
 \cE_{\eps_n}(\rho_0,u_0,\phi_0)\le\cE_0,
\]
\cref{prop:mu,prop:phaseWp} and the energy estimate give, for every
$p\ge2$,
\[
 \sup_n\E\left[
   \esssup_{t\le T}\cE_n(t)^p+
   \left(\int_0^T\cD_n\dt\right)^p+
   \|\mu_n\|_{L^2_tH^1_x}^{2p}+
   \|\phi_n\|_{L^2_tH^2_x}^{2p}+
   \|\beta_{\eps_n}(\phi_n)\|_{L^2_tL^6_x}^{2p}
 \right]<\infty.
\]

\emph{Joint compactness.}
Fix $s>d/2+3$ and write
$Y_s=(H^s(\cO))'$ and $V_s=H^s(\cO;\R^d)\cap\VV$.
Use the strong coordinates
\[
 (u_n,\phi_n)\in L^2_tL^2_x\times L^2_tL^2_x,
\]
the continuous coordinates
\[
 (\rho_n,q_n)\in C_tY_s\times C_tY_s,
 \qquad P_{\HH}j_n\in C_tV_s',
\]
and the weak coordinates
\[
 (u_n,\phi_n,\mu_n,\beta_{\eps_n}(\phi_n))
 \in L^2_t\VV\times L^2_tH^2_x\times L^2_tH^1_x
                 \times L^2_tL^6_x.
\]
Also retain the weak-star energy coordinates, the Brownian motions, the
flows and their inverses in $C_tC^2_x$, and the continuous energy and
fixed-test martingale remainders. The tests are chosen from countable
$C^2$-dense families of smooth scalar and solenoidal fields.

The strong coordinates are tight by \cref{prop:strongtight}. For the
continuous dual coordinates, let $(E,H)$ be $(H^s,L^2)$ or $(V_s,\HH)$
and let $P_K$ be the corresponding finite-mode projection.
Take $X_n=\rho_n,q_n$, or $P_{\HH}j_n$, respectively. Compactness
of $E\hookrightarrow H$ gives
\[
 d_K:=\sup_{\|h\|_E\le1}\|(I-P_K)h\|_H\longrightarrow0,
 \qquad
 \|P_LX_n-P_KX_n\|_{C_tE'}
 \le d_K\|X_n\|_{L^\infty_tH}\quad(L\ge K).
\]
The energy bound controls the right side in probability, while
\cref{lem:coordtime} gives tightness of each finite projection.
The weak coordinates are tight on bounded balls. Smooth-flow estimates
\citep{Kunita1990} and BDG give tightness of the remaining coordinates.

The Jakubowski representation theorem \citep{Jakubowski1998} therefore
gives a joint almost-surely convergent subsequence. Coordinates retained
in more than one topology are identified by their pairings with a
countable separating family of smooth space--time tests. On the
represented space, using the same notation,
\begin{equation}\label{eq:stronguphi}
 u_n\to u\quad\text{in }L^2_tL^2_x,
 \qquad \phi_n\to\phi\quad\text{in }L^2_tL^2_x
 \quad\text{almost surely}.
\end{equation}
Weak $L^2_tH^2_x$ convergence and interpolation imply
\begin{equation}\label{eq:stronggradphi}
 \phi_n\to\phi\quad\text{in }L^2_tH^1_x
 \quad\text{almost surely}.
\end{equation}
The flow coordinates converge jointly with the fields and retain their
prescribed law.

\emph{Density convergence.}
For volume-preserving maps $\Psi_n\to\Psi$ uniformly and any finite
$p\ge1$, smooth approximation gives
\[
 \|f_n\circ\Psi_n-f\circ\Psi\|_{L^p(\QT)}
 \le\|f_n-f\|_{L^p(\QT)}
       +\|f\circ\Psi_n-f\circ\Psi\|_{L^p(\QT)}
 \longrightarrow0
\]
whenever $f_n\to f$ in $L^p(\QT)$. The corresponding $H^1$ statement
follows from the chain rule and uniform convergence of the Jacobians.
Thus, with $\varrho_n=\rho_n\circ\Phi_n$,
\begin{equation}\label{eq:strongv}
 v_n=(D\Phi_n)^{-1}(u_n\circ\Phi_n)
 \longrightarrow v=(D\Phi)^{-1}(u\circ\Phi)
 \quad\text{in }L^2_tL^2_x.
\end{equation}
The sequence $(v_n)$ is bounded in $L^2_tH^1_0$ on each convergent
sample and is solenoidal. For every $h\in L^1(\QT)$,
\[
 \int_{\QT}\varrho_nh
 =\int_{\QT}\rho_n(h\circ\Phi_n^{-1})
 \longrightarrow\int_{\QT}\rho(h\circ\Phi^{-1}).
\]
Hence $\varrho_n\weakstar \varrho=\rho\circ\Phi$, and the pullback transport
equation passes to
\begin{equation}\label{eq:limittransport}
 \partial_t\varrho+\diver(\varrho v)=0,\qquad \varrho(0)=\rho_0.
\end{equation}
Renormalization \citep{DiPernaLions1989}, applied after extending the
zero-trace velocity across the boundary, yields
\[
 \|\varrho(t)\|_2^2=\|\rho_0\|_2^2,
 \qquad
 \|\varrho_n\|_{L^2(\QT)}^2=T\|\rho_0\|_2^2
                       =\|\varrho\|_{L^2(\QT)}^2.
\]
Weak convergence and equality of these norms imply strong $L^2(\QT)$
convergence. The density bounds and the composition estimate then give
\begin{equation}\label{eq:strongrho}
 \rho_n\to\rho=\varrho\circ\Phi^{-1}
 \quad\text{in }L^p(\QT),\qquad 1\le p<\infty.
\end{equation}
Renormalization also gives $\varrho\in C_tL^p_x$; continuity of the flow
therefore yields $\rho\in C_tL^p_x$ with the same positive bounds.

\emph{Chemical relation and nonlinear terms.}
By \cref{lem:graph} and the weak $L^2_tL^6_x$ coordinate,
\begin{equation}\label{eq:betalim}
 |\phi|<1\quad\text{a.e. in }\QT,
 \qquad
 \beta_{\eps_n}(\phi_n)\weak\beta(\phi)
       \quad\text{in }L^2_tL^6_x.
\end{equation}
For every $h\in L^2_tL^{6/5}_x$, bounded truncation and
\labelcref{eq:strongrho} give
\[
 \rho_nh\longrightarrow\rho h
       \quad\text{in }L^2_tL^{6/5}_x.
\]
Using these moving tests in the weak limits of $\mu_n$ and
$\beta_{\eps_n}(\phi_n)$, and using
\labelcref{eq:stronggradphi} for the remaining terms, gives the full
chemical relation \labelcref{eq:weakmu}.

Bounded density multipliers give
\begin{equation}\label{eq:qjstrong}
 q_n=\rho_n\phi_n\to\rho\phi=q,
 \qquad j_n=\rho_nu_n\to\rho u=j
 \quad\text{in }L^2(\QT).
\end{equation}
For example,
\[
 \|j_n-j\|_2
 \le\rhomax\|u_n-u\|_2+\|(\rho_n-\rho)u\|_2\longrightarrow0,
\]
where the last term follows by truncating the fixed field $u$ and using
\labelcref{eq:strongrho}. Consequently,
\begin{equation}\label{eq:convectlimit}
 \rho_nu_n\otimes u_n\longrightarrow\rho u\otimes u
 \quad\text{in }L^1(\QT),
\end{equation}
and
\begin{align}
 \|\stress(\phi_n)-\stress(\phi)\|_{L^1(\QT)}
 &\le\|A\|\,\|\grad\phi_n-\grad\phi\|_{L^2(\QT)}\nonumber\\
 &\quad\times\bigl(\|\grad\phi_n\|_{L^2(\QT)}
                  +\|\grad\phi\|_{L^2(\QT)}\bigr)
 \longrightarrow0.\label{eq:stresslimit}
\end{align}
The bounded coefficients $\nu(\phi_n)$ and $m(\phi_n)$ converge in
measure. Thus their products with $\mathbb D u_n$ and $\grad\mu_n$ converge
weakly against fixed tests. These convergences identify every drift in
the three weak equations.

\emph{Common-noise martingales.}
Use the joint history filtration of \cref{app:probability}. Sobolev-valued
coordinates enter through integrals over past times; the resulting
fields have progressive representatives by \cref{lem:progressive}.
The convergence above and the uniform moments give, for each fixed test
$\zeta$,
\[
 \mathcal G_{k,n}^{\zeta}\longrightarrow\mathcal G_k^{\zeta}
       \quad\text{in }L^2(\Prob\otimes\mathrm dt).
\]
By \cref{lem:martstability}, $\mathcal B$ is Brownian in the augmented
joint filtration, and the limiting martingale remainders satisfy
\labelcref{eq:jointbracket,eq:crossBrownian}. In particular,
\[
 N^\zeta=M^\zeta-
   \sum_{k\in I_\sigma}\int_0^\cdot
       \mathcal G_k^\zeta\,\mathrm d\mathcal B^k,
 \qquad [N^\zeta]_t=0,
 \qquad N^\zeta(0)=0,
\]
so $N^\zeta=0$. The $C^2$ density of the test families and BDG extend
these identities to all admissible smooth tests. This proves
\labelcref{eq:weakrho,eq:weakq,eq:weakj} with their common drivers.

\emph{Energy and renormalization.}
The strong convergences and \labelcref{eq:quadraticL1} give
\[
 \cR_n\to\cR\quad\text{in }L^1(0,T)\ \text{a.s.},
 \qquad
 \cN_{k,n}\to\cN_k
       \quad\text{in }L^2(\Prob\otimes\mathrm dt).
\]
The included energy martingale is therefore identified by
\cref{lem:martstability}. Weak lower semicontinuity gives, for every
nonnegative bounded time weight $\theta$,
\[
 \int_0^T\theta\cD\dt
 \le\liminf_n\int_0^T\theta\cD_n\dt,
\]
while Fatou's lemma and the regularization bounds give the corresponding
lower bound for the potential energy. \Cref{lem:energyclosure} then
yields the pathwise energy inequality and its moments.

For $h\in C^2(\R)$, renormalization of
\labelcref{eq:limittransport} gives
\[
 \partial_th(\varrho)=-\diver(h(\varrho)v)
       \quad\text{in }(H^1(\cO))'.
\]
Apply \cref{lem:variationalproduct} to $h(\varrho)$ and
$w_t=f\circ\Phi_t$, where $f\in C^\infty(\overline{\cO})$.
Changing variables gives \labelcref{eq:renormalizedphysical}.
The continuous tested coordinates retain the initial pairings, and
$f=1$ in the scalar equations preserves both masses. Finally,
\cref{prop:phaseWp} gives the asserted phase and stress regularity;
\cref{prop:initialtrace} gives the time representatives, the energy
inequality at every terminal time, and the strong initial traces.
\end{proof}

\begin{remark}[The two weights in reference coordinates]
The scalar phase mass matrix uses $\varrho_n$, while the velocity mass matrix
uses $\varrho_ng_t$. The stochastic differential of $g_t$ therefore enters both
the reference momentum and its quadratic covariation with the inverse-flow
test. These terms produce the physical It\^o correction in
\labelcref{eq:Itorecoveryidentity}.
\end{remark}

\section{Large deviations}\label{sec:ldp}

We prove \cref{thm:ldpupper} in the trajectory space and controlled
solution class of \cref{subsec:ldpsetting}. The argument uses controlled
compactness, an entropy change of measure and the uniqueness results
proved in the appendices.

\subsection{Controlled compactness}

To obtain compactness under controls, consider the scaled weak equations
with each $\delta\,\mathrm d\mathcal B^k$ replaced
by $\delta\,\mathrm d\widetilde{\mathcal B}^k+a_k\dt$.
The Brownian motion $\widetilde{\mathcal B}$ is standard on the
corresponding basis, and the control $a$ is predictable with
$\|a\|_{\mathscr U}<\infty$ almost surely. The It\^o corrections retain
the factor $\delta^2$. We consider solutions with the regularity,
renormalization and conserved masses of \cref{thm:main} and with
\begin{align}
 \cE_\delta(t)+\int_0^t\cD_\delta\ds
 &\le \cE_0+\int_0^t a\cdot\cN(X_\delta)\ds
      +Z_{E,\delta}(t),\label{eq:controlledenergy}\\
 Z_{E,\delta}(t)&=\delta\int_0^t\cN(X_\delta)\cdot
       \mathrm d\widetilde{\mathcal B}
       +\delta^2\int_0^t\cR(X_\delta)\ds.\nonumber
\end{align}
Such solutions arise by equivalent changes of measure from the original
martingale solutions. The notation also includes deterministic controlled
solutions at $\delta=0$.

\begin{lemma}[Controlled compactness]\label{lem:ldpcompact}
Assume the hypotheses of \cref{thm:main}. Let $\delta_n\to0$ and
let $a_n$ and $X_n$ satisfy the above controlled formulation, with
$0\le\delta_n\le1$. Suppose $\|a_n\|_{\mathscr U}$ is bounded in
probability, uniformly in $n$. From every subsequence one can extract a
further subsequence and represent its joint laws on a common probability
space such that, almost surely,
\begin{equation}\label{eq:ldpconv}
 a_n\weak a\text{ in }\mathscr U,\qquad X_n\to X\text{ in }\mathscr X,
 \qquad X\in\mathscr S(a).
\end{equation}
In particular, $J(a)\le\liminf_n J(a_n)$ almost surely on this space.
\end{lemma}
\begin{proof}
\emph{Energy and chemical bounds.}
By \cref{lem:energybounds}, $|\cN(X_n)|+|\cR(X_n)|\le C\cE_n$.
Define the continuous upper envelope
\[
 Y_n(t)=\cE_0+C\int_0^t(|a_n|+\delta_n^2)\cE_n\ds
          +\delta_n\int_0^t\cN(X_n)\cdot\mathrm d\widetilde{\mathcal B}_n.
\]
With $C$ sufficiently large, \labelcref{eq:controlledenergy} gives
$Y_n(t)\ge\cE_n(t)+\int_0^t\cD_n\ds$ for a.e. $t$. In particular,
$Y_n\ge1$ everywhere by continuity, and $\cE_n/Y_n\le1$ a.e.
It\^o's formula yields
\begin{align*}
 \log Y_n(t)&\le \log\cE_0+C\sqrt T\|a_n\|_{\mathscr U}
             +CT+\delta_n M_n(t),\\
 M_n(t)&=\int_0^t\frac{\cN(X_n)}{Y_n}\cdot
            \mathrm d\widetilde{\mathcal B}_n,\qquad
 [M_n]_T\le C T.
\end{align*}
The estimates hold also at $\delta_n=0$ by the ordinary chain rule.
Consequently $\sup_tY_n$, and hence
\begin{equation}\label{eq:ldpenergybound}
 H_n=1+\esssup_{t\le T}\cE_n(t)+\int_0^T\cD_n\dt,
\end{equation}
are bounded in probability. The endpoint dissipation estimate follows
by taking times increasing to $T$ in the envelope inequality.
The pathwise chemical-potential estimates of \cref{sec:singular} give
\begin{equation}\label{eq:ldpchembound}
 \|\mu_n\|_{L^2_tH^1_x}^2+\|\beta(\phi_n)\|_{L^2_tL^6_x}^2
       +\|\phi_n\|_{L^2_tW^{2,6}_x}^2\le C_T(1+H_n^2).
\end{equation}
Indeed, \labelcref{eq:mupoint,eq:betaLppointstrengthened,eq:conormalWpstrengthened}
apply to the full singular chemical relation.

\emph{Tested coordinates and strong compactness.}
For $\zeta=(f,g,v)$ as in \labelcref{eq:Gzeta}, write the sum of the
three controlled identities as
\[
 \Xi_n^\zeta(t)=\Xi_n^\zeta(0)+\int_0^t
    \big[D_n^\zeta+a_n\cdot\mathcal G_n^\zeta\big]\ds+Z_n^\zeta(t),
\]
where $D_n^\zeta$ is the deterministic drift and $Z_n^\zeta$ contains
only the stochastic integrals and transport corrections from the scaled
weak It\^o equations. The estimates in \cref{lem:coordtime} imply
\begin{align*}
 \|D_n^\zeta\|_{L^2(0,T)}&\le C_{\zeta,T}H_n,\qquad
 \|\mathcal G_n^\zeta\|_{L^\infty(0,T)}\le C_\zeta H_n^{1/2},\\
 \left\|\int_0^\cdot a_n\cdot\mathcal G_n^\zeta\ds\right\|_{C^{1/2}}
 &\le C_{\zeta,T}H_n^{1/2}\|a_n\|_{\mathscr U}.
\end{align*}
The martingale parts of $Z_n^\zeta$ and $Z_{E,n}$ have terminal brackets
bounded by $C_{\zeta,T}\delta_n^2 H_n$ and $C_T\delta_n^2 H_n^2$,
respectively. Their corrections in the uniform norm are bounded by
$C_{\zeta,T}\delta_n^2(1+H_n)$. For a continuous local martingale $M$
starting at zero,
\[
 \Prob(\sup_{t\le T}|M(t)|>\eta)\le
 \Prob([M]_T>r)+r/\eta^2,\qquad r,\eta>0,
\]
by stopping at bracket level $r$. Thus
\begin{equation}\label{eq:ldpremainders}
 Z_n^\zeta\to0,\qquad Z_{E,n}\to0
 \quad\text{in probability in }C([0,T]).
\end{equation}
The drift paths lie in bounded $C^{1/2}$ sets with arbitrarily high
probability. Hence the tested coordinates are tight in $C_t$.
Apply \cref{cor:masstight} to the two mass matrices
\labelcref{eq:velocitymassmatrix,eq:phasemassmatrix} to obtain strong
tightness of $(u_n,\phi_n)$ in $L^2_tL^2_x$.

Use the joint product of the strong $L^2_tL^2_x$ coordinates, the
continuous negative-space coordinates in $C_tY_s^2\times C_tV_s'$
with $Y_s=(H^s(\cO))'$, $V_s=H^s(\cO;\R^d)\cap\VV$ for $s>d/2+3$,
and the weak spaces $L^2_t\VV$, $L^2_tW^{2,6}_x$, $L^2_tH^1_x$ and
$L^2_tL^6_x$ for $u_n,\phi_n,\mu_n,\beta(\phi_n)$, respectively.
Finite projections and the uniform $L^\infty_tL^2_x$ bounds give
tightness of the continuous negative-space coordinates. Retain also
$a_n$ in the weak topology of $\mathscr U$ and the real coordinate $H_n$.
Weak balls in $\mathscr U$ are compact and the norm bound is tight.
The negative-space coordinates $(\rho_n,q_n,P_{\HH}j_n)$, the weak
spatial coordinates, and the countable family of remainders in
\labelcref{eq:ldpremainders} are tight by the estimates above. The
Jakubowski representation theorem gives, on the new space, pathwise
weak convergence of the controls, a uniform bound on $H_n$, and
vanishing remainders. In addition,
\[
 (u_n,\phi_n)\to(u,\phi)\text{ in }L^2_tL^2_x,
 \qquad \phi_n\to\phi\text{ in }L^2_tH^1_x.
\]
The latter follows by interpolation with \labelcref{eq:ldpchembound}.
The weak and strong copies of each field are identified by their
space--time pairings. For each $n$, the density and phase representatives
are recovered from their retained coordinates: the embeddings of
$C_tL^2_x$ into $C_tY_s$ and of $C_tL^2_x\cap L^2_tH^1_x$ into
$L^2_tL^2_x$ are injective Borel maps of Polish spaces and have Borel
inverses on their images. Hence the all-time bounds and the energy
inequalities of the approximating paths retain their original laws.
All identities below concern the represented paths, with the stochastic
integrals retained as continuous remainder coordinates.

\emph{Density and controlled equations.}
The negative-space convergence and the uniform density bound give
uniform-in-time weak $L^2$ convergence of $\rho_n$. In particular, for
fixed $f$, $(\rho_n,L_k f)\to(\rho,L_k f)$ in $C_t$.
Together with $a_n\weak a$ and strong velocity convergence, this gives
\[
 \partial_t\rho+\diver\big[\rho(u+\sum_k a_k b_k)\big]=0,
 \qquad \rho(0)=\rho_0.
\]
The advecting field is divergence-free, with zero boundary trace,
and belongs to $L^2_tH^1_x$. Extend the density and the divergence-free advecting field by zero
across the boundary. The scalar weak equation with unrestricted boundary
tests gives the transport equation on the extended domain. Renormalization
\citep{DiPernaLions1989} gives $\rho\in C_tL^p_x$ for finite $p$ and
\[
 \|\rho(t)\|_2=\|\rho_n(t)\|_2=\|\rho_0\|_2,\qquad 0\le t\le T.
\]
Since the range of $\rho\in C_tL^2$ is compact in $L^2$,
uniform weak convergence and a finite $L^2$ net imply
\begin{equation}\label{eq:zerorhonorm}
 \sup_{t\le T}\|\rho_n(t)-\rho(t)\|_2^2
 =2\sup_{t\le T}(\rho(t)-\rho_n(t),\rho(t))\longrightarrow0.
\end{equation}
The density bounds extend this to $C_tL^p_x$ for every finite $p$.
Along a further subsequence the phases converge almost everywhere;
the blow-up of $\beta$ at the pure states and the $L^2_tL^6_x$ bound
imply $|\phi|<1$ a.e. and identify the weak limit of $\beta(\phi_n)$.
Since $\rho_n f\to\rho f$ in $L^2_tL^{6/5}_x$ for every $f$ in that
space, the chemical relation passes to the limit. The strong
velocity, phase and gradient convergences give
\begin{align*}
 &q_nu_n\to qu,\quad j_n\otimes u_n\to j\otimes u,
 \quad\stress(\phi_n)\to\stress(\phi) &&\text{in }L^1(\QT),\\
 &m(\phi_n)\grad\mu_n\weak m(\phi)\grad\mu,\quad
 \nu(\phi_n)\mathbb D u_n\weak\nu(\phi)\mathbb D u &&\text{in }L^2(\QT).
\end{align*}
In particular,
\begin{align*}
 &q_n\to q,\quad j_n\to j &&\text{in }L^2(\QT),\\
 &\mathcal G_n^\zeta\to\mathcal G^\zeta &&\text{in }L^2(0,T;\R^{I_\sigma}).
\end{align*}
For every $t$, strong convergence of the coefficients and weak
convergence of the controls give
\[
 \int_0^t a_n\cdot\mathcal G_n^\zeta\ds
       \longrightarrow\int_0^t a\cdot\mathcal G^\zeta\ds.
\]
This proves the controlled weak equations for $X$ and identifies the
continuous mass and projected momentum coordinates.

\emph{Energy and time representatives.}
The same strong convergences and density bounds yield
\[
 \cN(X_n)\to\cN(X)\text{ in }L^1(0,T;\R^{I_\sigma}),
 \qquad \sup_n\|\cN(X_n)\|_{L^\infty(0,T)}<\infty.
\]
Interpolation gives strong $L^2$ convergence. The energy work therefore
converges pointwise in terminal time:
\[
 \int_0^t a_n\cdot\cN(X_n)\ds\to\int_0^t a\cdot\cN(X)\ds.
\]
These primitives are uniformly $1/2$-H\"older continuous, so the
convergence is uniform in $t$. Integrating \labelcref{eq:controlledenergy}
against a nonnegative smooth time test, using $L^1$ energy convergence,
weak lower semicontinuity of dissipation and \labelcref{eq:ldpremainders},
gives \labelcref{eq:skelenergy} for a.e. terminal time. The proof of \cref{prop:initialtrace}, with the continuous work primitive
in place of the stochastic remainder, extends it to all times and gives
the strong initial traces. To obtain uniform-in-time phase convergence,
let $t_n\to t$. The uniform $H^1$ bound gives a subsequence with
$\phi_n(t_n)\to\psi$ in $L^2$. Then
\[
 q_n(t_n)=\rho_n(t_n)\phi_n(t_n)\to\rho(t)\psi\text{ in }L^2,
 \qquad q_n(t_n)\to q(t)\text{ in }Y_s.
\]
Since $q(t)=\rho(t)\phi(t)$ and $\rho(t)\ge\rhomin$, we have
$\psi=\phi(t)$. Continuity of $\phi$ and compactness of the time interval
give $\phi_n\to\phi$ in $C_tL^2_x$. The full chemical relation and
\cref{prop:phaseWp} give the remaining phase and capillary-stress
regularity required in $\mathscr S(a)$. This proves
\labelcref{eq:ldpconv}. Weak lower semicontinuity of the control norm
proves the cost inequality.
\end{proof}

Taking $a_n=0$ in \cref{lem:ldpcompact} gives the vanishing-noise limit:
the laws $P_\delta$ are relatively compact in $\mathscr X$, and every
limit is concentrated on $\mathscr S(0)$.

\subsection{Entropy and compact action sublevels}

For equivalent probability measures $\mathbb Q,\Prob$ on a filtered
space, let $\mathrm{Ent}(\mathbb Q\mid\Prob)=\E_{\mathbb Q}\log(\dd\mathbb Q/\dd\Prob)$.
The following elementary entropy estimate permits the use of martingale
solutions on arbitrary stochastic bases.

\begin{lemma}[Brownian drift under an entropy tilt]\label{lem:ldpentropy}
Let $\mathcal B$ be a finite-dimensional Brownian motion relative to
the filtration under $\Prob$. If $\mathbb Q\sim\Prob$ on $\Fcal_T$ and
$\mathrm{Ent}(\mathbb Q\mid\Prob)<\infty$, there is a predictable process
$c$ such that
\begin{equation}\label{eq:ldpentropy}
 \widetilde{\mathcal B}=\mathcal B-\int_0^\cdot c\ds
 \text{ is Brownian under }\mathbb Q,\qquad
 \frac12\E_{\mathbb Q}\int_0^T|c|^2\dt
       \le\mathrm{Ent}(\mathbb Q\mid\Prob).
\end{equation}
\end{lemma}
\begin{proof}
Write $D=\mathrm{Ent}(\mathbb Q\mid\Prob)$. For bounded predictable
simple $w$, let $M_w=\int_0^T w\cdot\mathrm d\mathcal B$. Its two-sided
exponential moments under $\Prob$ and the entropy inequality imply
$\E_{\mathbb Q}|M_w|<\infty$. The exponential martingale and the
entropy inequality (which follows from Jensen's inequality) then give
\[
 \lambda\E_{\mathbb Q}\int_0^T w\cdot\mathrm d\mathcal B
       -\tfrac12\lambda^2\E_{\mathbb Q}\int_0^T|w|^2\dt\le D,
 \qquad \lambda\in\R.
\]
Optimizing in $\lambda$ gives a bounded linear functional on predictable
$L^2(\mathbb Q\otimes\dt)$, of norm at most $\sqrt{2D}$. The Riesz
representation theorem gives a predictable $c$ with
\[
 \E_{\mathbb Q}\int_0^T w\cdot\mathrm d\mathcal B
 =\E_{\mathbb Q}\int_0^T w\cdot c\dt,\qquad
 \E_{\mathbb Q}\int_0^T|c|^2\dt\le2D.
\]
Take $w=\mathbf 1_A\mathbf 1_{(s,t]}e_k$, $A\in\Fcal_s$.
This shows that $\widetilde{\mathcal B}$ is a continuous
$\mathbb Q$-martingale. Integrability of its coordinates follows from
the entropy inequality for the Gaussian coordinates of $\mathcal B$
and the $L^2$ bound on $c$. Equivalence of the measures preserves
quadratic variation, so $[\widetilde{\mathcal B}^i,\widetilde{\mathcal B}^j]_t
=t\,\mathbf 1_{i=j}$. L\'evy's characterization proves the claim.
\end{proof}

For deterministic $a\in\mathscr U$, define on the basis of any scaled
martingale solution
\begin{equation}\label{eq:ldpdettilt}
 \frac{\dd\mathbb Q_\delta^a}{\dd\Prob_\delta}
 =\exp\left\{\delta^{-1}\int_0^T a\cdot\mathrm d\mathcal B
                  -\delta^{-2}J(a)\right\}.
\end{equation}
The exponential has mean one. Under $\mathbb Q_\delta^a$,
$\mathcal B-\delta^{-1}\int_0^\cdot a\ds$ is Brownian by Girsanov's
theorem, and $\delta^2\mathrm{Ent}(\mathbb Q_\delta^a\mid\Prob_\delta)=J(a)$.
The original solution satisfies the controlled equations and
\labelcref{eq:controlledenergy} under this measure. The density
renormalization and both mass identities are preserved by equivalence.
Applying \cref{lem:ldpcompact} as $\delta\downarrow0$ proves
$\mathscr S(a)\ne\varnothing$ for every $a\in\mathscr U$.

\begin{proposition}[Compact action sublevels]\label{prop:ldpgood}
The function $I$ in \labelcref{eq:ldprate} is a good rate function on
$\mathscr X$. If $I(X)<\infty$, the infimum defining $I(X)$ is attained.
Moreover, $\{I=0\}=\mathscr S(0)$.
\end{proposition}
\begin{proof}
For $M\ge0$, apply \cref{lem:ldpcompact} with $\delta_n=0$ to any
sequence $(a_n,X_n)$ satisfying $J(a_n)\le M$, $X_n\in\mathscr S(a_n)$.
The deterministic version of its argument gives
\[
 a_n\weak a,\qquad X_n\to X,\qquad X\in\mathscr S(a),\qquad J(a)\le M
\]
along a subsequence. The same argument applied to a minimizing control
sequence for a fixed $X$ gives attainment of the infimum. Hence
\[
 \{X:I(X)\le M\}=\{X:X\in\mathscr S(a)\text{ for some }J(a)\le M\}
\]
is compact. At $M=0$ the only control is zero.
\end{proof}

\subsection{Proof of the large-deviation theorem}

\begin{proof}[Proof of \cref{thm:ldpupper}]
The controlled solution sets are nonempty by the deterministic tilt
above, and \cref{prop:ldpgood} proves that $I$ is a good rate function.
\emph{Upper bound.}
Let $f:\mathscr X\to\R$ be bounded and continuous. Set
\[
 V_\delta=-\delta^2\log\E_\delta e^{-f(X_\delta)/\delta^2},
 \qquad
 \frac{\dd\mathbb Q_\delta}{\dd\Prob_\delta}
   =\frac{e^{-f(X_\delta)/\delta^2}}
          {\E_\delta e^{-f(X_\delta)/\delta^2}}.
\]
Directly from this definition,
\begin{align*}
 V_\delta&=\E_{\mathbb Q_\delta}f(X_\delta)
          +\delta^2\mathrm{Ent}(\mathbb Q_\delta\mid\Prob_\delta),\\
 \delta^2\mathrm{Ent}(\mathbb Q_\delta\mid\Prob_\delta)
 &\le\sup f-\inf f.
\end{align*}
By \cref{lem:ldpentropy}, under $\mathbb Q_\delta$ the Brownian
differential is $\mathrm d\widetilde{\mathcal B}+c_\delta\dt$.
With $a_\delta=\delta c_\delta$, the solution has the controlled
formulation, including \labelcref{eq:controlledenergy}, and
\[
 \E_{\mathbb Q_\delta}J(a_\delta)\le
      \delta^2\mathrm{Ent}(\mathbb Q_\delta\mid\Prob_\delta).
\]
The controls are therefore bounded in probability. Along a sequence
realizing the lower limit of $V_\delta$, use \cref{lem:ldpcompact}
under the tilted measures. Fatou's lemma and bounded continuity of $f$
yield
\begin{align}
 \liminf_{\delta\downarrow0}V_\delta
 &\ge \E\big[f(X)+J(a)\big]\nonumber\\
 &\ge \inf_{Y\in\mathscr X}\{f(Y)+I(Y)\}.
 \label{eq:ldplaplaceupper}
\end{align}
For a nonempty closed set $F$, take
$f_L(Y)=L\min(1,\operatorname{dist}_{\mathscr X}(Y,F))$.
Since $P_\delta(F)\le\E_\delta e^{-f_L(X_\delta)/\delta^2}$,
\[
 \limsup_{\delta\downarrow0}\delta^2\log P_\delta(F)
 \le -\inf_{Y\in\mathscr X}[I(Y)+f_L(Y)].
\]
The infimum on the right before the minus sign increases to $\inf_F I$
as $L\to\infty$: any sequence of approximate minimizers with bounded
objective has a convergent subsequence in a compact sublevel of $I$,
and its limit lies in $F$. The case of unbounded objective is immediate.
This proves \labelcref{eq:ldpupper} (also trivially for $F=\varnothing$).

\emph{Lower bound.}
Fix $a\in\mathscr U$ with $\mathscr S(a)\subset U$. Under
$\mathbb Q_\delta^a$ of \labelcref{eq:ldpdettilt}, the state laws are
relatively compact and every limit is concentrated on $\mathscr S(a)$,
by \cref{lem:ldpcompact}. Since $U$ is open, the Portmanteau theorem
gives $q_\delta=\mathbb Q_\delta^a(X_\delta\in U)\to1$.
For $p_\delta=\Prob_\delta(X_\delta\in U)$ the entropy inequality on
the two-element partition gives
\begin{align*}
 \delta^{-2}J(a)
 &=\mathrm{Ent}(\mathbb Q_\delta^a\mid\Prob_\delta)\\
 &\ge q_\delta\log\frac{q_\delta}{p_\delta}
       +(1-q_\delta)\log\frac{1-q_\delta}{1-p_\delta}\\
 &\ge q_\delta\log(1/p_\delta)-\log 2.
\end{align*}
Thus $\liminf_{\delta\downarrow0}\delta^2\log p_\delta\ge-J(a)$.
Taking the infimum of $J(a)$ over such controls proves
\labelcref{eq:ldplowerpartial}. If every controlled solution set is a
singleton, that infimum is precisely $\inf_U I$. More generally,
the same conclusion holds if these two infima agree for every open set.

\emph{The full principle and continuity.}
In case \textup{(ii)(a)}, \cref{thm:homogeneousunique} gives
$\mathscr S(a)=\{X^a\}$ for every control; in case \textup{(ii)(b)},
the same conclusion follows from \cref{thm:roughcontrolledunique}.
Thus \labelcref{eq:ldplowerpartial} gives \labelcref{eq:ldplowerfull}.
If $a_n\rightharpoonup a$ in a bounded subset of $\mathscr U$,
\cref{lem:ldpcompact} at $\delta_n=0$ gives relative compactness of
$X^{a_n}$, with every limit in $\mathscr S(a)=\{X^a\}$.
Hence $X^{a_n}\to X^a$ in $\mathscr X$.
Finally, $\{I=0\}=\{X^0\}$ and compactness of the action sublevels imply
\[
 c_r:=\inf_{\{\|X-X^0\|_{\mathscr X}\ge r\}}I(X)>0,\qquad r>0,
\]
where the infimum may be infinite. The closed-set upper bound gives
$P_\delta\{\|X-X^0\|_{\mathscr X}\ge r\}\to0$, which proves convergence
to the point mass at $X^0$.

\end{proof}

\appendix
\section{Approximation and stochastic compactness}\label{app:technical}

\subsection{Potential regularization}\label{app:regularization}
\label{app:compatibility}

The extension \labelcref{eq:betareg} has $\beta_\eps'\ge0$ and
$\beta_\eps(0)=0$. On $(0,1)$, the logarithmic derivative $\beta$ is
convex, so its tangent extension at $1-\eps$ lies below $\beta$ until
$1$. By oddness and integration, $F_\eps\le F$ on $[-1,1]$.
For sufficiently small $\eps$, choose $a<1$ close enough to $1$ that
$F'(a)>0$ and $\beta'(a)>\lambda_1$. Then $F_\eps$ is increasing on
$[a,\infty)$ whenever $1-\eps>a$. Thus for $s_n\to1$,
\[
 \liminf_nF_{\eps_n}(s_n)\ge F(a).
\]
Letting $a\uparrow1$ yields the lower bound $F(1)$. The other endpoint
is treated by symmetry. In the interior the regularization is eventually
inactive. For $|s|>1$ the positive exterior quadratic coefficient tends
to infinity, so $F_{\eps_n}(s_n)\to\infty$ if $s_n\to s$ outside the
physical interval. These facts justify the potential-energy lower bound
used in \cref{thm:main}.

The uniform nonnegativity choice can be made once for all sufficiently
small $\eps$: the exterior portions have no new minima beyond the compact
physical interval when the endpoint slopes point outward. A fixed shift
of the original potential therefore controls the regularized minima.

\subsection{Joint filtrations and measurable versions}\label{app:probability}\label{app:stochastictools}

The spatial Galerkin limit and the singular-potential limit use a joint
history filtration for the solution, flow and Brownian coordinates. We establish martingale stability in this
filtration and choose progressive representatives of the Bochner-space
coordinates.

For a continuous scalar or Banach-valued path, use its evaluations at times
not exceeding $s$. For a coordinate $z\in L^2(0,T;E)$, where $E$ is
separable and reflexive, use the integrals
\begin{equation}\label{eq:pastintegrals}
 \int_0^s\langle z(t),\ell\rangle\eta(t)\dt,
 \qquad \ell\in\mathscr D\subset E',
\end{equation}
where $\mathscr D$ is a countable separating family and the scalar test
functions are taken from a countable dense family, with support in the past.
The same construction uses the separable predual for weak-star coordinates.
Their restrictions to $[0,s]$ generate the raw history sigma algebra
$\mathcal F_s^0$. This construction is measurable on
the indicated weak and strong path spaces. Each of the linear history
coordinates is continuous in its specified topology. Bounded continuous
functions of finitely many such coordinates form a determining class for
martingale identities, by the monotone-class theorem. Rational times and
continuity of the continuous coordinates suffice to use a single null set.

\begin{lemma}[Stability of the common-noise martingale problem]
\label{lem:martstability}
Suppose a represented sequence of joint histories converges almost surely
in the path topologies just described. Let $\mathcal B_n$ be a standard
$L$-dimensional Brownian motion relative to the full approximating history,
with $\mathcal B_n\to\mathcal B$ in $C_t\R^L$. For each member $a$ of
a countable family, let $M_n^a$ be a continuous martingale with $M_n^a(0)=0$,
$M_n^a\to M^a$ in $C_t\R$, and
\begin{align}
 [M_n^a,M_n^b]_t&=\int_0^t g_n^a(s)\cdot g_n^b(s)\ds,
 \label{eq:stabbrackets}\\
 [M_n^a,\mathcal B_n^\ell]_t&=\int_0^t g_{n,\ell}^a(s)\ds.
 \label{eq:stabcross}
\end{align}
Assume $g_n^a\to g^a$ in $L^2(\Prob\otimes\mathrm dt;\R^L)$ and,
for some $p>2$ (which may depend on a finite subfamily),
\begin{equation}\label{eq:stabUI}
 \sup_n\E\sup_{t\le T}|M_n^a(t)|^p<\infty.
\end{equation}
The $g^a$ have progressive representatives relative to the limiting history.
Then, for the usual augmentation of that history, $\mathcal B$ is Brownian,
$M^a$ are martingales, and
\begin{equation}\label{eq:stabrepresentation}
 M^a(t)=\sum_{\ell=1}^L\int_0^t g_\ell^a(s)\dd\mathcal B^\ell(s).
\end{equation}
\end{lemma}
\begin{proof}
Fix $s<t$ and a bounded continuous past-history cylinder $H$; let $H_n$
be the same cylinder evaluated at the approximating history. The convergence
of history coordinates gives $H_n\to H$ almost surely, and all $H_n$ are
uniformly bounded. The martingale identities against $H_n$ pass for
$M_n^a(t)-M_n^a(s)$ by \labelcref{eq:stabUI}. The same argument passes
Brownian increments and
$\mathcal B_n^i\mathcal B_n^j-\delta_{ij}t$. It also passes
$M_n^aM_n^b-\int g_n^a\cdot g_n^b$ and
$M_n^a\mathcal B_n^\ell-\int g_{n,\ell}^a$.
Indeed, products of the martingales are uniformly integrable by $p>2$,
while
\[
 \|g_n^a\cdot g_n^b-g^a\cdot g^b\|_{L^1(\Prob\otimes\mathrm dt)}
 \le\|g_n^a-g^a\|_2\|g_n^b\|_2
          +\|g^a\|_2\|g_n^b-g^b\|_2\longrightarrow0.
\]
A monotone-class argument gives the identities on $\mathcal F_s^0$.
Continuity and uniform integrability extend the initially countable time
identities to all $s,t$. Passing to the right-continuous augmentation
uses $t_j\downarrow s$, reverse conditional expectations, and $L^1$
continuity of each martingale. Completion by null sets changes none of the
identities. The continuous martingale characterization, with covariance
$\delta_{ij}t$, shows that $\mathcal B$ is Brownian for this augmented
filtration.

The limiting versions of \labelcref{eq:stabbrackets,eq:stabcross} now
identify the integrals. In fact,
$N^a=M^a-\sum_\ell\int g_\ell^a\dd\mathcal B^\ell$ is a continuous
local martingale starting at zero, with
\[
 [N^a]_t=\int_0^t|g^a|^2\ds+\int_0^t|g^a|^2\ds
           -2\sum_\ell\int_0^t g_\ell^a\dd[M^a,\mathcal B^\ell]=0.
\]
Thus $N^a=0$ for each $a$, simultaneously for the countable family.
\end{proof}

\begin{lemma}[Progressive representatives from histories]
\label{lem:progressive}
Let $E$ be a separable Banach space and let $z$ be a random Bochner-space
coordinate with $\E\int_0^T\|z(t)\|_E^2\dt<\infty$. Suppose the
Bochner integrals of $z$ on $[0,t]$ are measurable with respect to
$\mathcal F_t^0$ as defined above. Then its equivalence class has a
progressively measurable representative relative to the augmented history.
\end{lemma}
\begin{proof}
Extend $z$ by zero for negative times and set
\[
 z_h(t)=h^{-1}\int_{t-h}^{t}z(s)\ds.
\]
Each $z_h$ has continuous $E$-valued paths and is adapted, because its
integral only uses the past and present. Separability and the separating
linear tests make this Banach-valued measurability equivalent to that of
the indicated coordinates. A continuous adapted process is progressively
measurable. Translations are continuous in $L^2(\Prob\otimes\mathrm dt;E)$,
so $z_h\to z$ in that space. A subsequence converges pointwise outside a
product-measure null set. Its pointwise limit, defined to be zero where
convergence fails, is progressive and represents $z$. Local moment versions
follow by the corresponding norm truncations.
\end{proof}

In the main construction this lemma applies to $u$ in $\HH$, to $\phi$
in $H^1$, to $\mu$ in $H^1$, and to the singular derivative in $L^6$.
The density has its adapted continuous $L^p$ version. Products such as
$\rho u$, $\rho\phi$, and the energy-noise coefficients are then defined
on these consistent representatives, up to the usual product-measure null
sets. The continuous tested martingale versions specify the weak equations
at all times. No time derivative of $\mu$, and no point evaluation of a
weak $L^2$ path before choosing a representative, is used.

At both limits each tested martingale remainder is included as a continuous
joint coordinate. For the physical tests in \labelcref{eq:Gzeta} the
coefficients are bounded by $C_\zeta(1+\cE_n^{1/2})$ using
\cref{lem:poincare} and the density bounds. For reference tests the extra
factor is polynomial in the flow norms, as in \cref{lem:referenceSDE}.
The flow and derivative-flow equations can also be tested at a countable
dense set of spatial points. Their coefficients depend continuously on
the represented flow and its derivatives and have all finite moments of
their time suprema. These bounds give \labelcref{eq:stabUI} and tightness
of the remainders by BDG, and give uniform integrability of the squared
coefficients. The martingale characterization therefore retains the flow
equations in the full joint history.

For the energy martingale, take $z_n=\sqrt{\rho_n}u_n$ or
$z_n=\grad\phi_n$. Each converges to its corresponding $z$ in
$L^2(\QT)$ almost surely at both limits. For the kinetic field, use
the uniform bound and convergence in measure of $\sqrt{\rho_n}$ to
obtain $\|(\sqrt{\rho_n}-\sqrt\rho)u\|_{L^2(\QT)}\to0$.
The coefficients in \labelcref{eq:noiseenergy,eq:noiseenergy0,eq:Rdef}
are finite sums of quadratic forms controlled by
\labelcref{eq:quadraticL1}. Thus $\cR_n\to\cR$ and $\cN_{k,n}\to\cN_k$ in
$L^1(0,T)$ almost surely, which also implies convergence in measure
on probability--time space. For any $p>2$, \labelcref{eq:coeffbound} and
the energy-supremum moment bound yield
$\sup_n\E\int_0^T|\cN_{k,n}|^p\dt<\infty$. Vitali's theorem now gives
$\cN_{k,n}\to\cN_k$ in $L^2(\Prob\otimes\mathrm dt)$, as required
for the brackets in \cref{lem:martstability}.

\subsection{Pathwise energy closure and the initial trace}
\label{app:energyclosure}
\begin{lemma}[Time-integrated energy closure]\label{lem:energyclosure}
On a represented probability space suppose the approximate fields have
uniform positive bounded densities and, almost surely,
\[
 \rho_n\to\rho\text{ in every finite }L^p(\QT),\qquad
 u_n\to u\text{ in }L^2(\QT),\qquad
 \phi_n\to\phi\text{ in }L^2_tH^1_x,
\]
with weak convergence of $\mathbb D u_n$ and $\grad\mu_n$ in $L^2(\QT)$.
Let the nonnegative potentials $F_n$ satisfy
$\liminf_nF_n(s_n)\ge F_*(s)$ whenever $s_n\to s$. Assume the approximate
energy inequalities hold almost surely for almost every time, their initial
energies have limsup at most $E_0$, and
\[
 M_{E,n}\to M_E\text{ in }C([0,T]),\qquad
 \cR_n\to\cR\text{ in }L^1(0,T)
\]
almost surely. The bounded viscosity and mobility coefficients converge
in measure to their intended limits. Then the limiting fields satisfy
\labelcref{eq:energyineq} with potential $F_*$, almost surely for almost
every time. The uniform energy-supremum and dissipation moments pass to the
limit. This statement covers both the fixed-$\eps$ spatial limit and the
singular-potential limit.
\end{lemma}
\begin{proof}
For a nonnegative $\theta\in C_c^\infty(0,T)$ put
$K_\theta(s)=\int_s^T\theta(t)\dt$. Fubini's theorem gives the exact
integrated approximate inequality
\begin{align}
 &\int_0^T\theta(t)\cE_n(t)\dt+
                  \int_0^TK_\theta(s)\cD_n(s)\ds
 \nonumber\\
 &\quad\le E_{0,n}\int_0^T\theta(t)\dt
       +\int_0^T\theta(t)M_{E,n}(t)\dt
       +\int_0^TK_\theta(s)\cR_n(s)\ds.
 \label{eq:energysmear}
\end{align}
The two terms on the right involving paths converge by the stated strong
convergences. For the left side, boundedness and convergence in measure
of the coefficients imply, for example,
$\sqrt{m(\phi_n)}\grad\mu_n\weak\sqrt{m(\phi)}\grad\mu$ in $L^2$.
To verify this, multiply any fixed $L^2$ test by the bounded square-root
coefficient and use dominated convergence on that test. Weighted norm
lower semicontinuity then treats $K_\theta\cD_n$. The kinetic and
quadratic gradient energies pass by the strong convergences (lower
semicontinuity would suffice). Nonnegativity and the pointwise liminf
condition allow Fatou's lemma for the potential. An almost-everywhere subsequence supplies the pointwise liminf for
this lower bound.

Choose a countable uniformly dense determining family of nonnegative smooth
time tests. On a single probability-one set the limiting form of
\labelcref{eq:energysmear} holds for that family, and hence for all
nonnegative smooth tests by integrability. The resulting distributional
inequality of integrable time functions is precisely
\labelcref{eq:energyineq} for almost every time. In particular, the result
is pathwise; passing only the expectation of \labelcref{eq:energysmear}
would prove a strictly weaker assertion.

The functional $\esssup_t\cE(t)$ is lower semicontinuous under the same
convergences. One way to see this is to take a subsequence attaining the
liminf of the approximate essential suprema and apply the preceding lower
bound to $\int\theta\cE_n\le(\esssup\cE_n)\int\theta$.
The dissipation integral is lower semicontinuous as well. Fatou's lemma on the probability space passes their moments.
\end{proof}

For the fixed regularized potential the liminf hypothesis follows from
continuity. For $F_n=F_{\eps_n}$ and $F_*=F$ extended by $+\infty$
outside $[-1,1]$, it is proved in \cref{app:regularization}. At the spatial
limit the coefficients $\cR_n$ converge in $L^1_t$ from strong velocity
and phase-gradient convergence; the same holds in the singular limit.
The continuous energy-martingale coordinate is identified by
\cref{lem:martstability} through its joint brackets with the driving
Brownian motion.

\begin{proposition}[Time representatives and strong initial trace]
\label{prop:initialtrace}
Suppose a singular solution satisfies the regularity and weak equations
of \cref{def:solution} and the from-zero energy inequality
\labelcref{eq:energyineq} for almost every terminal time, almost surely.
There are unique weakly continuous representatives, up to
indistinguishability, with
\[
 u\in C_{\mathrm w}([0,T];\HH),\qquad
 \phi\in C_{\mathrm w}([0,T];H^1(\cO))\cap C([0,T];L^2(\cO))
 \quad\text{almost surely}.
\]
Here $C_{\mathrm w}$ denotes continuity in the weak topology of the
indicated space. These representatives are progressively measurable.
Almost surely, for every $t\in[0,T]$, $|\phi(t)|\le1$ a.e.\ in $\cO$
and \labelcref{eq:energyineq} holds with terminal time $t$. Moreover,
\begin{equation}\label{eq:initialstrong}
 \lim_{t\downarrow0}
       \bigl(\|u(t)-u_0\|_2+\|\phi(t)-\phi_0\|_{H^1}\bigr)=0
 \qquad\text{almost surely}.
\end{equation}
\end{proposition}
\begin{proof}
Let $P$ be the $L^2$ orthogonal projection onto $\HH$. The weak
equations give continuous adapted scalar coordinates of
$\mathfrak m=P(\rho u)$ and $q=\rho\phi$ against countable dense families of
smooth solenoidal and scalar tests, respectively. Fix a sample for
which all these coordinates agree with the fields at almost every time,
the spatial bounds hold, and $\rho$ is continuous in $L^2$. The essential
bounds of $\mathfrak m$ in $\HH$ and $q$ in $L^2$ bound the tested functionals on
the rational spans of the two test families. By continuity these bounds
hold at every time. Extension by density and the Riesz theorem yield
$\mathfrak m\in C_{\mathrm w}([0,T];\HH)$ and $q\in C_{\mathrm w}([0,T];L^2)$,
with $\mathfrak m(0)=P(\rho_0u_0)$ and $q(0)=\rho_0\phi_0$.

Density continuity keeps $\rhomin\le\rho(t)\le\rhomax$ at every time.
If $s\to t$, then $\rho(s)\to\rho(t)$ in measure. For every continuous
function $b$ on $[\rhomin,\rhomax]$, multiplication by $b(\rho(s))$
therefore converges strongly on each fixed $L^2$ vector to multiplication
by $b(\rho(t))$, by boundedness and convergence in measure.
On $\HH$ set $A_{\rho(t)}v=P(\rho(t)v)$. This self-adjoint operator is
bounded below by $\rhomin I$, and $A_{\rho(s)}\to A_{\rho(t)}$ strongly
on each vector. The identity
\[
 A_{\rho(s)}^{-1}-A_{\rho(t)}^{-1}
 =A_{\rho(s)}^{-1}(A_{\rho(t)}-A_{\rho(s)})A_{\rho(t)}^{-1}
\]
and $\|A_{\rho(s)}^{-1}\|\le\rhomin^{-1}$ give the same continuity for the
inverse. Define $u(t)=A_{\rho(t)}^{-1}\mathfrak m(t)$ and $\phi(t)=q(t)/\rho(t)$.
For fixed $v\in\HH$, $(u(s),v)=(\mathfrak m(s),A_{\rho(s)}^{-1}v)$ converges to
$(\mathfrak m(t),A_{\rho(t)}^{-1}v)$.
Testing $q(s)$ against $f/\rho(s)$ for $f\in L^2$ proves weak $L^2$
continuity of $\phi$ in the same way. The representatives agree with the
original fields almost everywhere in time and take the prescribed values
at zero.

The essential $H^1$ bound of $\phi$ extends to every $t$ by approaching
$t$ through times with that bound, taking a weak $H^1$ limit, and using
the unique weak $L^2$ limit. For an arbitrary sequence $t_j\to t$, every
subsequence of $\phi(t_j)$ now has a further subsequence converging weakly
in $H^1$ and strongly in $L^2$ by compactness. Its limit must be $\phi(t)$.
This proves both asserted continuities. The set of $L^2$ functions taking
values in $[-1,1]$ a.e.\ is closed, so the range bound extends to every
time. Strict interior values remain an almost-everywhere spacetime
property, as in \labelcref{eq:regularity}.

Weak continuity determines these representatives uniquely from their time
equivalence classes. To see progressive measurability, take the backward
time averages from \cref{lem:progressive} of the original $u$ in $\HH$
and $\phi$ in $H^1$. For every $t>0$ their scalar pairings converge to
those of the representatives by weak continuity, on a common event of
probability one. A countable Hilbert basis generates the norm Borel sets
of each space. Hence the representatives are progressive in the completed
filtration, with the deterministic initial values at $t=0$.

The pair $k(t)=\sqrt{\rho(t)}u(t)$ and $z_A(t)=A^{1/2}\grad\phi(t)$ is
weakly continuous in the product $L^2$ space: for the first field use
strong continuity of the density multiplier on each fixed test, and
project the test onto $\HH$ when pairing with $u$. Since $F$ is bounded
and continuous on $[-1,1]$, strong $L^2$ continuity of $\phi$ implies
$F(\phi(s))\to F(\phi(t))$ in $L^1$ as $s\to t$. Together with the
density bounds and $L^1$ continuity of $\rho$, this makes
$\int_{\cO}\rho(t)F(\phi(t))\dx$ continuous. The two quadratic terms
are weakly lower semicontinuous, so $\cE(t)$ is lower semicontinuous.
In \labelcref{eq:energyineq} the dissipation integral, the correction
integral and $M_E$ are continuous. Approaching any terminal time through
times where the inequality holds proves the from-zero inequality there.

In particular $\limsup_{t\downarrow0}\cE(t)\le\cE_0=\cE(0)$.
Lower semicontinuity gives equality in the limit, and continuity of
the bulk term yields convergence of $\|(k(t),z_A(t))\|_2$ to its value
at zero. Weak convergence and convergence of norms in a Hilbert space
give strong convergence of this pair. Ellipticity then gives
$\grad\phi(t)\to\grad\phi_0$ in $L^2$. Finally,
\[
 \|u(t)-u_0\|_2\le \rhomin^{-1/2}
 \left(\|k(t)-k(0)\|_2+
 \|(\sqrt{\rho(t)}-\sqrt{\rho_0})u_0\|_2\right)\longrightarrow0
\]
by continuity of the multiplier on $u_0$. This proves
\labelcref{eq:initialstrong}.
\end{proof}

\section{Controlled uniqueness at constant density}\label{sec:controlleduniqueness}
\label{app:constantdensity}

This appendix proves the controlled uniqueness used in the constant-density
case of the large-deviation theorem. The phase comparison uses the
negative norm below; the same notation is used in Appendix~\ref{sec:controlledregularity}.

For a zero-mean scalar $f\in L^2(\cO)$, let $\mathcal K f$ be the
zero-mean Neumann solution of $-\Delta\mathcal K f=f$. Write
\[
 \|f\|_{-1}=\|\grad\mathcal K f\|_2,\qquad
 |(f,g)|\le\|f\|_{-1}\|\grad g\|_2,\quad g\in H^1(\cO).
\]
The norm extends to the zero-mean subspace of $(H^1)'$. Fix a control
$a\in\mathscr U$ and put
\[
 h=\sum_{k=1}^N a_k b_k,\quad Q=\grad h,\quad c=\sigma a_0,
\]
with $c=0$ if $\sigma=0$.
In particular, $h\in L^2(0,T;W^{j,\infty})$ for every finite $j$,
$\diver h=0$ and $h=0$ near the boundary. \begin{theorem}[Two-dimensional controlled weak uniqueness]
\label{thm:homogeneousunique}
Assume $d=2$, $\rho_0=\rho_c$ constant with $\rhomin\le\rho_c\le\rhomax$,
and $\nu=\nu_c>0$, $m=m_c>0$ constant. Under the remaining hypotheses
of \cref{thm:main}, $\mathscr S(a)$ is a singleton for every
$a\in\mathscr U$.
\end{theorem}
\begin{proof}
Renormalization and conservation of density give $\rho=\rho_c$:
$\int(\rho(t)-\rho_c)^2\dx=0$. Consider two solutions with the same
control and data, and write $w=u_1-u_2$, $\psi=\phi_1-\phi_2$ and
$\eta=\mu_1-\mu_2$. The phase means agree, so $\int\psi\dx=0$.
Let $\mathcal A:\VV\to\VV'$ be the Dirichlet Stokes operator in
variational form, $(\mathcal A v,\zeta)=(\grad v,\grad\zeta)$, and set
\[
 v=\mathcal A^{-1}w,\qquad \|w\|_{-1,S}=\|\grad v\|_2.
\]
Stokes regularity and the two-dimensional interpolation inequality give
\begin{equation}\label{eq:uniqstokesinterp}
 \|\grad v\|_4\le C\|w\|_{-1,S}^{1/2}\|w\|_2^{1/2}.
\end{equation}
The finite-energy bounds and \cref{prop:phaseWp} (or its pathwise
chemical-relation argument) yield
\begin{equation}\label{eq:uniq2dcoeff}
 u_i\in L^4(0,T;L^4),\qquad
 \grad\phi_i\in L^2(0,T;L^\infty),\quad i=1,2.
\end{equation}
Thus the momentum differences have derivatives in $L^2_t\VV'$ and
$\partial_t\psi\in L^2_t(H^1)'$. Both inverse-operator tests below
are justified by the Hilbert-space chain rule.

The momentum difference tested by $v$ gives
\begin{align*}
 \tfrac{\rho_c}{2}\frac{\mathrm d}{\mathrm dt}\|w\|_{-1,S}^2
       +\tfrac{\nu_c}{2}\|w\|_2^2
 ={}&\rho_c(w\otimes u_1+u_2\otimes w,\grad v)\\
    &+(\stress(\phi_1)-\stress(\phi_2),\grad v)\\
    &+\rho_c(w,h\cdot\grad v+Q^\top v+c v).
\end{align*}
Here $(\mathbb D w,\mathbb D v)=\frac12(\grad w,\grad v)$.
By \labelcref{eq:uniqstokesinterp}, the convection term is bounded by
\[
 C(\|u_1\|_4+\|u_2\|_4)\|w\|_2^{3/2}\|w\|_{-1,S}^{1/2}
 \le\epsilon\|w\|_2^2+C_\epsilon\sum_i\|u_i\|_4^4\|w\|_{-1,S}^2.
\]
The stress difference has the bound
\begin{align*}
 |(\stress(\phi_1)-\stress(\phi_2),\grad v)|
 &\le C(\|\grad\phi_1\|_\infty+\|\grad\phi_2\|_\infty)
                  \|\grad\psi\|_2\|w\|_{-1,S}\\
 &\le\epsilon\|\grad\psi\|_2^2
             +C_\epsilon\sum_i\|\grad\phi_i\|_\infty^2\|w\|_{-1,S}^2.
\end{align*}
The control term is bounded by
$C|a|\|w\|_2\|w\|_{-1,S}$.

Testing the phase difference by $\mathcal K\psi$ gives
\begin{align*}
 \tfrac{\rho_c}{2}\frac{\mathrm d}{\mathrm dt}\|\psi\|_{-1}^2
       +m_c(\eta,\psi)
 &=\rho_c((u_1+h)\psi+\phi_2 w,\grad\mathcal K\psi),\\
 (\eta,\psi)&\ge(a_*/\rho_c)\|\grad\psi\|_2^2-\lambda_1\|\psi\|_2^2.
\end{align*}
The second inequality follows directly by testing the difference of the
chemical relations by $\psi$, using monotonicity of $\beta$. Also,
$\|\psi\|_2^2\le\|\psi\|_{-1}\|\grad\psi\|_2$ and
$\|\psi\|_4\le C\|\grad\psi\|_2$. Since $|\phi_2|\le1$,
\begin{align*}
 |((u_1+h)\psi+\phi_2 w,\grad\mathcal K\psi)|
 &\le C(\|u_1\|_4+|a|)\|\grad\psi\|_2\|\psi\|_{-1}
       +\|w\|_2\|\psi\|_{-1}\\
 &\le\epsilon(\|\grad\psi\|_2^2+\|w\|_2^2)
       +C_\epsilon(1+\|u_1\|_4^2+|a|^2)\|\psi\|_{-1}^2.
\end{align*}
Summing the estimates with sufficiently small $\epsilon$ yields
\begin{equation}\label{eq:uniq2dgronwall}
 \begin{aligned}
 \frac{\mathrm d}{\mathrm dt}\mathfrak Y_c
      +c_4(\|w\|_2^2+\|\grad\psi\|_2^2)&\le C H_c(t)\mathfrak Y_c,\\
 \mathfrak Y_c&=\|w\|_{-1,S}^2+\|\psi\|_{-1}^2,\\
 H_c(t)&=1+|a(t)|^2+\sum_{i=1}^2
             (\|u_i(t)\|_4^4+\|\grad\phi_i(t)\|_\infty^2).
 \end{aligned}
\end{equation}
By \labelcref{eq:uniq2dcoeff}, $H_c\in L^1(0,T)$. Since
$\mathfrak Y_c(0)=0$, Gronwall's inequality gives $w=\psi=0$ and
then $\eta=0$. Existence for every control was established in
\cref{sec:ldp}. This proves the singleton assertion.
\end{proof}

\section{Regularity and uniqueness with variable density}
\label{sec:controlledregularity}

This appendix proves the variable-density controlled uniqueness used
in \cref{thm:ldpupper}. We take $d=2$ and $m=m_c>0$.
The density remains independently
transported and bounded above and away from zero. In the isotropic
uncontrolled case, strong solutions were constructed in
\citep{GiorginiTemam2020}. Here we use the material derivative to obtain
regularity of the phase of every finite-energy controlled solution.
The estimates are uniform on bounded action sublevels, including for
initial phases that touch the pure states.

\subsection{Phase regularity}\subsubsection{The phase equation with a prescribed velocity}

Let $V\in L^2(0,T;\VV)$, and let $\rho$ be the renormalized solution of
$\partial_t\rho+\diver(\rho V)=0$ with initial value $\rho_0$. It preserves
the density bounds and belongs to $C_tL^p_x$ for every finite $p$.
We consider the scalar system
\begin{equation}\label{eq:prescribedphase}
 \begin{aligned}
 \partial_t(\rho\phi)+\diver(\rho V\phi)&=m_c\Delta\mu,\\
 -\diver(A\grad\phi)+\rho\beta(\phi)&=\rho(\mu+\lambda_1\phi),
 \end{aligned}
\end{equation}
with the boundary conditions in \labelcref{eq:boundary}.
The phase class used below consists of $\phi\in L^\infty_tH^1_x$,
$|\phi|<1$ a.e., $\mu\in L^2_tH^1_x$, $\beta(\phi)\in L^2(\QT)$,
and the conservative initial trace $\rho\phi(0)=\rho_0\phi_0$.
The equations are interpreted variationally. The phase mass is conserved.

\begin{lemma}[Uniqueness for a prescribed velocity]\label{lem:fixedphaseunique}
For fixed $V$ and $\rho$, there is at most one solution of
\labelcref{eq:prescribedphase} in the above class with a given initial phase.
\end{lemma}
\begin{proof}
Let $\psi=\phi_1-\phi_2$, $\eta=\mu_1-\mu_2$, $z=\rho\psi$.
The zero-mean variable $z$ satisfies
\[
 \partial_t z+\diver(zV)=m_c\Delta\eta,
 \qquad \int_{\cO}z\dx=0.
\]
The negative norm of \cref{sec:controlleduniqueness} and the weighted
Poincar\'e inequality give
\[
 \|\psi\|_2^2\le C\|z\|_{-1}\|\grad\psi\|_2,
 \qquad \|\psi\|_{H^1}\le C\|\grad\psi\|_2.
\]
Testing the first difference equation by $\mathcal Kz$ and the chemical
difference by $\psi$ yields
\begin{align*}
 \tfrac12\tfrac{\mathrm d}{\mathrm dt}\|z\|_{-1}^2+m_c(\eta,z)
 &=(z,V\cdot\grad\mathcal Kz),\\
 (\eta,z)&\ge a_*\|\grad\psi\|_2^2-\lambda_1\rhomax\|\psi\|_2^2.
\end{align*}
The chain rule holds since $z\in L^2_tL^2_x$ and
$\partial_t z\in L^2_t(H^1)'$ with zero spatial mean. Integration by
parts, using $\diver V=0$ and the homogeneous boundary conditions, gives
\begin{align*}
 |(z,V\cdot\grad\mathcal Kz)|
 &\le \|\grad V\|_2\|\grad\mathcal Kz\|_4^2\\
 &\le C\|\grad V\|_2\|z\|_{-1}\|z\|_2\\
 &\le \epsilon\|\grad\psi\|_2^2
       +C_\epsilon\|\grad V\|_2^2\|z\|_{-1}^2.
\end{align*}
The integration by parts is justified by $z\in L^\infty(\QT)$,
Neumann $W^{2,p}$ regularity and approximation of $V$ in $\VV$.
Thus
\[
 \frac{\mathrm d}{\mathrm dt}\|z\|_{-1}^2+c\|\grad\psi\|_2^2
 \le C(1+\|\grad V\|_2^2)\|z\|_{-1}^2.
\]
The initial trace and Gronwall's inequality give $z=0$, hence $\psi=0$
and $\eta=0$.
\end{proof}

\begin{lemma}[Elliptic separation in two dimensions]\label{lem:ellipticseparation}
Suppose the chemical relation in \labelcref{eq:prescribedphase} holds at
one time, with $\phi\in H^1$, $|\phi|<1$ a.e., and $\mu\in H^1$.
If $\|\mu\|_{H^1}+\|\phi\|_{H^1}\le L$, then
\begin{equation}\label{eq:ellipticsep}
 \|\phi\|_{L^\infty(\cO)}\le1-\kappa_L,
 \qquad \kappa_L>0.
\end{equation}
The constant depends only on $L$, the domain, density bounds, $A$ and
potential parameters, not on derivatives of the density.
\end{lemma}
\begin{proof}
Put $g=\mu+\lambda_1\phi$, $b=\beta(\phi)$ and
$H_\alpha(s)=\cosh(\alpha s)-1$ for any $\alpha>0$.
The function $H_\alpha'(T_M b)$ is an admissible $H^1$ test by truncation
of the logarithm. Its gradient term is nonnegative, and convexity gives
\begin{align*}
 \int_{\cO}\rho[H_\alpha(T_M b)-H_\alpha(g)]\dx
 &\le\int_{\cO}\rho H_\alpha'(T_M b)(T_M b-g)\dx\\
 &\le\int_{\cO}\rho H_\alpha'(T_M b)(b-g)\dx\le0.
\end{align*}
By monotone convergence and the two-dimensional Trudinger--Moser
inequality, for every fixed $\alpha>0$,
\begin{equation}\label{eq:betaexponential}
 \int_{\cO} e^{\alpha|\beta(\phi)|}\dx
 \le C\int_{\cO} e^{\alpha|g|}\dx\le C_{L,\alpha}.
\end{equation}
Also, the truncated power tests and conormal regularity in
\cref{prop:phaseWp} give $\|\phi\|_{W^{2,4}}\le C_L$.
Consequently, its continuous representative on $\overline{\cO}$ has a
Lipschitz extension with Lipschitz constant bounded by $C_L$.
Let $s=1-\max_{\overline{\cO}}\phi$. If $0<s<1/4$, then on the
intersection of $\cO$ with a ball of radius $c_Ls$ centered at a maximizer,
$1-\phi\le2s$. The measure of this intersection is at least $c_L's^2$.
For $\alpha\lambda_2/2>2$, \labelcref{eq:betaexponential} implies
\[
 C_{L,\alpha}\ge c_L' s^2 (c/s)^{\alpha\lambda_2/2}.
\]
This bounds $s$ away from zero. If $s=0$, the same estimate with the
radius $c_L\zeta$ and $\zeta\downarrow0$ is a contradiction. Applying the
argument to $-\phi$ proves \labelcref{eq:ellipticsep}.
\end{proof}

\subsubsection{Material derivative estimates and instantaneous separation}

\begin{theorem}[Positive-time phase regularity]\label{thm:controlledphasereg}
Let $d=2$, $m=m_c>0$, $V\in L^2(0,T;\VV)$, and assume the initial density
and phase conditions of \labelcref{eq:initial,eq:mean}.
The prescribed-velocity system \labelcref{eq:prescribedphase} has a
unique solution in the phase class above. Put $D_t=\partial_t+V\cdot\grad$.
It satisfies
\begin{equation}\label{eq:timeweightedphase}
 \esssup_{0<t<T} t\|\grad\mu(t)\|_2^2
      +\int_0^T t\|D_t\phi\|_{H^1}^2\dt\le C.
\end{equation}
For every $0<\tau<T$ and finite $p\ge2$,
\begin{equation}\label{eq:positivephasereg}
 \begin{gathered}
 \|\mu\|_{L^\infty(\tau,T;H^1)}+\|\mu\|_{L^2(\tau,T;H^2)}
       +\|\phi\|_{L^\infty(\tau,T;W^{2,p})}\\
       +\|\partial_t\phi\|_{L^2(\tau,T;H^1)}\le C_{\tau,p},
 \qquad
 \|\phi\|_{L^\infty((\tau,T)\times\cO)}\le1-\kappa_\tau,
 \quad\kappa_\tau>0.
 \end{gathered}
\end{equation}
The constants depend on the data, $T$, $\|V\|_{L^2_t\VV}$ and the
specified parameters, without a density derivative or a Lipschitz
bound for $V$. If the initial chemical potential $\mu_0$ defined by the
full chemical relation belongs to $H^1$, the unweighted estimate
$\esssup_t\|\grad\mu(t)\|_2^2+\int_0^T\|D_t\phi\|_{H^1}^2\dt\le C$
also holds, with dependence on $\|\mu_0\|_{H^1}$.
\end{theorem}
\begin{proof}
\emph{Construction for smooth prescribed velocities.}
First take $V$ smooth, solenoidal and compactly supported in space, and
assume $\mu_0\in H^1$. Let $\Theta_t$ be the volume-preserving flow of
$V$, with $\Theta_0=\Id$, and let $J_t=\grad\Theta_t$. In the material
coordinates write $\Phi=\phi\circ\Theta_t$, $M=\mu\circ\Theta_t$ and
\[
 C_t=J_t^{-1}AJ_t^{-\top},\qquad G_t=J_t^{-1}J_t^{-\top}.
\]
The density in these coordinates is $\rho_0$. Use nested finite spaces
$E_l\subset H^1(\cO)$ containing constants, with dense union. With the
regularization \labelcref{eq:betareg}, the Galerkin equations are
\begin{equation}\label{eq:materialphasegal}
 \begin{aligned}
 (\rho_0\dot\Phi_l,\zeta)&=-m_c(G_t\grad M_l,\grad\zeta),\\
 (\rho_0 M_l,\chi)&=(C_t\grad\Phi_l,\grad\chi)
                    +(\rho_0 F_\eps'(\Phi_l),\chi),
 \end{aligned}\qquad\zeta,\chi\in E_l.
\end{equation}
Choose $g_l\in E_l$ tending in $H^1$ to $g_0=\mu_0+\lambda_1\phi_0$.
Define $\Phi_l(0)$ by the discrete monotone elliptic equation
\[
 (A\grad\Phi_l(0),\grad\chi)+(\rho_0\beta_\eps(\Phi_l(0)),\chi)
   =(\rho_0g_l,\chi).
\]
This equation is strictly monotone and coercive; its solution is the
unique minimizer of the associated convex energy. Testing by $\Phi_l(0)$
bounds its $H^1$ norm and the integral of the convex primitive of
$\beta_\eps$, uniformly in $l,\eps$. Also
$M_l(0)=g_l-\lambda_1\Phi_l(0)$ is bounded in $H^1$.
For fixed $\eps$, strong monotonicity and density of $\bigcup_l E_l$
give strong $H^1$ convergence of these initial phases to the full
elliptic solution $\phi_{0,\eps}$. Subtracting the initial singular
chemical equation and using $\beta_\eps(\phi_0)\to\beta(\phi_0)$ in $L^2$
then gives $\phi_{0,\eps}\to\phi_0$ in $H^1$ as $\eps\downarrow0$.
The last convergence follows by domination by $|\beta(\phi_0)|$;
$\beta(\phi_0)\in L^2$ follows from the initial chemical relation and
the truncated power test. Thus the weighted means stay in a fixed
compact subinterval of $(-1,1)$ for small $\eps$ and large $l$.

The positive weighted mass matrix in \labelcref{eq:materialphasegal}
gives a finite system of ordinary differential equations. Set
\[
 E_l=1+\tfrac12(C_t\grad\Phi_l,\grad\Phi_l)
            +\int_{\cO}\rho_0 F_\eps(\Phi_l)\dx,
 \qquad y_l=(G_t\grad M_l,\grad M_l).
\]
Testing by $M_l,\dot\Phi_l$, respectively, and then differentiating the
chemical equation in time gives
\begin{equation}\label{eq:materialphasehighgal}
 \begin{aligned}
 E_l'+m_c y_l&=\tfrac12(\dot C_t\grad\Phi_l,\grad\Phi_l),\\
 \tfrac{m_c}{2}y_l'+(C_t\grad\dot\Phi_l,\grad\dot\Phi_l)
       +(\rho_0 F_\eps''(\Phi_l)\dot\Phi_l,\dot\Phi_l)
 &=\tfrac{m_c}{2}(\dot G_t\grad M_l,\grad M_l)
       -(\dot C_t\grad\Phi_l,\grad\dot\Phi_l).
 \end{aligned}
\end{equation}
Indeed the second equality uses the first equation tested by $\dot M_l$
and the differentiated second equation tested by $\dot\Phi_l$.
Since $\int\rho_0\dot\Phi_l=0$ and
$\|\sqrt{\rho_0}\dot\Phi_l\|_2^2=-m_c(G_t\grad M_l,\grad\dot\Phi_l)$,
$F_\eps''\ge-\lambda_1$ yields
\[
 E_l'+m_c y_l\le C_V E_l,\qquad
 y_l'+c_V\|\dot\Phi_l\|_{H^1}^2\le C_V(E_l+y_l).
\]
Here the constants may depend on the smooth flow, but are independent
of $l$ and $\eps$. This proves global Galerkin solvability and bounds
$E_l,y_l$ in $L^\infty_t$ and $\dot\Phi_l$ in $L^2_tH^1_x$.

At fixed $\eps$, the mean of $M_l$ is bounded by testing the chemical
relation by $1$ and using the global Lipschitz bound on $F_\eps'$.
Compactness of $\Phi_l$ in $C_tL^2_x$, weak compactness of its time
derivative and of $M_l$, and density of the test spaces give the full
regularized scalar equations. Only at this stage use the nonlinear
tests of \cref{prop:mu,prop:phaseWp}. They give uniform bounds in
$L^\infty_tH^1_x$ for $\mu_\eps$ and in $L^\infty_t W^{2,p}_x$ for
$\phi_\eps$ in physical coordinates, for each finite $p$.
The strong $C_tL^2_x$ convergence, the uniform $H^2$ bound and
interpolation give strong $C_tH^1_x$ convergence along a subsequence.
The graph argument of \cref{lem:graph} identifies $\beta(\phi)$; the
initial trace is preserved. The material derivative remains in
$L^2_tH^1_x$ by weak compactness. At this point
\cref{lem:ellipticseparation} gives separation on the entire time
interval for this fixed smooth velocity and compatible initial phase.

\emph{Estimates independent of the smooth flow.}
For the singular solution just constructed, let
\[
 E_\phi=1+\int_{\cO}[e_A(\phi)+\rho F(\phi)]\dx,
 \qquad y=\|\grad\mu\|_2^2,\qquad f=D_t\phi,
 \qquad k(t)=\|\grad V(t)\|_2.
\]
The mean argument in \cref{prop:mu}, using $|\phi|\le1$ and dropping
the nonpositive gradient term in \labelcref{eq:mutest}, gives
\begin{equation}\label{eq:meanphaseuniform}
 \|\mu\|_{H^1}\le C(1+\sqrt y),\qquad
 \|\phi\|_{W^{2,p}}+\|\beta(\phi)\|_p\le C_p(1+\sqrt y).
\end{equation}
The constants are uniform when the weighted phase mean stays in a
fixed interior interval. In material variables the energy derivative
uses $\dot\Phi\in L^2_tH^1_x$ and the separated potential, so it is an
identity. In physical variables it reads
\[
 E_\phi'+m_c y=-(\stress(\phi),\grad V).
\]
The two-dimensional interpolation inequality and
\labelcref{eq:meanphaseuniform} yield
\begin{align*}
 |(\stress(\phi),\grad V)|
 &\le Ck\|\grad\phi\|_2\|\phi\|_{H^2}
 \le Ck\sqrt{E_\phi}(1+\sqrt y)\\
 &\le \tfrac{m_c}{2}y+C(1+k^2)E_\phi.
\end{align*}
Hence
\begin{equation}\label{eq:scalarenergybound}
 \sup_t E_\phi(t)+\int_0^T y\dt\le C,
\end{equation}
with dependence on the initial phase energy and $\int_0^T k^2\dt$.

The second identity of \labelcref{eq:materialphasehighgal} also holds
for the full singular scalar solution. To justify its derivative,
use the Hilbert triple $H^1\subset L^2(\rho_0\dx)\subset (H^1)'$
with the weighted pivot. Separation and the differentiated chemical
identity give $\dot M\in L^2_t(H^1)'$ in this triple. The operator $L_t$
with form $(G_t\grad v,\grad\zeta)$ satisfies
$L_tM=-\dot\Phi/m_c\in L^2_tH^1_x$. For a time increment $s$,
\begin{align*}
 &(G_{t+s}\grad M(t+s),\grad M(t+s))-(G_t\grad M(t),\grad M(t))\\
 &\quad=\langle M(t+s)-M(t),L_{t+s}M(t+s)+L_tM(t)\rangle_{\rho_0}\nonumber\\
 &\qquad+((G_{t+s}-G_t)\grad M(t+s),\grad M(t)).
\end{align*}
After division by $s$ and integration against compactly supported time
tests, translation continuity gives the form chain rule. The
chemical identity can then be tested by $\dot\Phi$. This yields the
second equality of \labelcref{eq:materialphasehighgal} in the limit,
with $\eps$ removed and no Galerkin projections.

The identities $\dot J_t=(\grad V\circ\Theta_t)J_t$ and
$\grad_x\phi\circ\Theta_t=J_t^{-\top}\grad\Phi$ convert the two metric
terms to physical variables. In particular,
\begin{align*}
 \tfrac{m_c}{2}y'+a_*\|\grad f\|_2^2
 &\le C\|f\|_2^2+Ck\|\grad\mu\|_4^2
                   +Ck\|\grad\phi\|_\infty\|\grad f\|_2.
\end{align*}
Since $\rho f=m_c\Delta\mu$ and $\int\rho f=0$,
\begin{align*}
 \|f\|_2^2&\le C\sqrt y\|\grad f\|_2,
 &\|f\|_{H^1}&\le C\|\grad f\|_2,\\
 \|\grad\mu\|_4^2&\le C\sqrt y(\|f\|_2+\sqrt y),
 &\|\grad\phi\|_\infty&\le C(1+\sqrt y).
\end{align*}
The third inequality uses the Neumann estimate for $\Delta\mu$;
the fourth is \labelcref{eq:meanphaseuniform} with $p>2$.
Young's inequality gives the required differential estimate
\begin{equation}\label{eq:materialphasekey}
 y'+c\|D_t\phi\|_{H^1}^2\le C(1+k^2)(1+y).
\end{equation}
Multiplying by $t$ and using \labelcref{eq:scalarenergybound} gives
\[
 (t y)'+ct\|D_t\phi\|_{H^1}^2\le y+C(1+k^2)(t+t y).
\]
For the compatible approximations $y$ is bounded near zero, so
$t y\to0$ there. Gronwall proves \labelcref{eq:timeweightedphase}
with constants independent of the smooth flow and of the initial
chemical-potential norm. If this initial norm is bounded, the
unweighted Gronwall estimate follows from \labelcref{eq:materialphasekey}.
In this case $y$ has initial trace $\|\grad\mu_0\|_2^2$: weak convergence
of $\mu$ in $H^1$ at zero follows from the chemical relation and strong
$H^1$ continuity of the phase, while the integrated Galerkin bound
in \labelcref{eq:materialphasehighgal}, with convergent initial norms,
gives the reverse upper bound for the limit superior of $y$.

\emph{Approximation of general data and velocities.}
Let $V_n$ be smooth solenoidal velocities compactly supported in space
with $V_n\to V$ in $L^2_t\VV$. Use the original density $\rho_0$ in
each flow. The initial phase can be approximated by compatible phases
as follows. Write $B_*(s)=\int_0^s\beta(r)\dd r$ on $[-1,1]$, extended
by $+\infty$ outside. Let $\phi_{0,n}$ minimize
\begin{equation}\label{eq:initialresolver}
 \int_{\cO}\left[e_A(z)+\rho_0 B_*(z)
                   +\tfrac n2\rho_0|z-\phi_0|^2\right]\dx.
\end{equation}
Existence and the chemical identity
\[
 -\diver(A\grad\phi_{0,n})+\rho_0\beta(\phi_{0,n})
   =\rho_0 n(\phi_0-\phi_{0,n})
\]
follow by first using the convex primitives of $\beta_\eps$ in the
minimization. For fixed $n$ the minimizers are bounded in $H^1$,
and the truncated power test bounds $\beta_\eps$ in $L^2$ uniformly
in $\eps$. The graph lemma and weak lower semicontinuity identify the
unique minimizer and its variational equation. Comparing
\labelcref{eq:initialresolver} with $z=\phi_0$ gives
$\phi_{0,n}\to\phi_0$ in $L^2$. Lower semicontinuity and continuity of
$B_*$ on $[-1,1]$ give convergence of the gradient energy, hence strong
$H^1$ convergence. In particular the weighted means are uniformly
interior for large $n$. The compatible chemical potential is
$\mu_{0,n}=n(\phi_0-\phi_{0,n})-\lambda_1\phi_{0,n}\in H^1$.
For compatible original data one can instead keep $\phi_0$ fixed.

Let $(\rho_n,\phi_n,\mu_n)$ be the solutions for these smooth
velocities and data. By \labelcref{eq:scalarenergybound,eq:timeweightedphase}
and \labelcref{eq:meanphaseuniform},
\begin{align*}
 \phi_n&\text{ is bounded in }L^\infty_tH^1_x,\quad
 \mu_n,\beta(\phi_n)\text{ in }L^2_tH^1_x\times L^2_tL^2_x,\\
 \phi_n&\text{ is bounded in }L^\infty(\tau,T;W^{2,p}),\quad
 D_t^{(n)}\phi_n\text{ in }L^2(\tau,T;H^1),
\end{align*}
where the first line means separate bounds for $\mu_n$ and
$\beta(\phi_n)$. On every positive-time interval,
\[
 \|V_n\cdot\grad\phi_n\|_{H^1}
 \le C\|V_n\|_{H^1}\|\phi_n\|_{W^{2,4}}.
\]
Consequently $\partial_t\phi_n$ is bounded in $L^2(\tau,T;H^1)$.
Compactness in $C([\tau,T];H^1)$ and a diagonal subsequence give
strong convergence there, and the uniform energy bound gives strong
$L^2(0,T;H^1)$ convergence by letting $\tau\downarrow0$.
The density equations give uniform weak time compactness and identify
the limit as the renormalized solution for $V$; conservation of the
$L^2$ norm then gives $\rho_n\to\rho$ in $C_tL^p_x$ for all finite $p$,
as in the density argument of \cref{lem:ldpcompact}.
The phase-mass fluxes and $\grad\mu_n$ are bounded in $L^2_tL^2_x$;
thus $\rho_n\phi_n$ has equicontinuous negative-norm time traces and
the limiting initial phase mass is $\rho_0\phi_0$. The strong density
and phase convergence and the weak bounds on $\mu_n$ identify the
scalar equations. On every positive-time interval the uniform
separation of \cref{lem:ellipticseparation} identifies the logarithm;
these intervals exhaust $(0,T)$. Lower semicontinuity gives
\labelcref{eq:timeweightedphase}. The physical phase equation gives the
Neumann $H^2$ estimate for $\mu$ on $(\tau,T)$, while
\labelcref{eq:meanphaseuniform} and \cref{lem:ellipticseparation} give
\labelcref{eq:positivephasereg}. The uniqueness assertion is
\cref{lem:fixedphaseunique}. All constants in the final estimates
use only $\|V\|_{L^2_t\VV}$, the data and the parameters indicated.
\end{proof}

\begin{corollary}[Uniform regularity on action sublevels]
\label{cor:controlledseparation}
Assume the hypotheses of \cref{thm:main}, $d=2$ and $m=m_c>0$.
For every $M_*>0$, $0<\tau<T$ and finite $p\ge2$, the conclusions of
\cref{thm:controlledphasereg} hold uniformly for
$X\in\mathscr S(a)$ with $J(a)\le M_*$. In particular all such phases
are separated from $\pm1$ on $(\tau,T)\times\cO$ by a common positive
constant, and $\diver\stress(\phi)$ is uniformly bounded in
$L^\infty(\tau,T;L^p)$.
\end{corollary}
\begin{proof}
The controlled energy inequality and $|\cN(X)|\le C\cE(X)$ give
\[
 \esssup_{t\le T}\cE(t)+\int_0^T\cD\dt\le C_{M_*,T},\qquad
 \int_0^T\|\grad(u+h)\|_2^2\dt\le C_{M_*,T}.
\]
Here $h=\sum_k a_k b_k$. Apply \cref{thm:controlledphasereg} with
$V=u+h$. The phase of the coupled weak solution equals the unique
prescribed-velocity solution by \cref{lem:fixedphaseunique}. Finally,
\labelcref{eq:stressid} and the uniform $W^{2,p}$ and $W^{1,\infty}$
bounds control the stress divergence.
\end{proof}

\subsection{Velocity regularization and material stability}
\label{sec:materialstability}

In this subsection $d=2$, $m=m_c>0$ and $\nu=\nu_c>0$. We establish velocity regularity in the full controlled finite-energy
class. We then compare the phase equations in
material coordinates, where both densities are equal to their common
initial density. The use of material coordinates for rough densities
is also central to the inhomogeneous Navier--Stokes theory
\citep{Danchin2024rough} and the Landau-potential CHNS analysis
\citep{JiangWuXu2025}.

\subsubsection{A linear momentum equation with prescribed transport}

Put $\alpha=\nu_c/2$ and let $\mathcal A_S$ be the positive Dirichlet
Stokes operator on $\HH$. On an interval $[s,b]\subset[0,T]$, suppose
$V=v+h$, where $v\in L^\infty_t\HH\cap L^2_t\VV$ and
$h\in L^2_tW^{1,\infty}$ is solenoidal with zero trace. Let $\rho$
be a bounded positive renormalized density transported by $V$,
$L\in L^2_tL^\infty_x(\cO;\R^{2\times2})$, and $f\in L^2_tL^2_x$.
Consider
\begin{equation}\label{eq:lineartransportmomentum}
 \partial_t(\rho w)+\diver(\rho w\otimes V)
      -\alpha\Delta w+\grad p=\rho Lw+f,
 \qquad \diver w=0,\quad w|_{\partial\cO}=0.
\end{equation}
The initial momentum is prescribed on solenoidal tests.

\begin{lemma}[Linear regularity and uniqueness]\label{lem:lineartransportmomentum}
For $w(s)=w_s\in\VV$, \cref{eq:lineartransportmomentum} has a unique
solution in the finite-energy velocity class. It belongs to
\[
 H^1(s,b;\HH)\cap L^2(s,b;D(\mathcal A_S))\cap C([s,b];\VV).
\]
Writing $E_w=\|\grad w\|_2^2$, it satisfies
\begin{equation}\label{eq:linearhighvelocity}
 E_w'+c_0(\|\partial_t w\|_2^2+\|\mathcal A_Sw\|_2^2)
 \le C H_V E_w+C\|f\|_2^2,
 \quad H_V=1+\|v\|_4^4+\|h\|_\infty^2+\|L\|_\infty^2.
\end{equation}
The constants depend only on the domain, $\alpha$ and the density bounds.
\end{lemma}
\begin{proof}
Use the first $l$ Stokes eigenfunctions and denote the orthogonal
projection onto their span by $P_l$. Solve
\[
 P_l(\rho\partial_t w_l)+\alpha\mathcal A_Sw_l
 =P_l[f+\rho Lw_l-\rho(V\cdot\grad)w_l],\qquad
 w_l(s)=P_lw_s.
\]
The mass matrix is uniformly positive and continuous, since the
renormalized density belongs to $C_tL^p_x$ for finite $p$. The remaining
coefficients are integrable in time. Thus the finite-dimensional linear
system has an absolutely continuous solution. The density equation gives
\[
 (\rho\partial_t w_l,w_l)+(\rho V\cdot\grad w_l,w_l)
 =\tfrac12\tfrac{\mathrm d}{\mathrm dt}\int_{\cO}\rho|w_l|^2\dx.
\]
Testing by $\partial_t w_l$ and estimating the projected Stokes equation,
\begin{align*}
 \tfrac\alpha2 E_{w_l}'+\tfrac{\rhomin}2\|\partial_t w_l\|_2^2
 &\le C(\|V\cdot\grad w_l\|_2^2+\|Lw_l\|_2^2+\|f\|_2^2),\\
 \|\mathcal A_Sw_l\|_2^2
 &\le C(\|\partial_t w_l\|_2^2+\|V\cdot\grad w_l\|_2^2
                       +\|Lw_l\|_2^2+\|f\|_2^2),\\
 \|v\cdot\grad w_l\|_2^2
 &\le C\|v\|_4^2\|\grad w_l\|_2\|\mathcal A_Sw_l\|_2\\
 &\le\eps\|\mathcal A_Sw_l\|_2^2+C_\eps\|v\|_4^4 E_{w_l}.
\end{align*}
Adding a small multiple of the second estimate to the first and using
Poincar\'e's inequality gives \cref{eq:linearhighvelocity} at level $l$.
Since $H_V\in L^1$, Gronwall's inequality yields bounds in the three
spaces in the statement (with $L^\infty_t\VV$ in place of $C_t\VV$).
Compactness gives strong $C_t\HH$ and $L^2_t\VV$ convergence of a
subsequence. The product rule with the density equation converts the
Galerkin equation to conservative form; all products in that form
converge against smooth tests. Equivalently, the limit solves the
material equation on solenoidal tests. The equivalence follows by
approximating the strong velocity in $H^1_t\HH\cap L^2_tD(\mathcal A_S)$,
using $\rho\in L^\infty$ and $V=v+h$. The standard Hilbert-triple trace
for $D(\mathcal A_S)\subset\VV\subset\HH$ gives $C_t\VV$.
The material equation can now be tested by $\partial_t w$ in $\HH$;
the two estimates above prove \cref{eq:linearhighvelocity} for the limit.
The pressure gradient is recovered by the Helmholtz decomposition.

For uniqueness, let $z$ be the difference of two finite-energy solutions
with zero initial projected momentum. In two dimensions
$z\otimes v\in L^2_tL^2_x$ by interpolation, and
$z\otimes h,Lz\in L^2_tL^2_x$. In particular
$\partial_tP(\rho z)\in L^2_t\VV'$ and the weak identity extends to
solenoidal tests in $H^1_t\HH\cap L^2_tD(\mathcal A_S)$ with zero
terminal trace, by Stokes projection and time approximation. For
arbitrary $g\in L^2_tL^2_x$, solve the backward adjoint equation
\begin{equation*}
 -\rho\partial_t\chi-\rho(V\cdot\grad)\chi-\alpha\Delta\chi
       +\grad p_\chi-\rho L^\top\chi=g,
 \qquad \diver\chi=0,\quad \chi(b)=0,\quad \chi|_{\partial\cO}=0.
\end{equation*}
Existence in the strong class follows from the preceding construction
by time reversal, replacing $V$ by $-V$ and $L$ by $L^\top$ in reversed
time. The reversed density satisfies the corresponding transport
identity. Using $\chi$ in the weak equation of $z$ yields
\begin{align*}
 0&=\int_s^b\big[-(\rho z,\partial_t\chi)
    -(\rho z,V\cdot\grad\chi)+\alpha(\grad z,\grad\chi)
    -(\rho Lz,\chi)\big]\dt\\
  &=\int_s^b(z,g)\dt.
\end{align*}
Here the pressure term vanishes since $z$ is solenoidal with zero trace.
As $g$ is arbitrary, $z=0$. This argument does not require a kinetic
energy equality for the original weak solution.
\end{proof}

\subsubsection{Time-weighted velocity regularity of every controlled solution}

\begin{theorem}[Velocity and material acceleration]\label{thm:weightedvelocity}
Assume the hypotheses of \cref{cor:controlledseparation} with constant
viscosity $\nu_c$. For every $X=(\rho,u,\phi)\in\mathscr S(a)$ with
$J(a)\le M_*$, put $V=u+h$, $Q=\grad h$, $c=\sigma a_0$ (zero if
$\sigma=0$), and $G=\partial_tu+V\cdot\grad u-Qu-cu$. Then
\begin{equation}\label{eq:weightedvelocity}
 \begin{aligned}
 &\esssup_{0<t<T}t\|\grad u(t)\|_2^2\\
 &\quad+\int_0^T t\big(\|\partial_tu\|_2^2+\|u\|_{H^2}^2
                       +\|G\|_2^2+\|\grad\pi\|_2^2\big)\dt
 \le C_{M_*,T}.
 \end{aligned}
\end{equation}
In particular $u\in C([\tau,T];\VV)\cap H^1(\tau,T;\HH)
\cap L^2(\tau,T;H^2)$ for every $\tau>0$. If $u_0\in\VV$ and
$\mu_0\in H^1$ satisfies the initial chemical relation, the estimate
holds without the factor $t$, and the velocity has the same regularity
on $[0,T]$. No derivative of the density or of the control is required.
\end{theorem}
\begin{proof}
Set $f_A=-\diver\stress(\phi)$ and $y=\|\grad\mu\|_2^2$.
By \cref{eq:meanphaseuniform,eq:stressid}, for almost every time,
\begin{align*}
 \|f_A\|_2&\le C\|\phi\|_{W^{2,4}}^2\le C(1+y),\\
 \int_0^T t\|f_A\|_2^2\dt
 &\le C\big(\esssup_{0<t<T}t(1+y)\big)\int_0^T(1+y)\dt
 \le C_{M_*,T}.
\end{align*}
Here \cref{eq:meanphaseuniform} applies to the weak phase by the
chemical equation, and the last estimate follows from
\cref{thm:controlledphasereg} and the controlled energy bound.
On each positive-time interval $f_A\in L^2_tL^2_x$.
The weak momentum equation is \cref{eq:lineartransportmomentum} with
$v=u$, $L=Q+c\Id$, and $f=f_A$. Choose $s>0$ where $u(s)\in\VV$ and
$P(\rho(s)u(s))$ is the projected weak momentum trace. Such times have
full measure, since the conservative momentum has an absolutely
continuous $\VV'$ representative on positive-time intervals. Apply
\cref{lem:lineartransportmomentum} with the prescribed $v=u$ and density
$\rho$, starting from $u(s)$. Its solution coincides with the given
weak velocity by the linear uniqueness assertion. Thus, for a.e. $t>s$,
\begin{equation}\label{eq:weakvelocitydiff}
 E_u'+c_0(\|\partial_tu\|_2^2+\|\mathcal A_Su\|_2^2)
 \le C(1+\|u\|_4^4+|a|^2) E_u+C\|f_A\|_2^2,
 \qquad E_u=\|\grad u\|_2^2.
\end{equation}
The controlled energy inequality and two-dimensional interpolation give
\[
 \int_0^T(E_u+1+\|u\|_4^4+|a|^2)\dt\le C_{M_*,T}.
\]
Take admissible $s_j\downarrow0$ such that $s_jE_u(s_j)\to0$; this
follows from $E_u\in L^1(0,T)$. Multiplication of
\cref{eq:weakvelocitydiff} by $t$ gives
\[
 (tE_u)'+c_0t(\|\partial_tu\|_2^2+\|\mathcal A_Su\|_2^2)
 \le E_u+C(1+\|u\|_4^4+|a|^2)tE_u+Ct\|f_A\|_2^2.
\]
Gronwall from $s_j$ and $j\to\infty$ yield the first three bounds in
\cref{eq:weightedvelocity}. The convection estimate in the proof of
\cref{lem:lineartransportmomentum} gives
\begin{align*}
 \int_0^T t\|V\cdot\grad u\|_2^2\dt
 &\le C\int_0^T t\|\mathcal A_Su\|_2^2\dt
  +C\big(\esssup_t t E_u\big)\int_0^T(\|u\|_4^4+|a|^2)\dt,\\
 \int_0^T t\|Qu+cu\|_2^2\dt&\le C_T\|u\|_{L^\infty_t\HH}^2
                                           \|a\|_{\mathscr U}^2.
\end{align*}
Therefore $\sqrt t\,G\in L^2_tL^2_x$. The material equation
$\rho G-\alpha\Delta u+\grad\pi=f_A$ gives the pressure estimate.
The local $C_t\VV$ trace follows from the linear lemma. For compatible
initial data \cref{thm:controlledphasereg} gives $y\in L^\infty_t$, hence
$f_A\in L^2_tL^2_x$. Apply the linear lemma from $s=0$ with $w_s=u_0$
and use the prescribed initial momentum. Gronwall in
\cref{eq:weakvelocitydiff} gives the unweighted result.
\end{proof}

\subsubsection{Phase stability in material coordinates}

Consider two controlled solutions with the same control on an interval
$[s,b]$, with the same density at $s$ and the same weighted phase mass.
Write $V_i=u_i+h$. For this comparison assume
$V_i\in L^1(s,b;W^{1,\infty})$ in addition to the energy bounds.
Let $\Theta_i$ be their volume-preserving flows starting from the identity
at $s$, $J_i=\grad\Theta_i$, $B_i=J_i^{-1}$, and define
\[
 \widehat V_i=V_i\circ\Theta_i,\quad \Phi_i=\phi_i\circ\Theta_i,
 \quad M_i=\mu_i\circ\Theta_i,\quad
 C_i=B_i A B_i^\top,\quad H_i=B_i B_i^\top.
\]
The densities in both coordinates equal $\rho_s=\rho_1(s)=\rho_2(s)$.
Write $\tau=t-s$. We first record estimates that also apply when
$s=0$ and the initial phase has only finite energy. By
\cref{thm:controlledphasereg} and \labelcref{eq:meanphaseuniform},
with $y_i=\|\grad\mu_i\|_2^2$ and $D_t^{(i)}=\partial_t+V_i\cdot\grad$,
\begin{equation}\label{eq:finitephasewindows}
 \begin{aligned}
 \esssup_{s+r<t<s+2r} y_i(t)&\le C/r,\\
 \int_{s+r}^{s+2r}\|D_t^{(i)}\phi_i\|_{H^1}^2\dt&\le C/r,\\
 \|\phi_i(t)\|_{W^{2,4}}&\le C\tau^{-1/2},\qquad
 \|\grad\phi_i(t)\|_\infty\le C\tau^{-1/3},\qquad 0<\tau\le1.
 \end{aligned}
\end{equation}
Here $0<r\le1/2$ and the intervals lie in $[s,b]$. The last bound
uses the energy bound on $\|\grad\phi_i\|_2$ and
\[
 \|\grad\phi_i\|_\infty\le C\|\grad\phi_i\|_2^{1/3}
         \|\phi_i\|_{W^{2,4}}^{2/3}+C\|\grad\phi_i\|_2.
\]
These are physical-coordinate estimates; composition with the flows
preserves them for the first derivatives of $\Phi_i,M_i$ up to the
bi-Lipschitz constants. No second derivative of the material maps
is needed.

\begin{proposition}[Material phase stability]\label{prop:lagphase}
Let $\psi=\Phi_1-\Phi_2$, $z=\rho_s\psi$, and let $\zeta$ be the zero-mean
Neumann solution of $-\diver(H_1\grad\zeta)=z$. Set
$Y_L=(z,\zeta)$ and
$D_L=\|J_1-J_2\|_2$. Under the above assumptions,
\begin{equation}\label{eq:lagphasestability}
 Y_L'+c_0\|\psi\|_{H^1}^2
 \le C(1+\|\partial_t H_1\|_\infty)Y_L+C \mathfrak b(t) D_L^2,
 \qquad \mathfrak b=1+\|\grad\Phi_2\|_\infty^2+\|\grad M_2\|_4^2.
\end{equation}
The inequality holds locally in $(s,b]$. The constants depend on the
density bounds, coefficients, domain and bi-Lipschitz bounds of the
flows. For finite-energy data, the relevant initial-time bound is
\begin{equation}\label{eq:weightedmaterialb}
 \int_{s+r}^{s+2r}\mathfrak b(t)\dt\le Cr^{-1/4},\qquad
 \int_s^{s+\ell}\tau^{1/3}\mathfrak b(t)\dt\le C\ell^{1/12}.
\end{equation}
for $0<2r\le\min(1,b-s)$ and $0<\ell\le\min(1,b-s)$.
Moreover,
\begin{equation}\label{eq:lagJdiff}
 D_L(t)^2\le(t-s)\int_s^t\|\grad(\widehat V_1-\widehat V_2)\|_2^2\,\mathrm d\tau.
\end{equation}
In particular, with identical initial phases at $s$ and $0<\ell\le\min(1,b-s)$,
\begin{equation}\label{eq:lagphasesmall}
 \begin{aligned}
 &\sup_{s<t\le s+\ell}\tau^{-2/3}Y_L(t)
     +\int_s^{s+\ell}\tau^{-2/3}\|\psi\|_{H^1}^2\dt\\
 &\qquad\le C\ell^{1/12}
        \int_s^{s+\ell}\|\grad(\widehat V_1-\widehat V_2)\|_2^2\dt.
 \end{aligned}
\end{equation}
The constant depends on the phase energy, the time-weighted bounds and
$\|\partial_tH_1\|_{L^1(s,s+\ell;L^\infty)}$.
\end{proposition}
\begin{proof}
The change of variables in the scalar weak equations gives
\begin{align*}
 \rho_s\partial_t\Phi_i&=m_c\diver(H_i\grad M_i),\\
 \rho_s M_i&=-\diver(C_i\grad\Phi_i)+\rho_s F'(\Phi_i).
\end{align*}
The conormal conditions are included in these variational equations.
The flow transformation is justified by the integrable spatial Lipschitz
bounds and approximation of the transported tests in the weak equations.
In particular $z\in H^1_t(H^1)'$, $\int z=0$, and the metrics have
time derivatives in $L^1_tL^\infty_x$. With $\eta=M_1-M_2$,
\begin{align*}
 z_t&=m_c\diver(H_1\grad\eta+(H_1-H_2)\grad M_2),\\
 \rho_s\eta&=-\diver(C_1\grad\psi+(C_1-C_2)\grad\Phi_2)
              +\rho_s(F'(\Phi_1)-F'(\Phi_2)).
\end{align*}
Uniform ellipticity and the zero weighted mean of $\psi$ imply
\[
 \|\psi\|_{H^1}\le C\|\grad\psi\|_2,\qquad
 \rhomin\|\psi\|_2^2\le(z,\psi)
             \le C\sqrt{Y_L}\|\grad\psi\|_2.
\]
The inverse Neumann form is absolutely continuous in time as an
operator from the zero-mean subspace of $(H^1)'$ to $H^1/\R$:
if $\mathcal L_t$ denotes its form operator, then
$(\mathcal L_t^{-1})'=-\mathcal L_t^{-1}\mathcal L_t'\mathcal L_t^{-1}$.
This identity follows by subtracting inverses at two times, using
uniform coercivity. Hence testing by $\zeta$ yields
\begin{equation*}
 \tfrac12Y_L'+m_c(\eta,z)
 =-m_c((H_1-H_2)\grad M_2,\grad\zeta)
   -\tfrac12(\partial_t H_1\grad\zeta,\grad\zeta).
\end{equation*}
The chemical difference tested by $\psi$ and $F''\ge-\lambda_1$ give
\begin{align*}
 (\eta,z)&\ge c\|\grad\psi\|_2^2-C\|\psi\|_2^2
                -C D_L\|\grad\Phi_2\|_\infty\|\grad\psi\|_2\\
 &\ge c'\|\psi\|_{H^1}^2-CY_L-C D_L^2\|\grad\Phi_2\|_\infty^2.
\end{align*}
We used $\|C_1-C_2\|_2+\|H_1-H_2\|_2\le C D_L$, which follows from
the identity for the difference of matrix inverses.
To estimate the flux term, set $\widetilde\zeta=\zeta\circ\Theta_1^{-1}$.
It solves the usual Neumann Poisson equation
$-\Delta\widetilde\zeta=z\circ\Theta_1^{-1}$ in physical coordinates,
with zero mean. Neumann $H^2$ regularity and two-dimensional
interpolation therefore give, without differentiating the metric,
\[
 \|\grad\zeta\|_4\le C\|\grad\widetilde\zeta\|_4
      \le C Y_L^{1/4}\|z\|_2^{1/2}
      \le C Y_L^{1/4}\|\psi\|_{H^1}^{1/2}.
\]
Consequently
\begin{align*}
 |((H_1-H_2)\grad M_2,\grad\zeta)|
 &\le C D_L\|\grad M_2\|_4Y_L^{1/4}\|\psi\|_{H^1}^{1/2}\\
 &\le\eps\|\psi\|_{H^1}^2+CY_L+C_\eps D_L^2\|\grad M_2\|_4^2.
\end{align*}
This proves \cref{eq:lagphasestability}. Since
$J_i'=\grad\widehat V_i$, integration and Cauchy--Schwarz give
\cref{eq:lagJdiff}.

To bound $\mathfrak b$, use $f_2=D_t^{(2)}\phi_2$ and
$\rho_2 f_2=m_c\Delta\mu_2$. The weighted mean of $f_2$ is zero.
The Neumann estimate and testing the phase equation by $f_2$ give
\begin{align*}
 \|\grad\mu_2\|_4^2&\le C\sqrt{y_2}(\|f_2\|_2+\sqrt{y_2}),\\
 \|f_2\|_2^2&\le C\sqrt{y_2}\|\grad f_2\|_2,\\
 \|\grad\mu_2\|_4^2&\le C(y_2^{3/4}\|\grad f_2\|_2^{1/2}+y_2).
\end{align*}
These tests are valid at almost every positive time by
\cref{thm:controlledphasereg}. On $I=[s+r,s+2r]$, \labelcref{eq:finitephasewindows}
and H\"older's inequality imply
\[
 \int_I\|\grad M_2\|_4^2\dt
 \le C\left(r^{-3/4}r^{3/4}
       \left(\int_I\|\grad f_2\|_2^2\dt\right)^{1/4}+1\right)
 \le Cr^{-1/4}.
\]
Also $\int_I\|\grad\Phi_2\|_\infty^2\dt\le Cr^{1/3}$.
Summing over the dyadic subintervals of $(s,s+\ell]$ proves
\cref{eq:weightedmaterialb}; the same sum gives
$\int_s^{s+\ell}\tau\mathfrak b(t)\dt\le C\ell^{3/4}$.

Set $K_\ell=\int_s^{s+\ell}\|\grad(\widehat V_1-\widehat V_2)\|_2^2\dt$.
The phase traces and the continuity of the volume-preserving flows
imply $z\in C_tL^2_x$, hence $Y_L(s)=0$ for equal initial phases.
The inverse form is continuous into the operators from $(H^1)'$ to
$H^1/\R$, so $Y_L$ is continuous at $s$. Integrating
\cref{eq:lagphasestability} from $s+\eta$, using
\cref{eq:lagJdiff} and then letting $\eta\downarrow0$, gives
\[
 Y_L(s+\tau)\le C K_\ell\int_s^{s+\tau}(t-s)\mathfrak b(t)\dt
        \le C K_\ell\tau^{3/4}.
\]
In particular $\tau^{-2/3}Y_L(s+\tau)\to0$ as $\tau\downarrow0$.
Multiplying \cref{eq:lagphasestability} by $\tau^{-2/3}$ gives
\[
 (\tau^{-2/3}Y_L)'+c_0\tau^{-2/3}\|\psi\|_{H^1}^2
 \le C(1+\|\partial_tH_1\|_\infty)\tau^{-2/3}Y_L
     +C K_\ell\tau^{1/3}\mathfrak b.
\]
The term $-(2/3)\tau^{-5/3}Y_L$ has been discarded on the right.
Gronwall from $s+\eta$, followed by $\eta\downarrow0$ using the initial
limit and \cref{eq:weightedmaterialb}, proves \cref{eq:lagphasesmall}.
\end{proof}

The material capillary flux is $\mathcal T_i=(g_i\otimes Ag_i)B_i^\top$,
where $g_i=B_i^\top\grad\Phi_i$. The tensor difference and
$g_1-g_2=B_1^\top\grad\psi+(B_1-B_2)^\top\grad\Phi_2$ give
\begin{equation}\label{eq:lagstressdiff}
 \|\mathcal T_1-\mathcal T_2\|_2^2
 \le C\big(\tau^{-2/3}\|\psi\|_{H^1}^2+\tau^{-4/3}D_L^2\big),
 \qquad 0<\tau\le1.
\end{equation}
Here the two factors of $g_i$ use the bound $C\tau^{-1/3}$ in
\cref{eq:finitephasewindows}. Integrating, with identical initial phases,
we obtain
\begin{equation}\label{eq:lagstresssmall}
 \int_s^{s+\ell}\|\mathcal T_1-\mathcal T_2\|_2^2\dt
 \le C(\ell^{1/12}+\ell^{2/3})
             \int_s^{s+\ell}\|\grad(\widehat V_1-\widehat V_2)\|_2^2\dt.
\end{equation}
Indeed, the metric term is bounded by
$C K_\ell\int_0^\ell\tau^{-1/3}\dd\tau$ and the phase term by
\cref{eq:lagphasesmall}. The capillary flux is thus controlled by the
material velocity difference with a small short-time coefficient even
for an initially unseparated finite-energy phase.

\subsection{Dynamic interpolation and controlled uniqueness}
\label{sec:lagclosure}

Throughout this subsection $d=2$, $m=m_c>0$, $\nu=\nu_c>0$,
and \labelcref{eq:noisecompact} holds. Put $\alpha=\nu_c/2$.
For the weighted Stokes operator defined in \cref{subsec:ldpsetting},
the density bounds, Poincar\'e inequality and compact embedding
$\VV\hookrightarrow\HH$ give a positive spectral gap and compact
resolvent. Its form identities are
\begin{equation}\label{eq:massstokes}
 \|\mathcal A_{\rho_0}^{1/2}w\|_{\HH_{\rho_0}}=\|\grad w\|_2,\qquad
 \|\mathcal A_{\rho_0}^{-1/2}w\|_{\HH_{\rho_0}}
   =\sup_{\|\grad z\|_2\le1,\ z\in\VV}|(\rho_0w,z)|.
\end{equation}
Writing $\HH_{\rho_0}^{-1}$ for the completion under the second norm,
spectral real interpolation gives
$\mathscr B^0_{\rho_0}=(\HH_{\rho_0}^{-1},\VV)_{1/2,1}$ with equivalent
norms; compare \citep[Section 3]{Danchin2024rough}.
The uniqueness argument uses \labelcref{eq:criticalvelocitydata},
with only the phase assumptions in \labelcref{eq:initial,eq:mean}.

For comparison with ordinary Stokes
spaces, let $\Delta_j^S$ denote the analogous projections of the
Dirichlet Stokes operator $\mathcal A_S$. If $z=\Delta_j^S w$, then
\begin{align*}
 \sum_{k\le j}\|P_k^{\rho_0}z\|_{\HH_{\rho_0}}
 &\le (1+j)^{1/2}\|z\|_{\HH_{\rho_0}},\\
 \sum_{k>j}\|P_k^{\rho_0}z\|_{\HH_{\rho_0}}
 &\le C2^{-j}\|\mathcal A_{\rho_0}^{1/2}z\|_{\HH_{\rho_0}}
 \le C\|z\|_2.
\end{align*}
Consequently, for $0<\vartheta\le1$,
\[
 \|w\|_{\mathscr B^0_{\rho_0}}\le C\sum_{j\ge0}(1+j)^{1/2}\|\Delta_j^S w\|_2
 \le C_\vartheta\|\mathcal A_S^{\vartheta/2}w\|_2,\qquad
 \mathscr B^0_{\rho_0}\hookrightarrow\HH.
\]
In particular, the critical space contains data with no positive
fractional Stokes order. Indeed, in the weighted spectral scale,
choose unit eigenvectors in nonempty bands $j_n\ge n$ and coefficients
$n^{-2}$. Their sum belongs to $\mathscr B^0_{\rho_0}$ but to no positive
fractional domain of $\mathcal A_{\rho_0}$. The positive fractional
domains up to order $1/2$ agree with those of $\mathcal A_S$ by complex
interpolation of $\HH$ and $\VV$. Conversely, coefficients $n^{-1}$ on
the same unit eigenvectors give an element of $\HH$ outside
$\mathscr B^0_{\rho_0}$. When $\rho_0$ is constant,
\labelcref{eq:criticalinitialspace} is the ordinary zero-order
Stokes spectral Besov space (equivalent dyadic partitions give
equivalent norms). For a general bounded positive density we use the
weighted spectral definition, not an identification with the unweighted
zero-order Besov space.

\subsubsection{Dynamic interpolation and the critical acceleration bound}

We freeze the density and total transport of a controlled solution,
propagate both positive and negative linear norms, and estimate the
higher derivatives separately on dyadic time intervals. This avoids
requiring global integrability of $t^{-1}$ or a derivative of the
control.

\begin{theorem}[Velocity estimates at finite energy and at critical order]
\label{thm:accelerationHone}
Assume \labelcref{eq:initial,eq:mean}, $d=2$, $m=m_c>0$, $\nu=\nu_c>0$ and
\labelcref{eq:noisecompact}. Every $X\in\mathscr S(a)$ with $J(a)\le M_*$ has $u\in C_t\HH$. With
$h=\sum_k a_kb_k$, $c=\sigma a_0$ (zero if $\sigma=0$),
$Q=\grad h$, and $G=\partial_tu+(u+h)\cdot\grad u-Qu-cu$, it satisfies
\begin{equation}\label{eq:finiteenergyvelocityendpoint}
 \begin{gathered}
 \sqrt t\,\grad u\in L^2_tL^\infty_x,\quad
 tG\in L^2_tH^1_x\cap L^4_tL^4_x,\\
 t^{3/4}(G,\grad\pi,u)\in L^2_t(L^4_x\times L^4_x\times W^{2,4}_x),\\
 \esssup_{0<t<\ell}t\|u(t)\|_{H^2}
 +\esssup_{0<t<\ell}\sqrt t\,\|u(t)\|_\infty\longrightarrow0\quad(\ell\downarrow0).
 \end{gathered}
\end{equation}
If, in addition, \labelcref{eq:criticalvelocitydata} holds, then
\begin{equation}\label{eq:positiveorderconsequences}
 \begin{gathered}
 u+h\in L^1_tW^{1,\infty}_x,\qquad
 \sqrt t\,(G,\grad\pi)\in L^{4/3}_tL^4_x.
 \end{gathered}
\end{equation}
The finite norms and $\esssup_{0<t<T}t\|u(t)\|_{H^2}$ are bounded on
bounded action sets, with the initial velocity norm in $\HH$ for
\labelcref{eq:finiteenergyvelocityendpoint} and in $\mathscr B^0_{\rho_0}$
for \labelcref{eq:positiveorderconsequences}. Also $G\in L^2(\tau,T;L^2)$
for every $\tau>0$.
\end{theorem}
\begin{proof}
\emph{Positive and negative linear estimates.}
Fix an actual controlled solution. By
\cref{thm:controlledphasereg,thm:weightedvelocity}, the energy and
weighted estimates give
\begin{equation}\label{eq:criticalbackground}
 \begin{gathered}
 \esssup_{0<t<T}t\|\grad\mu(t)\|_2^2
       +\int_0^T t\|D_t\phi\|_{H^1}^2\dt\le C,\\
 \phi\in L^\infty_tH^1_x\cap L^2_tW^{2,4}_x,\\
 \begin{aligned}
 &\sup_t\|u\|_2^2+\int_0^T\|u\|_{H^1}^2\dt
 +\esssup_t t\|u\|_{H^1}^2\\
 &\quad+\int_0^T t(\|u_t\|_2^2+\|u\|_{H^2}^2)\dt\le C,
 \end{aligned}\\
 D_t=\partial_t+(u+h)\cdot\grad.
 \end{gathered}
\end{equation}
The two-dimensional interpolation in \cref{eq:finitephasewindows}
and the tensor identity for $f_A=-\diver\stress(\phi)$ give
\begin{equation}\label{eq:finitephaseforce}
 \|f_A(t)\|_4\le C\|\grad\phi(t)\|_\infty\|\phi(t)\|_{W^{2,4}}
                  \le C_T t^{-5/6},\qquad 0<t\le T.
\end{equation}
In fact, $\|f_A(t)\|_4^{6/5}\le C(1+\|\grad\mu(t)\|_2^2)$ follows
from the same spatial interpolation before inserting the time bound.
The energy estimate therefore gives $f_A\in L^{6/5}_tL^4_x$.
We also have $\stress(\phi)\in L^2_tL^2_x$, so $f_A\in L^2_t\VV'$.
Apply the linear equation \labelcref{eq:lineartransportmomentum} with
$V=u+h$, $L=Q+c\Id$ and, initially, $f=0$. Denote its solution
from $w_0\in\VV$ by $w$ and put
\[
 A_0=\|w_0\|_{H^1},\qquad
 N_0=\sup_{z\in\VV,\ \|\grad z\|_2\le1}|(\rho_0w_0,z)|.
\]
Testing by $w$, using transport of $\rho$, and integrating
\labelcref{eq:linearhighvelocity}, also with weight $t-s$ on $[s,T]$,
give
\begin{align}
 \sup_{t\ge s}\|w(t)\|_2^2+\int_s^T\|w\|_{H^1}^2\dt
 &\le C\|w(s)\|_2^2,\nonumber\\
 \sup_{t\ge s}(t-s)\|w(t)\|_{H^1}^2
 +\int_s^T(t-s)(\|w_t\|_2^2+\|w\|_{H^2}^2)\dt
 &\le C\|w(s)\|_2^2,\nonumber\\
 \sup_{t\ge0}\|w(t)\|_{H^1}^2+\int_0^T(\|w_t\|_2^2+\|w\|_{H^2}^2)\dt
 &\le C A_0^2.\label{eq:criticalpos}
\end{align}
Constants are uniform in $s$ by \labelcref{eq:criticalbackground} and
$\int_0^T(\|u\|_4^4+|a|^2)\dt\le C$.

For $g\in L^2_tL^2_x$, let $\chi$ solve the backward adjoint with zero
terminal data from the proof of \cref{lem:lineartransportmomentum}.
Its positive-order estimate gives
$\|\chi(0)\|_{H^1}\le C\|g\|_{L^2_tL^2_x}$. Duality gives
\begin{equation}\label{eq:criticalnegative}
 \int_0^T(w,g)\dt=(\rho_0w_0,\chi(0)),\qquad
 \|w\|_{L^2_tL^2_x}\le C N_0.
\end{equation}
In particular it is the negative norm of the projected initial
momentum, rather than that of $w_0$ in the unweighted space, that
controls the decay estimate. The same adjoint with terminal value in
$\VV$ and $g=0$ gives
$\sup_t\|P(\rho w)(t)\|_{\VV'}\le C N_0$, where $P$ is the Helmholtz
projection. All these identities are valid by the test extension in
\cref{lem:lineartransportmomentum}.

For $0<r\le\min(1,T/2)$ put $J_r=[r/4,2r]$, $I_r=[r,2r]$. From
\labelcref{eq:criticalnegative} there is $s\in[r/16,r/8]$ such that
$\|w(s)\|_2^2\le C r^{-1}N_0^2$. Combining the last two estimates in
\labelcref{eq:criticalpos} yields
\begin{equation}\label{eq:criticalwindowbase}
 \begin{aligned}
 &\|w\|_{L^\infty(J_r;H^1)}+
    \|(w_t,w)\|_{L^2(J_r;L^2\times H^2)}\le C m_r,\\
 &m_r=\min(A_0,r^{-1}N_0).
 \end{aligned}
\end{equation}
For the forced component $w^f$ with zero initial data, use the
linear Stokes Galerkin equation in the proof of
\cref{lem:lineartransportmomentum}, now with $f=f_A\in L^1_tL^2_x\cap
L^2_t\VV'$. Testing by $w_l^f$ and using the density equation, with
$e_l=(\rho w_l^f,w_l^f)$, yields
\[
 \tfrac12 e_l'+\alpha\|\grad w_l^f\|_2^2
 \le C\|L\|_\infty e_l+C\|f_A\|_2\sqrt{e_l}.
\]
The inequality for $\sqrt{e_l}$ follows by first replacing $e_l$ by
$e_l+\eps$ and then sending $\eps\downarrow0$. Consequently, for
$0<t\le T$,
\begin{equation}\label{eq:forcedlowenergy}
 \sup_{0\le z\le t}\|w_l^f(z)\|_2^2
        +\int_0^t\|\grad w_l^f\|_2^2\,\mathrm dz
 \le C\left(\int_0^t\|f_A\|_2\ds\right)^2\le Ct^{1/3}.
\end{equation}
The gradient bound is obtained by integrating the same energy
inequality with the supremum bound just proved. Weak compactness in
the energy class passes the conservative linear equation to the limit
since the coefficients $\rho,V,L$ are fixed; all terms are linear
in $w_l^f$. Tested projected momentum coordinates are bounded in
$H^1_t$ for fixed smooth tests by $f_A\in L^2_t\VV'$ and the energy
bounds, so the zero initial momentum passes to the limit. The
adjoint uniqueness proof of \cref{lem:lineartransportmomentum} applies
unchanged to the difference of two such forced solutions, since the
force cancels. The estimate \labelcref{eq:forcedlowenergy} passes by
weak lower semicontinuity and yields the strong zero trace. On any
positive-time interval, restarting the linear lemma at an admissible
time identifies $w^f$ with its positive-order solution.

By \labelcref{eq:forcedlowenergy}, choose $s_r\in[r/16,r/8]$ with
$\|w^f(s_r)\|_{H^1}^2\le Cr^{-2/3}$ and the correct projected momentum
trace. The linear high-order estimate on $[s_r,2r]$ and
\labelcref{eq:finitephaseforce} give
\[
 \int_{s_r}^{2r}\|f_A\|_2^2\dt\le Cr^{-2/3},\qquad
 \|w^f\|_{L^\infty(J_r;H^1)}+
    \|(w_t^f,w^f)\|_{L^2(J_r;L^2\times H^2)}\le Cr^{-1/3}.
\]
Thus \labelcref{eq:criticalwindowbase} also holds for $w^f$ if we take
$m_r=r^{-1/3}$ (constants can absorb the energy and data bounds).
The homogeneous estimates remain linear in the data.

\emph{Control coordinates and higher estimates on a time interval.}
Let $\theta$ be the flow of $h$, put $J_h=\grad\theta$, $B_h=J_h^{-1}$,
$M_h=J_h^\top J_h$, and
$\Lambda=\exp(\int_0^t c(s)\ds)$. Set
\[
 r_h=\rho\circ\theta,\quad b=B_h(u\circ\theta),\quad
 v=\Lambda^{-1}B_h(w\circ\theta),\quad
 f_h=\Lambda^{-1}J_h^\top(f\circ\theta).
\]
The Piola identity gives $\diver b=\diver v=0$,
$\partial_t r_h+\diver(r_h b)=0$. The matrices and their spatial
derivatives are bounded, and their time derivatives are bounded by
$C|a|$. The reference equation is
\begin{equation}\label{eq:criticalrefmom}
 (r_h M_h v_t,z)+\alpha\mathfrak a_t(v,z)
 +(r_hM_h b\cdot\grad v,z)+(r_h K_hv,z)=(f_h,z),\quad z\in\VV,
\end{equation}
where
\[
 \mathfrak a_t(w,z)=(\grad(J_hw)B_h,\grad(J_hz)B_h),\qquad
 K_h=J_h^\top(b\cdot\grad J_h).
\]
In physical coordinates write $G[w]=w_t+(u+h)\cdot\grad w-Qw-cw$.
The transformation gives
\begin{equation}\label{eq:criticalGtransform}
 G[w]\circ\theta=\Lambda J_h(v_t+b\cdot\grad v)
                         +\Lambda(b\cdot\grad J_h)v.
\end{equation}
The time differentiation of \labelcref{eq:criticalrefmom} involves no
$a_t$. We use the bounds
\begin{align*}
 |\partial_t\mathfrak a_t(v,z)|&\le C|a|\|v\|_{H^1}\|z\|_{H^1},
 &|\partial_t M_h|&\le C|a|,\\
 |K_h|&\le C|b|,&
 |\grad K_h|&\le C(|b|+|\grad b|),\qquad
 |\partial_t K_h|\le C(|a||b|+|b_t|).
\end{align*}
For $f=f_A$, only local force bounds are needed. On $J_r$, with
$\phi_h=\phi\circ\theta$, the metric bounds and
\cref{eq:finitephasewindows,eq:finitephaseforce} (using $t\ge r/4$) give
\begin{align*}
 \|\phi_h\|_{L^\infty(J_r;W^{2,4})}&\le Cr^{-1/2},\quad
 \|\grad\phi_h\|_{L^\infty(J_r\times\cO)}\le Cr^{-1/3},\\
 \partial_t\phi_h&=(D_t\phi)\circ\theta-b\cdot\grad\phi_h,\\
 \|\partial_t\phi_h\|_{L^2(J_r;H^1)}
 &\le C r^{-1/2}(1+\|b\|_{L^2_tH^1_x})\le Cr^{-1/2}.
\end{align*}
The last estimate uses $H^1\hookrightarrow L^4$ in dimension two.
Differentiating $(f_h,z)=\Lambda^{-1}(\stress(\phi)\circ\theta,
\grad(J_hz)B_h)$ in time gives
\[
 \|\partial_t f_h\|_{\VV'}\le C\|\grad\phi_h\|_\infty
             \|\partial_t\phi_h\|_{H^1}
       +C|a|\|\grad\phi_h\|_\infty\|\grad\phi_h\|_2.
\]
All differentiations hold on positive-time intervals, using
$\phi_h\in H^1_tH^1_x$ locally and its bounded spatial gradient.
Consequently, with $m_r=r^{-1/3}$ for the forced solution,
\begin{equation}\label{eq:forcedwindow}
 \|f_A\|_{L^\infty(J_r;L^4)}+\|f_h\|_{L^\infty(J_r;L^2)}
       +\|\partial_t f_h\|_{L^2(J_r;\VV')}
 \le Cr^{-5/6}=C r^{-1/2}m_r.
\end{equation}
For a homogeneous component these force norms vanish. In particular,
for both types of components,
\[
 \|f_h/m_r\|_{L^2(J_r;L^2)}^2
             +r\|(f_h/m_r)_t\|_{L^2(J_r;\VV')}^2\le C.
\]
The last term is used additively in the weighted differentiation
estimate, rather than as a Gronwall coefficient.

Choose $t_*>0$ sufficiently small that $\theta$ is close to the
identity in $C^3$ on $[0,t_*]$, with $t_*\le\min(1,T)$. This choice
is uniform on action sublevels since $\int_0^{t_*}|a|\le
\sqrt{t_*}\|a\|_{\mathscr U}$. Restrict to $2r\le t_*$. On $J_r$,
\labelcref{eq:criticalbackground} gives
\begin{equation}\label{eq:criticalbwindow}
 \begin{aligned}
 &\|b\|_{L^\infty L^2}\le C,\qquad
 \|b\|_{L^\infty(J_r;H^1)}\le C r^{-1/2},\\
 &r\int_{J_r}(\|b_t\|_2^2+\|b\|_{H^2}^2)\dt\le C,\qquad
 \int_0^T(\|b\|_4^4+\|b\|_8^{8/3})\dt\le C.
 \end{aligned}
\end{equation}
For the time derivative, the additional terms in
$\partial_t[B_h(u\circ\theta)]$ are controlled by
$|a|\|u\|_{H^1}$ and the weighted $H^1$ supremum. Put
$B=\|b\|_\infty$ and $S_b=\|b_t\|_2+B\|\grad b\|_2$.
Since $B^2\le C\|b\|_2\|b\|_{H^2}$, Cauchy--Schwarz on $J_r$ gives
\begin{equation}\label{eq:criticalwindowcoeff}
 \int_{J_r}B^2\dt+r\int_{J_r}(B^4+S_b^2)\dt\le C.
\end{equation}
Only bounds on the individual time interval are used here; in
particular no global $L^2_tL^\infty_x$ bound on $b$ is assumed.

The following differentiation estimate is linear in $m_r$:
\begin{equation}\label{eq:criticalwindowhigh}
 \esssup_{[r/2,2r]} r\big(\|v_t\|_2^2+\|v\|_{H^2}^2\big)
      +r\int_{r/2}^{2r}\|v_t\|_{H^1}^2\dt\le C m_r^2.
\end{equation}
To prove it, solve \labelcref{eq:criticalrefmom} on $J_r$ by Stokes
Galerkin approximation, with initial value the projection of
$v(r/4)$. The reference solution is identified by the linear
uniqueness lemma after returning to physical coordinates. If $m_r=0$
in the homogeneous case the solution vanishes. Otherwise normalize the
unknown and forcing by $m_r$. The projected elliptic estimate is
uniform in the dimension: if $\mathcal L_t$ is the operator of
$\mathfrak a_t$, its difference from $\mathcal A_S$ is bounded from
$H^2\cap\VV$ to $\HH$ by $o(1)$, by $C^3$ closeness of $\theta$.
Consequently the same energy and time-derivative tests as in
\cref{lem:lineartransportmomentum} give for the normalized Galerkin
velocity $v_l$
\[
 \sup_{J_r}\|v_l\|_{H^1}^2+
 \int_{J_r}(\|\partial_t v_l\|_2^2+\|v_l\|_{H^2}^2)\dt\le C.
\]
Here the time-dependent form contributes at most
$C|a|\|v_l\|_{H^1}^2$ and the lower-order convection contributes at most
$\eps\|v_l\|_{H^2}^2+C_\eps\|b\|_4^4\|v_l\|_{H^1}^2$.
Write $d_l=\partial_t v_l$, $W=\|d_l\|_2$, $D=\|\grad d_l\|_2$ and
$E=W^2+r^{-1}$. The elliptic estimate and \labelcref{eq:criticalbwindow}
yield
\begin{equation}\label{eq:criticalshellpointwise}
 \|v_l\|_{H^2}\le C(W+r^{-1/2}),\qquad
 \|\grad v_l\|_4\le C(W+r^{-1/2})^{1/2},\qquad
 \|d_l\|_4\le C W^{1/2}D^{1/2}.
\end{equation}
For the first bound use
$\|b\|_4^2\le C\|b\|_2\|b\|_{H^1}\le Cr^{-1/2}$ to absorb the
convection term in the Stokes estimate. The normalized forcing has
$\|f_h/m_r\|_2\le Cr^{-1/2}$ by \cref{eq:forcedwindow}, and hence enters
the same bound. The other bounds follow by interpolation.

Differentiate the finite equation and test by $d_l$. In the mass and
convection terms use
$(\partial_t r_h,\zeta)=(r_h b,\grad\zeta)$. In particular,
\begin{align*}
 |(\partial_t(r_hM_h)d_l,d_l)|
 &\le\eps D^2+C_\eps(1+|a|+B^2)E,\\
 |(r_h M_h b_t\cdot\grad v_l,d_l)|
 &\le C S_b(W+r^{-1/2})^{1/2}W^{1/2}D^{1/2}\\
 &\le\eps D^2+C_\eps S_b^{4/3}E^{2/3}.
\end{align*}
The terms from differentiating the density in convection are bounded by
\begin{align*}
 CB^2\|\grad v_l\|_2 W&\le CB^2 E,\\
 C\|b\|_8^2\|v_l\|_{H^2}\|d_l\|_4
   &\le\eps D^2+C_\eps\|b\|_8^{8/3}E,\\
 CB^2\|\grad v_l\|_2 D&\le\eps D^2+C_\eps B^4,\\
 CB\|\grad b\|_2\|\grad v_l\|_4\|d_l\|_4
   &\le\eps D^2+C_\eps S_b^{4/3}E^{2/3}.
\end{align*}
Here $(W+r^{-1/2})^{4/3}W^{2/3}\le CE$.
The other convection terms have bound
\[
 C|a|\|b\|_4\|\grad v_l\|_4 W+CBWD.
\]
The lower-order terms from $K_h$ and $r_hK_h$ have bounds
\begin{align*}
 &C B^2(\|v_l\|_2W+\|\grad v_l\|_2W+\|v_l\|_2D)
       +CB\|\grad b\|_2\|v_l\|_4\|d_l\|_4,\\
 &C|a|\|b\|_4\|v_l\|_4W+C\|b_t\|_2\|v_l\|_4\|d_l\|_4+CBW^2.
\end{align*}
Using \labelcref{eq:criticalshellpointwise} and
$\|v_l\|_{H^1}\le C$, these have the same bounds as the four terms
above and $C(1+|a|+B^2)E+\eps D^2$. The form and force derivatives
are bounded by $C|a|D+\|(f_h/m_r)_t\|_{\VV'}D$.
Apply Young's inequality to the force derivative separately, obtaining
$\eps D^2+C_\eps\|(f_h/m_r)_t\|_{\VV'}^2$. It follows, with
$e_l=(r_hM_h d_l,d_l)$ and $g=1+|a|^2+B^2+\|b\|_8^{8/3}$, that
\begin{equation}\label{eq:criticalwindowode}
 \begin{aligned}
 e_l'+c_0D^2&\le Cg(W^2+r^{-1})+CB^4
                   +CS_b^{4/3}(W^2+r^{-1})^{2/3}\\
 &\quad+C\|(f_h/m_r)_t\|_{\VV'}^2.
 \end{aligned}
\end{equation}
The estimates hold for a.e. time on $J_r$; time differentiability of
all finite-dimensional coefficients follows from the transport
identity and the stated local coefficient regularity. Put $Y=r e_l$.
Then
\[
 Y'+c_0rD^2\le C(g+r^{1/3}S_b^{4/3})(1+Y)+CrB^4
                 +Cr\|(f_h/m_r)_t\|_{\VV'}^2.
\]
By \labelcref{eq:criticalwindowcoeff},
\[
 \int_{J_r} r^{1/3}S_b^{4/3}\dt
 \le r^{1/3}|J_r|^{1/3}\left(\int_{J_r}S_b^2\dt\right)^{2/3}\le C.
\]
Also $\int_{J_r}(g+rB^4)\dt\le C$ and
$r\int_{J_r}\|(f_h/m_r)_t\|_{\VV'}^2\dt\le C$ by
\cref{eq:forcedwindow}. Choose an initial time in
$[r/4,r/2]$ with $rW^2\le C$, which exists by the unweighted
Galerkin estimate. Gronwall gives
$\sup_{[r/2,2r]}rW^2+r\int_{r/2}^{2r}D^2\dt\le C$.
The projected elliptic estimate yields the $H^2$ supremum. Weak
compactness, strong $L^2_t\HH$ convergence and the conservative
linear identity identify the limit; all constants are uniform in the
Galerkin dimension. Undoing the normalization proves
\labelcref{eq:criticalwindowhigh}.

\emph{Physical norms on $I_r$.} In this step write $w$ for the physical
linear solution and $p_w$ for its normalized pressure. Returning to
physical coordinates gives
\begin{equation}\label{eq:criticalwindowsmooth}
 \begin{aligned}
 \sup_{I_r}\|w\|_{H^2}&\le C r^{-1/2}m_r,\\
 \int_{I_r}\|G[w]\|_2^2\dt+r\int_{I_r}\|G[w]\|_{H^1}^2\dt
       &\le C m_r^2,\\
 \|(G[w],\grad p_w,w)\|_{L^2(I_r;L^4\times L^4\times W^{2,4})}
       &\le C r^{-1/4}m_r.
 \end{aligned}
\end{equation}
Indeed \labelcref{eq:criticalGtransform} and
\labelcref{eq:criticalwindowbase} give the first acceleration norm by
$\|b\cdot\grad v\|_2^2\le C\|b\|_4^4\|v\|_{H^1}^2+\|v\|_{H^2}^2$.
For the gradient of this product use
\begin{align*}
 \int_{I_r}\|\grad b\|_4^2\|\grad v\|_4^2\dt
 &\le C m_r^2r^{-1/2}\int_{I_r}\|b\|_{H^1}\|b\|_{H^2}\dt
 \le C m_r^2/r,\\
 \int_{I_r} B^2\|v\|_{H^2}^2\dt&\le C m_r^2/r.
\end{align*}
Lower-order smooth-matrix terms have the same bound. The last line
follows by $L^2$--$H^1$ interpolation for $G[w]$ and the Stokes
estimate for $\rho G[w]-\alpha\Delta w+\grad p_w=f$. In the forced
case $\|f_A\|_{L^2(I_r;L^4)}\le Cm_r$ by \cref{eq:forcedwindow}. The estimates are valid
on the full initial interval using the dyadic windows; on positive
intervals the same argument can be restarted at a positive time with
bounded $H^1$ data and a new control flow. A finite covering away from
zero suffices, by \labelcref{eq:criticalbackground}.

In two dimensions
$\|\grad w\|_\infty\le C\|w\|_{H^1}^{1/3}\|w\|_{W^{2,4}}^{2/3}$.
Combining \labelcref{eq:criticalwindowbase,eq:criticalwindowsmooth}
with H\"older in time proves the following window estimate:
\begin{equation}\label{eq:criticalwindownorm}
 \begin{aligned}
 &\|\grad w\|_{L^1(I_r;L^\infty)}+
   \|\sqrt t\,\grad w\|_{L^2(I_r;L^\infty)}\\
 &\quad+\|\sqrt t\,(G[w],\grad p_w)\|_{L^{4/3}(I_r;L^4\times L^4)}
       +\esssup_{I_r}t\|w\|_{H^2}\le C\sqrt r\,m_r.
 \end{aligned}
\end{equation}
For example the first two norms are bounded, respectively, by
$C m_r^{1/3}r^{2/3}(r^{-1/4}m_r)^{2/3}$ and
$C\sqrt r\,m_r^{1/3}r^{1/6}(r^{-1/4}m_r)^{2/3}$.
The acceleration norm is bounded by
$C\sqrt r\,r^{1/4}r^{-1/4}m_r$.
Thus the constants in this estimate do not grow with the dyadic
index of a time interval.

From \labelcref{eq:criticalGtransform,eq:criticalwindowhigh} and
$\|b\|_4\le Cr^{-1/4}$, $\|\grad v\|_4\le Cr^{-1/4}m_r$ on $I_r$,
the lower-order term $(b\cdot\grad J_h)v$ is bounded in $L^2$ by
$C\|b\|_4\|v\|_{H^1}$. Hence
$\|G[w]\|_{L^\infty(I_r;L^2)}\le Cr^{-1/2}m_r$.
Consequently, by the two-dimensional interpolation inequality
$\|g\|_4^4\le C\|g\|_2^2\|g\|_{H^1}^2$ and
\labelcref{eq:criticalwindowsmooth},
\begin{equation}\label{eq:criticalwindowendpoint}
 \begin{aligned}
 &\|tG[w]\|_{L^2(I_r;H^1)}+\|tG[w]\|_{L^4(I_r;L^4)}\\
 &\quad+\|t^{3/4}(G[w],\grad p_w,w)\|_{L^2(I_r;L^4\times L^4\times W^{2,4})}
 \le C\sqrt r\,m_r.
 \end{aligned}
\end{equation}

\emph{Dynamic summation.}
Set $z_j=P_j^{\rho_0}u_0$, $c_j=\|z_j\|_{\HH_{\rho_0}}$ and let
$w_j$ solve the homogeneous frozen linear equation from $z_j$.
The initial norms in \labelcref{eq:criticalwindowbase} satisfy
$A_{0,j}\le C2^jc_j$ and $N_{0,j}\le C2^{-j}c_j$ by
\labelcref{eq:massstokes}. By Parseval, $\sum_j c_j^2=\|u_0\|_{\HH_{\rho_0}}^2$. Apply the linear
energy estimate in \labelcref{eq:criticalpos} to differences of finite
partial sums. They are Cauchy in $C_t\HH\cap L^2_t\VV$, since their
initial data are Cauchy in $\HH$. Adding $w^f$, the limit satisfies the
conservative linear equation with initial momentum $\rho_0u_0$. The
adjoint uniqueness identifies it with $u$.

Choose $r_n=t_*2^{-n-1}$, $n\ge0$, so the intervals $I_{r_n}$ partition
$(0,t_*]$ up to endpoints. Set
\begin{equation}\label{eq:criticaldyadicsum}
 d_n=r_n^{1/6}+\sum_{j\ge0}c_j
             \min(2^j\sqrt{r_n},2^{-j}/\sqrt{r_n}).
\end{equation}
For each fixed $t_*>0$ the kernel in this sum is bounded by
$C_{t_*}2^{-|n-2j|/2}$. Extend $(c_j)$ to a sequence on the integers
supported at even indices, and use the discrete Young inequality:
\begin{equation}\label{eq:forceddyadicsum}
 \|(d_n)\|_{\ell^2}\le C(1+\|u_0\|_{\HH_{\rho_0}}),\qquad
 \|(d_n)\|_{\ell^1}\le C(1+\|u_0\|_{\mathscr B^0_{\rho_0}})
 \quad\text{if }u_0\in\mathscr B^0_{\rho_0}.
\end{equation}
Here the force contribution $(r_n^{1/6})$ belongs to both sequence
spaces. On each fixed interval the bounds in
\labelcref{eq:criticalwindownorm,eq:criticalwindowendpoint} for partial
sums are at most $Cd_n$. They pass to the solution by weak compactness
and identification in distributions; pressure gradients and accelerations
are linear in the frozen equation. Squaring the window $L^2$ norms
and summing over $n$ gives the first and third norms of
\labelcref{eq:finiteenergyvelocityendpoint}. The window $L^4$ norm
of $tG$ is summed to the fourth power, using $\ell^2\subset\ell^4$.
The window suprema of $t\|u\|_{H^2}$ are bounded by $Cd_n$, hence tend
to zero at the initial time.

The bound $\sqrt t\|u\|_\infty\le C\|u\|_2^{1/2}(t\|u\|_{H^2})^{1/2}$
gives the stated initial-time limit for all finite-energy velocity data.

For critical data, summing the window $L^1$ and $L^{4/3}$ norms using
the $\ell^1$ estimate yields
\[
 \|\grad u\|_{L^1(0,t_*;L^\infty)}+
 \|\sqrt t\,(G,\grad\pi)\|_{L^{4/3}(0,t_*;L^4\times L^4)}
 \le C(1+\|u_0\|_{\mathscr B^0_{\rho_0}}).
\]
Poincar\'e's inequality and smoothness of $h$ give the
integrable Lipschitz norm. Restarting the positive-time window estimates
on a finite covering of $[t_*,T]$ gives the full time bounds. The local
acceleration estimate follows also from \cref{thm:weightedvelocity}.
\end{proof}

\subsubsection{Divergence correction and coupled stability}

We use the usual right inverse of divergence on the smooth bounded
domain in the following form. For a vector field $k$ with zero normal
trace, write $\mathcal R_B k=\mathcal B(\diver k)$, where $\mathcal B$
is a Bogovski\v\i\ operator. The estimates are
\begin{equation}\label{eq:bogovskiibounds}
 \diver\mathcal R_B k=\diver k,\qquad
 \|\mathcal R_B k\|_p\le C_p\|k\|_p,\qquad
 \|\grad\mathcal R_B k\|_2\le C\|\diver k\|_2.
\end{equation}
The last estimate applies when $\diver k\in L^2$, with zero mean,
and then $\mathcal R_B k\in H_0^1$. The bounded operator on $L^p$ is defined by extension from smooth
compactly supported fields; the divergence is then understood in the
zero-normal-flux weak sense. These
standard divergence inverse estimates are also used in
\citep[Section 4]{Danchin2024rough}.

Let two controlled solutions have identical data at time $s$ and the
same control. Restart their material flows $\Theta_i$ at $s$, put
$J_i=\grad\Theta_i$, $B_i=J_i^{-1}$ and $H_i=B_i B_i^\top$, as in
\cref{prop:lagphase}, and let
\[
 U_i=u_i\circ\Theta_i,\quad \Pi_i=\pi_i\circ\Theta_i,\quad
 W_d=U_1-U_2,\quad \Delta\Theta=\Theta_1-\Theta_2,
 \quad \Delta B=B_1-B_2.
\]
On $[s,s+\ell]$ denote
$L_d=\|\grad W_d\|_{L^2_tL^2_x}$ and write $\tau=t-s$.
In this comparison the control $a$ and the two solutions are fixed.
Constants may depend on their stated a priori bounds, the coefficients
and the domain, but not on $L_d$ or another difference norm. All flows
are bi-Lipschitz and preserve volume by \cref{thm:accelerationHone}.
Write $G_i=\partial_tu_i+(u_i+h)\cdot\grad u_i-Qu_i-cu_i$.
For $I_\ell=(s,s+\ell)$ define
\begin{align*}
 \omega_s(\ell)={}&\ell^{1/24}+\|a\|_{L^1(I_\ell)}\\
 &+\sum_{i=1}^2\Big(
 \|\grad(u_i+h)\|_{L^1(I_\ell;L^\infty)}
 +\|\sqrt\tau\,\grad U_i\|_{L^2(I_\ell;L^\infty)}
 +\|U_i\|_{L^4(I_\ell;L^4)}\\
 &\hspace{17mm}
 +\|\sqrt\tau\,G_i\circ\Theta_i\|_{L^{4/3}(I_\ell;L^4)}
 +\|\sqrt\tau\,\grad\Pi_i\|_{L^{4/3}(I_\ell;L^4)}\\
 &\hspace{17mm}+\esssup_{I_\ell}\sqrt\tau\,\|U_i\|_\infty\Big).
\end{align*}
The integrals tend to zero by absolute continuity for these fixed
solutions. At $s=0$ the final supremum tends to zero by
\labelcref{eq:finiteenergyvelocityendpoint}; at $s>0$ this follows
from the positive-time $H^2$ bound and the factor $\sqrt\tau$.
Composition with the fixed bi-Lipschitz flows preserves the indicated
norms up to bounded factors. Thus
\[
 \omega_s(\ell)\longrightarrow0,\qquad
 \|B_i-\Id\|_{L^\infty(I_\ell\times\cO)}
 \le C\|\grad(u_i+h)\|_{L^1(I_\ell;L^\infty)}\longrightarrow0.
\]
Below $o_\ell(1)$ denotes a quantity tending to zero for this fixed
control and solution pair, independently of their difference norms.
The interval length may depend on the pair. Since $h$ is smooth in space with $\|h\|_{W^{2,\infty}}\le C|a|$,
\begin{align*}
 \partial_t\Delta\Theta&=W_d+h\circ\Theta_1-h\circ\Theta_2,\\
 \|h\circ\Theta_1-h\circ\Theta_2\|_{H^1}
 &\le C|a|\|\Delta\Theta\|_{H^1}.
\end{align*}
Gronwall and Poincar\'e inequalities, followed by differentiating the
inverse matrices, imply
\begin{equation}\label{eq:lagflowestimates}
 \begin{aligned}
 \sup_{s<t\le s+\ell}\tau^{-1/2}
    (\|\Delta\Theta(t)\|_{H^1}+\|\Delta B(t)\|_2)&\le C L_d,\\
 \|\partial_t\Delta B\|_{L^2_tL^2_x}&\le C L_d,\qquad
 \|\partial_t B_i\|_{L^2_tL^2_x}\le C.
 \end{aligned}
\end{equation}
Indeed $J_i'=\grad((u_i+h)\circ\Theta_i)$ and $B_i'=-B_iJ_i'B_i$.
Thus the difference of $J_i'$ is bounded by
$\|\grad W_d\|_2+C|a|\|\Delta\Theta\|_{H^1}$, and the additional inverse
matrix factors contribute at most
$C(\|\grad(u_1+h)\|_\infty+\|\grad(u_2+h)\|_\infty)\|\Delta B\|_2$.
Their $L^2$ time estimate follows from
$\sqrt\tau\,\grad(u_i+h)\in L^2_tL^\infty_x$.

Define the energy norm on the short interval by
\[
 \|Z\|_{E_\ell}=\|Z\|_{L^\infty_tL^2_x}+\|\grad Z\|_{L^2_tL^2_x},
 \qquad Z|_{\partial\cO}=0.
\]
The two-dimensional energy interpolation gives
\begin{equation}\label{eq:positiveorderdual}
 \|Z\|_{L^4_tL^4_x}\le C\|Z\|_{E_\ell}.
\end{equation}

\begin{lemma}[Small divergence correction]\label{lem:lagdivcorrection}
There exists a field $\xi\in E_\ell\cap C_tL^2_x$ with zero trace,
$\xi(s)=0$, and $\partial_t\xi\in L^{4/3}_tL^{4/3}_x$, such that
\begin{equation}\label{eq:lagcorrection}
 \diver(B_1\xi)=\diver(-\Delta B U_2),\qquad
 \|\xi\|_{E_\ell}+\|\partial_t\xi\|_{L^{4/3}_tL^{4/3}_x}
       \le o_\ell(1)L_d.
\end{equation}
\end{lemma}
\begin{proof}
Set $k=-\Delta B U_2$. The Piola identities
$\sum_j\partial_j(B_i)_{ji}=0$ (column divergence) give
$\diver k=-\Delta B^\top:\grad U_2$ in the weak sense, with no derivative
of $\Delta B$. The zero trace of $U_2$ gives zero normal flux. By
\labelcref{eq:lagflowestimates},
\begin{align*}
 \|k\|_{L^\infty_tL^2_x}&\le C L_d\esssup_t\sqrt\tau\|U_2(t)\|_\infty,\\
 \|\diver k\|_{L^2_tL^2_x}&\le C L_d\|\sqrt\tau\,\grad U_2\|_{L^2_tL^\infty_x},\\
 \|k_t\|_{L^{4/3}_tL^{4/3}_x}
 &\le C L_d\big(\|U_2\|_{L^4_tL^4_x}
              +\|\sqrt\tau\,\partial_t U_2\|_{L^{4/3}_tL^4_x}\big).
\end{align*}
For the last line, use $k_t=-(\partial_t\Delta B)U_2-\Delta B\partial_t U_2$.
The first product is estimated in $L^{4/3}_tL^{4/3}_x$ by H\"older
with $\partial_t\Delta B\in L^2_tL^2_x$, the second with
$\sup_t\tau^{-1/2}\|\Delta B\|_2\le C L_d$. By
\cref{thm:accelerationHone}, all factors multiplying $L_d$ tend to zero
as $\ell\downarrow0$. In particular
$\partial_t U_2=(G_2+(Q+c\Id)u_2)\circ\Theta_2$ and
\begin{align*}
 \|\sqrt\tau\,(Q+c\Id)u_2\|_{L^{4/3}_tL^4_x}
 &\le C\ell^{1/4}\|a\|_{L^2_t}\esssup_t\sqrt\tau\,\|u_2\|_4,\\
 \|\sqrt\tau\,G_2\|_{L^{4/3}_tL^4_x}&<\infty.
\end{align*}
The weighted velocity supremum follows from
\labelcref{eq:finiteenergyvelocityendpoint} and boundedness of the domain.
Since $\tau=t-s\le t$, all these time-weighted integrability statements
also hold for positive restart times. The small-time factors then
follow by absolute continuity of the integrals (and local bounds when
$s>0$).
Set $A_1=\Id-B_1$ and use the Banach space
\[
 \begin{gathered}
 \mathcal E_\ell=C([s,s+\ell];L^2)
       \cap L^2(s,s+\ell;H_0^1),\\
 \|\cdot\|_{\mathcal E_\ell}=\|\cdot\|_{E_\ell}.
 \end{gathered}
\]
The correction is the fixed point of
\[
 \mathcal T\xi=\mathcal R_B[k+A_1\xi].
\]
By the column Piola identity and the zero trace of $\xi$,
\[
 \diver(A_1\xi)=A_1^\top:\grad\xi,
 \qquad
 \|\mathcal T\xi-\mathcal T\widetilde\xi\|_{\mathcal E_\ell}
 \le C\|A_1\|_{L^\infty_{t,x}}
                    \|\xi-\widetilde\xi\|_{\mathcal E_\ell}.
\]
Here $B_i\in C_tL^\infty_x$, and $U_2\in C_tL^2_x$ by its
continuous Eulerian trace and the volume-preserving flow. Consequently
$k\in C_tL^2_x$ and $k(s)=0$. The operator $\mathcal T$ maps
$\mathcal E_\ell$ into itself. Choose $\ell$ so that the displayed
contraction constant and
$C_{4/3}\|A_1\|_{L^\infty_{t,x}}$ are both at most $1/2$.
Starting from $\xi^0=0$, the iterates
\[
 \xi^{n+1}=\mathcal R_B[k+A_1\xi^n]
\]
converge in $\mathcal E_\ell$ to a unique fixed point $\xi$, with
$\xi(s)=0$ and
\[
 \|\xi\|_{E_\ell}
 \le C\big(\|k\|_{C_tL^2_x}
                 +\|\diver k\|_{L^2_tL^2_x}\big)
 =o_\ell(1)L_d.
\]

For the time derivative, the product rule for each iterate gives
in distributions
\[
 \partial_t\xi^{n+1}
 =\mathcal R_B\big[k_t-(\partial_tB_1)\xi^n
                         +A_1\partial_t\xi^n\big].
\]
The products are justified by time approximation and
$\partial_tB_1\in L^2_tL^2_x$, $\xi^n\in L^4_tL^4_x$.
With $D_n=\|\partial_t\xi^n\|_{L^{4/3}_tL^{4/3}_x}$,
\labelcref{eq:bogovskiibounds,eq:positiveorderdual} yield
\[
 D_{n+1}\le\tfrac12D_n+C\|k_t\|_{L^{4/3}_tL^{4/3}_x}
       +C\|\partial_tB_1\|_{L^2_tL^2_x}\|\xi^n\|_{E_\ell}.
\]
The uniform bound on the iterates therefore gives
\begin{align*}
 \sup_nD_n
 &\le C\|k_t\|_{L^{4/3}_tL^{4/3}_x}
   +C\|\partial_tB_1\|_{L^2_tL^2_x}
        \big(\|k\|_{C_tL^2_x}+\|\diver k\|_{L^2_tL^2_x}\big)\\
 &=o_\ell(1)L_d.
\end{align*}
Weak compactness in $L^{4/3}_tL^{4/3}_x$ and convergence of
$\xi^n$ in $C_tL^2_x$ identify the weak derivative of the limit.
The fixed-point equation gives
$\diver(B_1\xi)=\diver k$, completing the proof.
\end{proof}

\begin{theorem}[Controlled uniqueness for bounded positive density]
\label{thm:roughcontrolledunique}
Under \labelcref{eq:initial,eq:mean,eq:criticalvelocitydata}, $d=2$,
$m=m_c>0$, $\nu=\nu_c>0$ and \labelcref{eq:noisecompact}, for every $a\in\mathscr U$ the controlled system \labelcref{eq:skeleton} has exactly one finite-energy
state in $\mathscr S(a)$. The density may have arbitrary bounded
positive variations, and no smallness condition is imposed on the
initial data or control.
\end{theorem}
\begin{proof}
For existence, take solutions of \cref{thm:main} with noise amplitude
$\delta_n\downarrow0$ and apply the deterministic-control change of
measure in \labelcref{eq:ldpdettilt}. Under the new measures the controls
are all $a$. Then \cref{lem:ldpcompact} gives a state in $\mathscr S(a)$.
Consider two such solutions
with common data, initially $s=0$. By renormalization and the integrable
Lipschitz bound their material densities are equal to $\rho_s$.
The pressure is normalized to have zero spatial mean at each time.
The material momentum equations are
\begin{equation}\label{eq:lagmomentumclosure}
 \begin{aligned}
 \rho_s\partial_t U_i-\alpha\diver(\grad U_i H_i)+B_i^\top\grad\Pi_i
 &=\rho_s L_i U_i-\diver\mathcal T_i,\\
 \diver(B_i U_i)&=0,\qquad L_i=Q\circ\Theta_i+c\Id,
 \end{aligned}
\end{equation}
where $\mathcal T_i$ is the material capillary flux of
\labelcref{eq:lagstressdiff}. With the row-divergence convention,
the volume-preserving change of variables gives
\[
 \begin{aligned}
 (\grad_xu_i)\circ\Theta_i&=\grad U_i B_i,\\
 (\diver_x S)\circ\Theta_i
   &=\diver\big[(S\circ\Theta_i)B_i^\top\big],\\
 (\grad_x\pi_i)\circ\Theta_i&=B_i^\top\grad\Pi_i.
 \end{aligned}
\]
Thus the viscous tensor is $\grad U_i H_i$, and the capillary
tensor is $(g_i\otimes Ag_i)B_i^\top$ as used above.
These identities hold weakly by approximation and the column Piola
identity $\sum_j\partial_j(B_i)_{jk}=0$.

Let $Z=W_d-\xi$ with the correction of \cref{lem:lagdivcorrection}.
Then $\diver(B_1Z)=0$, $Z(s)=0$, and the pressure difference cancels:
\[
 (B_1^\top\grad(\Pi_1-\Pi_2),Z)
   =(\grad(\Pi_1-\Pi_2),B_1Z)
   =-(\Pi_1-\Pi_2,\diver(B_1Z))=0.
\]
The zero boundary flux follows from $Z\in H_0^1$ and the Piola
identity, by density. The remaining pressure term is
$\Delta B^\top\grad\Pi_2$. Subtracting
\labelcref{eq:lagmomentumclosure}, testing by $Z$, and using uniform
ellipticity gives
\begin{align}
 \tfrac12\|\sqrt{\rho_s}Z(t)\|_2^2+c_0\int_s^t\|\grad Z\|_2^2\dt
 &\le C\int_s^t\big(\|\grad\xi\|_2+\|\mathcal T_1-\mathcal T_2\|_2
              +\|\Delta B\|_2\|\grad U_2\|_\infty\big)\|\grad Z\|_2\dt
 \nonumber\\
 &\quad+C\int_s^t\|\Delta B\|_2\|\grad\Pi_2\|_{4}\|Z\|_{4}\dt
        +C\int_s^t\|\xi_t\|_{4/3}\|Z\|_{4}\dt\nonumber\\
 &\quad+C\int_s^t |a|\big(\|W_d\|_2+\|\Delta\Theta\|_2\|U_2\|_\infty\big)
                       \|Z\|_2\dt.\label{eq:lagdifferenceenergy}
\end{align}
To justify the kinetic product rule, first integrate on $[s+\eta,t]$
with $\eta>0$. On this interval $U_{i,t}\in L^2_tL^2_x$ and
$\xi_t\in L^{4/3}_tL^{4/3}_x$, while
$Z\in C_tL^2_x\cap L^{4}_tL^{4}_x$.
Time mollification in the fixed bounded positive weight $\rho_s$
therefore applies. All right-hand side integrals below are finite on
$[s,t]$, and $Z(s+\eta)\to0$ in $L^2$. Letting $\eta\downarrow0$
gives \labelcref{eq:lagdifferenceenergy} with the displayed initial time.
This argument requires no unweighted material derivative bound near zero beyond
local square integrability. The pressure cancellation uses
$\diver(B_1 Z)=0$ and its zero normal flux. In the last line we used
$\|L_i\|_\infty\le C|a|$ and
$\|L_1-L_2\|_2\le C|a|\|\Delta\Theta\|_2$.

By \cref{prop:lagphase}, the common initial phase and
\labelcref{eq:lagflowestimates},
\begin{align*}
 \|\grad((u_1+h)\circ\Theta_1-(u_2+h)\circ\Theta_2)\|_{L^2_tL^2_x}
 &\le C L_d,\\
 \|\mathcal T_1-\mathcal T_2\|_{L^2_tL^2_x}
 &\le C(\ell^{1/12}+\ell^{2/3})^{1/2}L_d=o_\ell(1)L_d.
\end{align*}
The weighted phase comparison applies also when $s=0$; its initial
negative-norm trace was verified in \cref{prop:lagphase}.
Also,
\begin{align*}
 \|\Delta B\|_2\|\grad U_2\|_\infty
 &\le C L_d\sqrt\tau\|\grad U_2\|_\infty,\\
 \int_s^{s+\ell}\|\Delta B\|_2\|\grad\Pi_2\|_{4}\|Z\|_{4}\dt
 &\le C L_d\|\sqrt\tau\,\grad\Pi_2\|_{L^{4/3}_tL^4_x}
                  \|Z\|_{E_\ell},\\
 \int_s^{s+\ell}|a|\|\Delta\Theta\|_2\|U_2\|_\infty\|Z\|_2\dt
 &\le C L_d\|a\|_{L^1_t}\esssup_t\sqrt\tau\|U_2\|_\infty
                         \|Z\|_{E_\ell}.
\end{align*}
These norms are finite by \cref{thm:accelerationHone}, and the factors
multiplying $L_d\|Z\|_{E_\ell}$ tend to zero. The correction controls
the remaining terms of \labelcref{eq:lagdifferenceenergy}. We obtain
\[
 \|Z\|_{E_\ell}^2\le o_\ell(1)(L_d\|Z\|_{E_\ell}+\|Z\|_{E_\ell}^2),
 \qquad L_d\le\|Z\|_{E_\ell}+o_\ell(1)L_d.
\]
Choose $\ell>0$ sufficiently small. Then $Z=0$, $L_d=0$ and $W_d=0$.
By \labelcref{eq:lagflowestimates}, $\Theta_1=\Theta_2$, so the densities
and velocities agree in physical coordinates. The phase estimate
\labelcref{eq:lagphasesmall} gives identical phases, and the chemical
relation identifies the chemical potentials.

Set
\[
 T_* =\sup\{t\in[0,T]:
       (\rho_1,u_1,\phi_1)=(\rho_2,u_2,\phi_2)
                    \text{ on }[0,t]\}.
\]
The preceding argument gives $T_*>0$. Continuity of the density and
phase in $L^2$, and of the velocities in $\HH$, gives equality of
the states at $T_*$. Suppose $T_*<T$ and set $s=T_*$.
Restart the two flows from $\Theta_i(s)=\Id$. On a neighborhood of
this positive time, \cref{thm:controlledphasereg,thm:weightedvelocity,thm:accelerationHone}
give the unweighted local regularity needed for the phase comparison
and the kinetic product rule. The common density is $\rho_s$, and
the phase traces and weighted masses agree.
For this fixed pair, $\omega_s(\ell)\to0$ as $\ell\downarrow0$;
hence the same two absorption inequalities hold on
$[s,s+\ell]$ for some $0<\ell<T-s$.
They imply equality beyond $T_*$, a contradiction. Thus $T_*=T$.
The chemical relation also identifies the chemical potentials
almost everywhere.
\end{proof}

\backmatter
\section*{Statements and declarations}

\bmhead{Funding.}
This work is partially supported by the Baima Lake Laboratory Joint
Fund of Zhejiang Provincial NSF of China under Grant
No.~LBMHZ26E060006, China NSF Grant No.~12671292, and the Fundamental
Research Funds of Zhejiang Sci-Tech University No.~26062140-Y.

\bmhead{Competing interests}
The authors declare no competing interests.

\bmhead{Author contributions}
Yong Chen was responsible for writing the manuscript and conducting the literature review. Jiali Du was responsible for checking and verifying the content, data, and references. Both authors read and approved the final manuscript.

\bmhead{Data availability}
This article is a theoretical study. No datasets were generated or analysed.

\bmhead{Use of artificial intelligence}
During the preparation of this work, the authors used ChatGPT (OpenAI) to assist with language editing, manuscript organization, and consistency checks of terminology and notation. After using this tool, the authors reviewed and edited the content as needed, and take full responsibility for the content of the article.

\nocite{*}
\begingroup
\interlinepenalty=10000
\bibliography{references}
\endgroup
\end{document}